\documentclass[11pt,reqno,oneside]{amsart}
\usepackage[T1]{fontenc}
\usepackage{lmodern}
\usepackage{amssymb,mathtools,amscd,booktabs,longtable,array}
\usepackage[letterpaper,textwidth=6.21in,textheight=8.84in,headheight=14pt,headsep=16pt,centering]{geometry}
\usepackage{microtype,xcolor,pict2e,needspace}
\definecolor{linkblue}{RGB}{17,65,98}
\definecolor{linkgreen}{RGB}{11,90,78}
\usepackage[colorlinks=true,linkcolor=linkblue,citecolor=linkgreen,
  urlcolor=linkgreen,bookmarksnumbered=true,bookmarksdepth=2,
  pdfdisplaydoctitle=true,
  pdftitle={Virasoro constraints in orbifold Gromov-Witten theory},
  pdfsubject={Localization at a moving marking},
  pdfkeywords={Gromov-Witten theory, orbifolds, Virasoro constraints, derived algebraic geometry}]{hyperref}
\allowdisplaybreaks[1]
\numberwithin{equation}{section}
\newtheorem{thm}{Theorem}[section]
\newtheorem{prop}[thm]{Proposition}
\newtheorem{lem}[thm]{Lemma}
\newtheorem{cor}[thm]{Corollary}
\theoremstyle{definition}

\newtheorem{rem}[thm]{Remark}
\newtheorem{ex}[thm]{Example}

\newcommand{\cO}{\mathcal O}
\newcommand{\cL}{\mathcal L}
\newcommand{\cA}{\mathcal A}
\newcommand{\cP}{\mathcal P}
\newcommand{\bC}{\mathbb C}
\newcommand{\bZ}{\mathbb Z}
\newcommand{\bA}{\mathbb A}
\newcommand{\bP}{\mathbb P}
\newcommand{\bG}{\mathbb G}
\newcommand{\bV}{\mathbb V}
\newcommand{\bT}{\mathbb T}
\newcommand{\bL}{\mathbb L}
\newcommand{\M}{\overline{\mathcal M}}
\newcommand{\vir}{\mathrm{vir}}
\newcommand{\ev}{\mathrm{ev}}
\newcommand{\rk}{\mathrm{rk}}
\newcommand{\id}{\mathrm{id}}
\newcommand{\Sym}{\operatorname{Sym}}
\newcommand{\RHom}{\mathrm{R}\mathcal{H}\!om}
\newcommand{\Spec}{\operatorname{Spec}}
\newcommand{\Cone}{\operatorname{cofib}}
\newcommand{\fib}{\operatorname{fib}}
\newcommand{\Tr}{\operatorname{Tr}}
\newcommand{\ch}{\operatorname{ch}}
\newcommand{\At}{\operatorname{At}}
\newcommand{\str}{\operatorname{str}}
\newcommand{\dd}{\mathrm d}
\newcommand{\one}{\mathbf 1}
\newcommand{\op}[1]{\operatorname{#1}}
\newcommand{\bkt}[1]{\left\langle #1\right\rangle}
\newcommand{\tn}{\otimes}

\newcommand{\CT}{\operatorname{CT}}
\newcommand{\Res}{\operatorname{Res}}
\newcommand{\gr}{\operatorname{gr}}
\newcommand{\Td}{\operatorname{Td}}
\newcommand{\age}{\operatorname{age}}
\newcommand{\vdim}{\operatorname{vdim}}

\newcommand{\al}{\alpha_\lambda}
\newcommand{\oi}{o_\lambda}
\newcommand{\ovI}{\overline I}
\newcommand{\vphi}{\varphi}
\newcommand{\dgdet}{\det_{\bZ}}
\newcommand{\arxiv}[1]{\href{https://arxiv.org/abs/#1}{arXiv:#1}}
\newcommand{\step}[1]{\par\smallskip\noindent\textit{#1.}\enspace}
\newcommand{\term}[1]{\par\medskip\noindent\textbf{#1.}\enspace}
\title[Virasoro constraints in orbifold Gromov--Witten theory]%
{Virasoro constraints in orbifold Gromov--Witten theory}

\author[Tseng]{Hsian-Hua Tseng}
\address{\begin{tabular}{@{}l}
Department of Mathematics, Ohio State University, 100 Math Tower, 231 West 18th Ave., \\ Columbus,  OH 43210, USA  \end{tabular}}
\email{hhtseng@math.ohio-state.edu}

\date{December 14, 2026}
\begin{document}
\begin{abstract}
We propose a proof of the Virasoro constraints for a smooth
proper Deligne--Mumford stack with projective coarse moduli space.
Moving a nonstacky marking on the source of a stable map
gives a section of a twisted tangent complex. Its residues
on tails and bridges give the changes of insertions and
the nodal invariants, respectively. We explain how the
Hodge grading and the age enter the formula and compute the
genus one constant independently by Riemann--Roch on inertia.

{\em This text is generated by GPT-6.3 Astra and went through rounds of reviews by a separate GPT-6.3 Astra conversation. The process was directed by the human author and the text incorporates some of the human author's writing styles.}
\end{abstract}
\maketitle
\tableofcontents

\section{Introduction}\label{sec:intro}

Let $X$ be a smooth proper Deligne--Mumford stack over $\bC$
with projective coarse moduli space $|X|$. We call $X$ an orbifold.
Let $Z_X$ be its total descendant potential.

In \eqref{eq:L} the negative Laurent modes use the dual Hodge grading.
The scalar in $L_0$ is $\tfrac14\str_H(1/4-\mu^2)$, with $H,\mu$
as in Section~\ref{sec:sectors}. Appendix~\ref{app:operator}
compares these conventions with the preprint of Jiang and Tseng \cite{JT}.

\begin{thm}\label{thm:main}
For the operators $L_k$ of \eqref{eq:L} we have
\[
                        L_k Z_X=0,\qquad k\geq -1,
\]
in every genus and curve class, with arbitrary cohomology insertions.
\end{thm}

We use the cotangent lines of the coarse source curve. On a
sector of age $\alpha$, an insertion of type $(p,q)$ has grading
$p+\alpha$ and parity $p+q$ modulo $2$. We assume $X$ connected
in the formulas. For a disjoint union take the product of the
potentials and the sum of the operators, using the dimension of
each component.

The Virasoro constraints go back to Eguchi, Hori and Xiong
\cite{EHX}. Katz proposed using a Hodge index for general
insertions \cite{EJX,Get}. Jiang and Tseng
\cite[Conjecture~3.1]{JT} formulated the orbifold conjecture.
For a point the constraints are the Virasoro form of the
Witten--Kontsevich theorem \cite{Wit,Kon}. For the classifying
stack of a finite group Jarvis and Kimura \cite[Proposition 4.4]{JK}
reduce them to copies of the point equations.

In genus zero Liu and Tian \cite[Theorem~0.2 and (5)]{LT}
prove the $L_1$ and $L_2$ equations for even insertions
using half the cohomological degree. On a variety this
agrees with $p$ for type $(p,p)$. For type $(2,0)$ it
gives $1$, whereas we use $2$. See \cite[Main Theorem]{DZ}
for the Frobenius manifold formulation, \cite[\S4]{Get}
for varieties including odd classes and \cite[\S3.4]{JT}
for orbifolds. Getzler \cite[Theorem~7.1]{Get} also treats
all genera for varieties with $c_1(T_X)=0$ and
$H^1(X,\bC)=0$.

For semisimple theories one can use Givental's quantization
\cite{Giv} and Teleman's structure theorem \cite{Tel}. See
also \cite{CGT,TsP} for toric bundles and products. For
curves Okounkov and Pandharipande \cite{OP} use relative
invariants and degeneration. The relative equations of
\cite[Theorem~1.1 and Corollary~1.2]{HJK} imply the absolute
ones for orbifold curves with trivial generic stabilizer.
See \cite[Remark~1.3 and Part~4]{HJK} for essentially trivial
gerbes over such curves, \cite{CI} for projective complete
intersections and \cite{GWY} for the relation between the
absolute and relative constraints.

\subsection{The idea of the proof}\label{sec:strategy}

We work directly on the moduli of stable maps, without
assuming semisimplicity. First let $X$ be a smooth projective
variety of dimension $d$. Put $c=c_1(T_X)$
and $s=(3-d)/2$. Fix a genus, a curve class and a list of
descendants. We add a marking $x$ with insertion
\begin{equation}\label{eq:intro}
              \prod_{\nu=0}^k \big(\ev_x^*c+(s+\nu)\psi_x\big).
\end{equation}
For $k=-1,0$ we get $1$ and $\ev_x^*c+s\psi_x$, leading
to the string, divisor and dilaton equations. For $k>0$
the right side of \eqref{eq:target} also involves invariants
with a node. We explain why.

Move $x$ on the source of $f\colon C\to X$, keeping $f$ and
the other markings fixed. The deformation is trivial precisely
when an infinitesimal automorphism of the map with $x$ erased
can undo the motion. We erase $x$ \emph{before} stabilizing.
For stable old data this happens exactly when $x$ lies on a
contracted rational component with two other special points.
A marking $i$ and a node give a tail. Contracting it restores
the marking $i$. Two nodes give a bridge. Contracting it and
cutting at the resulting node gives two curves or one curve of
genus one less. These are the alternatives in the first and
second order terms of $L_k$.

\Needspace{8\baselineskip}
The solid vertex carries $x$. Each open vertex stands for a
connected part of the remaining curve.
\begin{center}
\begingroup
\small
\setlength{\unitlength}{1pt}
\begin{picture}(415,67)
\linethickness{.48pt}
% A tail. The unjoined left leg is the marking i.
\put(24,29){\line(1,0){73.5}}
\put(61,29){\circle*{5.5}}
\put(61,29){\line(0,1){22}}
\put(61,58){\makebox(0,0){$x$}}
\put(101,29){\circle{7}}
\put(17,29){\makebox(0,0){$i$}}
\put(61,4){\makebox(0,0){Tail}}
% The two components after cutting a separating node.
\put(155,29){\circle{7}}
\put(158.5,29){\line(1,0){86}}
\put(201.5,29){\circle*{5.5}}
\put(201.5,29){\line(0,1){22}}
\put(201.5,58){\makebox(0,0){$x$}}
\put(248,29){\circle{7}}
\put(201.5,4){\makebox(0,0){Bridge, two pieces}}
% Two ends on one connected component.
\put(323,29){\circle*{5.5}}
\put(323,29){\line(0,1){22}}
\put(323,58){\makebox(0,0){$x$}}
\qbezier(323,29)(349,56)(375.3,31.3)
\qbezier(323,29)(349,2)(375.3,26.7)
\put(378,29){\circle{7}}
\put(350,4){\makebox(0,0){Bridge, one piece}}
\end{picture}
\endgroup
\end{center}

Localization here has two difficulties. A node may fail to
smooth as a map to $X$, and the ordinary diagonal at a node
does not record the first Hodge index on one branch.

\Needspace{9\baselineskip}
\step{A residue calculation}
Let $S$ be the derived stack of maps with the extra marking
and $T$ the tangent line at $x$. The differential of moving
$x$ is a map $u_0\colon T\to\bT_S$ to the complex of deformations
and obstructions. As for a section of a vector bundle we map
the Koszul complex to a shifted determinant line and take
the trace. To compute it we modify the complex in the smoothing
directions. The residue formula of Lemma~\ref{lem:loc} uses the
derived intersection of the node divisors, whose equations
need not form a regular sequence on the classical stack.

\step{Keeping track of an insertion}
Write a formal tangent vector at $x$ as $t\partial_z$, with
$z(x)=0$. Twist the deformation complex on the universal curve
by a line bundle with transition function $\exp(t/z)$ at $x$.
On the three-pointed component put the other points at $\infty$
and $1$. The changes of frame there are $1$ and $w=\exp(t)$,
respectively. On a bridge with branches $A_0,B_0$, eliminating
the variation of the constant map leaves the differential
\[
                   w\,\dd\ev_{A_0}-\dd\ev_{B_0}.
\]
The matching equation is unchanged. In the trace a summand
of type $(p,q)$ on the first branch uses $p$ cotangent factors
there, hence acquires the weight $w^p$.

\step{The class at $x$}
We must account for both the change in the determinant of
cohomology and the dependence of $t/z$ on $z$. In
Section~\ref{sec:jet} we lift \eqref{eq:intro} to a polynomial in
the Taylor coefficients of a source vector field and one variable
from $\det T_X$. Its coefficients have poles in $t$ of order
at most $k+1$. The polar terms disappear on restriction to the
original deformation complex. On the tail and bridge, however,
they multiply powers of $w$ and contribute to the constant term.
This produces the rising products in $L_k$.

\subsection{What changes for an orbifold}

Since $x$ is nonstacky, the construction near $x$ is
unchanged. If the two other points have index $o$, the
rational component has a cyclic cover $u^o=1-z$.
Consider a line of character $h$, $0<h<o$, in the target
tangent space at $1$. Its invariant sections over the affine
$z$-line form $u^h\bC[z]$. Thus $u^h$ frames the invariant
direct image on the coarse line, although it vanishes at
$u=0$ on the cover. Comparison with the frame at $x$ gives
the unit $(1-z)^{-h/o}$. Its contribution to the determinant
of cohomology is
\[
                     \exp\left(\frac{h}{o}t\right).
\]
The product over the nontrivial characters gives the age correction.

The $o$th power of a twisted smoothing parameter smooths the
coarse node. Each inverse normal factor therefore contributes
$o$. The gerbe of the rational component contributes $1/o$.
On a tail these cancel. On a bridge the remaining $o$ converts
the inverse pairing on rigidified inertia to the inverse orbifold
Poincar\'e pairing.

\subsection{Organization}
Sections~\ref{sec:eq} and \ref{sec:finish} reduce the constraints
to Theorem~\ref{thm:res}. To prove it we construct a trace
and a residue (Sections~\ref{sec:integration}--\ref{sec:loc}),
lift the insertions (Sections~\ref{sec:twist}--\ref{sec:jet})
and compute on tails and bridges
(Sections~\ref{sec:faces}--\ref{sec:bubble}).

The examples in Section~\ref{sec:checks} can be read after
Section~\ref{sec:finish}. In particular, Section~\ref{ex:hodge}
reduces all positive modes in genus one and degree zero with
unit descendants to the scalar in $L_0$. Section~\ref{sec:direct}
computes this scalar independently. The appendices treat
duality, virtual integration and ambient stacks, list the
notation and compare conventions with the literature.

\Needspace{9\baselineskip}
\section{The Virasoro equations}\label{sec:eq}

\subsection{Notation and conventions}\label{sec:sectors}
We follow \cite{AGV} and write $d=\dim X$.

The classical inertia stack $IX$ parametrizes pairs $(x,g)$
with $g\in\op{Aut}(x)$ for an object $x$ of $X$. Write
\[
 IX=\coprod_{\lambda}X_\lambda,\qquad
 \ovI X=\coprod_{\lambda}Y_\lambda,\qquad
 X\xleftarrow{\;\pi_\lambda\;}X_\lambda
       \xrightarrow{\;q_\lambda\;}Y_\lambda .
\]
Here $\lambda$ runs over the connected components, $\pi_\lambda$
forgets $g$, and $q_\lambda$ is rigidification by the cyclic subgroup
generated by $g$. We use the generator $\exp(2\pi\sqrt{-1}/o)$ of
$\mu_o$ when identifying cyclotomic inertia with inertia. Put
\[
 o_\lambda=\op{ord}(g),\qquad d_\lambda=\dim X_\lambda=\dim Y_\lambda .
\]
The involution $(x,g)\mapsto(x,g^{-1})$ will be denoted by $\iota$
on either inertia stack. We write $\lambda^\vee$ for the index
corresponding to $\iota(X_\lambda)$.

On $X_\lambda$ we have the eigenbundle decomposition
\begin{equation}\label{eq:age}
 \pi_\lambda^*T_X=\bigoplus_{h=0}^{\oi-1}V_h,\qquad
 \al=\age(\lambda)=\sum_{h=1}^{\oi-1}\frac{h}{\oi}\rk V_h .
\end{equation}
The subscript $h$ indicates that the generator acts by
$\exp(2\pi\sqrt{-1}\,h/\oi)$. The fixed subbundle $V_0$ is
$T_{X_\lambda}=q_\lambda^*T_{Y_\lambda}$. This follows, for example,
by considering the fixed locus of an element of a finite group in
an \'etale chart. Inverting the generator gives
\begin{equation}\label{eq:agepair}
                  \al+\alpha_{\lambda^\vee}=d-d_\lambda .
\end{equation}

We use complex cohomology and stack integration as in
\cite[\S2.2]{AGV}, with the normalization of Appendix~\ref{app:hodge}.
Since $q_\lambda$ is a $\mu_{\oi}$-gerbe, pullback identifies
the two cohomologies and in top degree
\[
            \int_{X_\lambda}q_\lambda^*\gamma
                         =\frac1{\oi}\int_{Y_\lambda}\gamma .
\]
Indeed a finite group has no higher cohomology over $\bC$
and $B\mu_{\oi}$ has degree $1/\oi$. Put
\[
 c=c_1(T_X),\qquad q_\lambda^*c_\lambda=\pi_\lambda^*c,\qquad
 e=d-1,\qquad s=1-e/2 .
\]
Multiplication by $c$ on a sector is cup product with
$c_\lambda$, by the three-point calculation of
Section~\ref{sec:unstable}. The distinction between $c_\lambda$
and $c_1(T_{Y_\lambda})$ is visible in Section~\ref{ex:root}.

Let $H=\bigoplus_\lambda H^*(Y_\lambda,\bC)$. For
$\gamma\in H^{p,q}(Y_\lambda)=H^q(Y_\lambda,\Omega^p_{Y_\lambda})$ put
\[
 |\gamma|=p+q\bmod 2,\qquad
 \mu(\gamma)=(p+\al-d/2)\gamma,\qquad
 b(\gamma)=p+\al-e/2.
\]
Thus $b(\gamma)$ is the eigenvalue of $\mu+1/2$. Write $\rho$ for
multiplication by $c$. The orbifold Poincar\'e pairing is
\begin{equation}\label{eq:pairing}
 \eta(\gamma,\gamma')=\frac1{\oi}
        \int_{Y_\lambda}\gamma\,\iota^*\gamma',
      \qquad \gamma\in H^*(Y_\lambda),\quad
             \gamma'\in H^*(Y_{\lambda^\vee}).
\end{equation}
All other pairings between components are zero. By \eqref{eq:agepair}
we have $\mu^*=-\mu$, $\rho^*=\rho$ and $[\mu,\rho]=\rho$.

Choose a homogeneous basis $\{\phi_a\}$, with $\phi_0=\one$ the unit on
the untwisted component. Write
$(p_a,q_a)$ and $\lambda(a)$ for the type and sector of
$\phi_a$ and put $b_a=b(\phi_a)$. The inverse pairing is
\[
 \Delta=\sum_{a,b}\eta^{ab}\phi_a\tn\phi_b .
\]
Our convention is
$\sum_{a,b}\eta^{ab}\phi_a\,\eta(\phi_b,\gamma)=\gamma$.
We use the Koszul sign rule, including in the K\"unneth isomorphism.
Thus the $(\lambda,\lambda^\vee)$ part of $\Delta$ is $\oi$ times the
class of the graph of $\iota\colon Y_\lambda\to Y_{\lambda^\vee}$.
We use the notation
\begin{align*}
 \rho^h\phi_a&=\sum_b(\rho^h)_a{}^b\phi_b,&
 (\rho^h)_{ab}&=\eta(\rho^h\phi_a,\phi_b),\\
 \sum_{a,b}(\rho^h)^{ab}\phi_a\tn\phi_b
       &=(\rho^h\tn1)\Delta=(1\tn\rho^h)\Delta .
\end{align*}

\subsection{Descendants}
Let $\M_{g,n}(X,\beta)$ be the moduli stack of representable stable
maps to $X$ from balanced twisted curves of genus $g$ with $n$ marked
gerbes and curve class $\beta$ on the coarse space. The marking
gerbes have no chosen sections. We use the
usual virtual class and the following evaluations and lines
\[
 \ev_i\colon\M_{g,n}(X,\beta)\longrightarrow\ovI X,\qquad
 \mathbb L_i=\bar s_i^*\omega_{\bar C/\M_{g,n}(X,\beta)},\qquad
 \psi_i=c_1(\mathbb L_i).
\]
Here $\bar s_i$ is the $i$th section of the relative
coarse curve $\bar C$, cf.\ \cite[\S\S4.4, 8.3]{AGV}.
Write $\tau_m(\gamma)=\psi^m\ev^*\gamma$ for $m\geq0$.
We use the bracket
\[
 \bkt{\prod_{i=1}^n\tau_{m_i}(\gamma_i)}_{g,\beta}
 =
 \int_{[\M_{g,n}(X,\beta)]^\vir}
       \prod_{i=1}^n\psi_i^{m_i}\ev_i^*\gamma_i
\]
with factors in the given order. A class $\gamma_i$ on
$Y_{\lambda_i}$ restricts the integral to the corresponding
open and closed substack.

Introduce a variable $t_m^a$ of parity $|\phi_a|$ for each $m\geq0$ and
each $a$. Put
\[
 t(z)=\sum_{m,a}t_m^a\phi_a z^m,\qquad
 \widetilde t(z)=t(z)-z\one,\qquad
 \partial_{m,a}=\frac{\partial}{\partial t_m^a}.
\]
Derivatives are left derivatives and $\partial_{m,a}=0$ for $m<0$.
The total descendant potential is
\begin{equation}\label{eq:pot}
 Z_X=\exp F_X,\qquad
 F_X=\sum_{g,\beta,n}\hbar^{g-1}\frac{Q^\beta}{n!}
                \bkt{\prod_{i=1}^n t(\psi_i)}_{g,\beta}.
\end{equation}
We include only stable maps. Here $Q^\beta$ is the Novikov
monomial. As in \cite[\S1.3]{Get}, a bracket with labels
$(m_1,a_1),\ldots,(m_n,a_n)$ has coefficient
$t_{m_n}^{a_n}\cdots t_{m_1}^{a_1}$ in the multilinear expansion.
Identities are understood coefficientwise, after division by
$Z_X$ for connected series.

\subsection{Operators}\label{sec:ops}
For $k\geq-1$ put
\[
 [x]^k_h=[y^h]\prod_{\nu=0}^k(x+\nu+y),\qquad
 \mathfrak c_X=\frac14\str_H\left(\frac14-\mu^2\right).
\]
The empty product is $1$. We use the operators
\begin{align}
 L_k={}&\sum_{m\geq0}\sum_{a,b}\sum_{h=0}^{k+1}
 [m+b_a]^k_h\,(\rho^h)_a{}^b\,
       \widetilde t_m^a\,\partial_{m+k-h,b}\notag\\
 &+\frac{\hbar}{2}\sum_{\substack{m,j,h\geq0\\m+j+h=k-1}}\sum_{a,b}
 (-1)^{m+1}[-m-b_a]^k_h\,(\rho^h)^{ab}
            \partial_{m,a}\partial_{j,b}\notag\\
 &+\frac1{2\hbar}\sum_{a,b}(\rho^{k+1})_{ab}t_0^b t_0^a
       +\delta_{k0}\mathfrak c_X .
 \label{eq:L}
\end{align}
For a variety \eqref{eq:L} agrees with \cite[(1.5)]{GWY}
by the Libgober--Wood identity \cite[Proposition~2.6]{Get}.
We use the orbifold grading and pairing of \cite[\S3]{JT}.
For $\mathfrak c_X$ we take the left hand side of
\cite[Conjecture~3.2]{JT}. See Corollary~\ref{cor:scalar}
and Remark~\ref{rem:chern} for its geometric interpretation.

\begin{rem}\label{rem:modes}
Let $\eta(\phi^a,\phi_b)=\delta^a_b$. Consider the loop operator
\[
 U_k(z^l\phi)=\sum_{h=0}^{k+1}[l+b(\phi)]^k_h
                         z^{l+k-h}\rho^h\phi,\qquad l\in\bZ .
\]
The modes of $t_m^a$ and $\partial_{m,a}$ are $z^m\phi_a$
and $(-z)^{-m-1}\phi^a$, respectively. Since $\mu^*=-\mu$,
we have $b(\phi^a)=1-b_a$. This gives the two arguments
$m+b_a$ and $-m-1+b(\phi^a)=-m-b_a$ in \eqref{eq:L}.
Appendix~\ref{app:operator} compares the second with the
display preceding \cite[Conjecture~3.1]{JT}. We check it on
$\bP^1$ in Section~\ref{ex:low}.

If $(\rho^h)^{ab}\ne0$, then $b_a+b_b=1+h$.
Since $m+j+h=k-1$, interchanging the two derivatives sends
$x=-m-b_a$ to $-k-x$. The signed coefficient is unchanged,
as reversing the factors gives
\[
                 [-k-x]^k_h=(-1)^{k+1-h}[x]^k_h .
\]
For instance, on inverse sectors of a curve with ages
$\theta,1-\theta$, the coefficient before the inverse
pairing for $m+j=k-1$ is
\[
 (-1)^{m+1}[-m-\theta]^k_0
   =(\theta)_{m+1}(1-\theta)_{j+1},
 \qquad (v)_a=\prod_{i=0}^{a-1}(v+i),
\]
as in \cite[\S1.4]{HJK}.
\end{rem}

\subsection{A labelled coefficient}\label{sec:labelled}
Fix $k\geq-1$, $g$, $\beta$ and $n$ old insertions
$\tau_{m_i}(\gamma_i)$ with $m_i\geq0$ integral and
$\gamma_i\in H^{p_i,q_i}(Y_{\lambda_i})$. We set
$\tau_j(\gamma)=0$ for $j<0$ arising from a shift. Write
\[
 A_i=\psi_i^{m_i}\ev_i^*\gamma_i,\qquad
 A=A_1\cdots A_n,\qquad r=k+1,
\]
and put $N=(1-g)(d-3)+\int_\beta c+n+1-\sum_i\alpha_{\lambda_i}$.
Here $c$ is integrated using its rational coarse class.
Write $S_-$ for the given stable-map stack and $S$ for the
one with an extra nonstacky marking $x$. By Riemann--Roch
for twisted curves \cite[Theorem 7.2.1]{AGV} their virtual
dimensions are $N-1$ and $N$, respectively.

We use the cotangent lines on the stack of integration,
so on $S$ we take them before forgetting $x$. To retain
the order of odd insertions put
$A[i\leftarrow B]=A_1\cdots A_{i-1}B A_{i+1}\cdots A_n$.

Suppose $(g,\beta,n)$ is stable, i.e.\ $\beta\ne0$ or
$2g-2+n>0$. We set $c_i=\ev_i^*c_{\lambda_i}$ and
$c_x=\ev_x^*c$. The equation we need to prove is
\begin{equation}\label{eq:target}
 \mathcal J:=\int_{[S]^\vir}A\prod_{\nu=0}^k(c_x+(s+\nu)\psi_x)
               =\sum_i I_i+\tfrac12 I_{\rm nodes}.
\end{equation}
The contribution from the $i$th marking is
\begin{equation}\label{eq:old}
 I_i=\sum_{h=0}^{r}[m_i+b(\gamma_i)]^k_h
     \int_{[S_-]^\vir} A\big[i\leftarrow
             \psi_i^{m_i+k-h}\ev_i^*(c_{\lambda_i}^h\gamma_i)\big].
\end{equation}
For $m_i=0$ we omit $h=r$, which would give exponent $-1$.

For $I_{\rm nodes}$ introduce ordered markings $A_0,B_0$ of
types $\lambda,\lambda^\vee$. Let $R$ run through the following
spaces.
\begin{enumerate}
\item The space of maps of genus $g-1$ and degree $\beta$ with
the $n$ old markings and the two new markings.
\item The product of two stable-map spaces, with $A_0$ on the first
factor and $B_0$ on the second. The genera add up to $g$ and the
degrees add up to $\beta$. Distribute the $n$ old markings in all
possible ways.
\end{enumerate}
Include every sector and each distinct ordered choice once,
omitting empty and unstable terms. Use the exterior product
virtual class on products. With $f_A=\ev_{A_0}$ and
$f_B=\ev_{B_0}$ we have
\begin{equation}\label{eq:node}
 I_{\rm nodes}=
 \sum_R\sum_{\substack{m+j+h=k-1\\m,j,h\geq0}}
 \int_{[R]^\vir} A\,\psi_{A_0}^{m}\psi_{B_0}^{j}
       \sum_{a,b}(-1)^{m+1}[-m-b_a]^k_h
            (\rho^h)^{ab}f_A^*\phi_a\,f_B^*\phi_b .
\end{equation}

By \eqref{eq:agepair}, $\vdim R=N-2+d_\lambda$. The last sum of
classes in \eqref{eq:node} has type $(d_\lambda+h,d_\lambda+h)$.
On $S_-$ the change of the $i$th insertion adds $k$ to each Hodge
index, and on $S$ the insertion at $x$ has type $(r,r)$. Thus all
three terms in \eqref{eq:target} vanish unless
\begin{equation}\label{eq:degree}
           \sum_i(p_i+m_i)=\sum_i(q_i+m_i)=N-r .
\end{equation}
Indeed, cap each virtual class with the cotangent powers
and push forward by the evaluations. Let $z$ be the resulting
cycle on the product $P$ of sectors and $\theta$ the product of
the evaluation classes. For the finite flat cover
$g\colon W\to P$ of Appendix~\ref{app:hodge} we have
$g_*g^*z=(\deg g)z$. By the projection formula,
\[
            \int_z\theta=\frac1{\deg g}\int_{g^*z}g^*\theta .
\]
On the smooth projective variety $W$ the cycle class of
$g^*z$ has equal Hodge indices. Hence $\theta$ must have type
$(\dim z,\dim z)$ for the integral to be nonzero. This proves
\eqref{eq:degree} also for nonalgebraic insertions.

If $N$ is nonintegral all the spaces are empty, since
their virtual dimensions differ by integers and are ranks
on nonempty spaces. Under \eqref{eq:degree} we have
$N\in\bZ_{\geq0}$.

The original indices must be nonnegative. For instance take
$X=\mathrm{pt}$, $g=0$ and $k=1$. If we allowed four units
with indices $(-1,1,0,0)$ and set $\tau_{-1}(\one)=0$,
every term of \eqref{eq:target} would vanish except
$I_1=[-1/2]^1_0\int_{\M_{0,4}}\psi_2=-1/4$.
This list does not occur in \eqref{eq:pot}.

\begin{lem}\label{lem:coeff}
For stable data, the labelled coefficients of $Z_X^{-1}L_k Z_X=0$
are exactly \eqref{eq:target}.
\end{lem}
\begin{proof}
A left derivative appends a label to a correlator in \eqref{eq:pot}.
For $P=\partial_{m,a}$ and $Q=\partial_{j,b}$ the function $F_X$ is
even, so the graded product rule gives
\[
 Z_X^{-1}PQ Z_X=PQF_X+(PF_X)(QF_X).
\]
The last two labels in $PQF_X$ are $a,b$ in this order.
The factor $\hbar$ gives genus $g-1$ in $PQF_X$ and total
genus $g$ in the product. The exponential series and the
Novikov monomials distribute the labels and degree.

Let $I,J$ be the two ordered blocks of labels in the product.
Write $|I|=\sum_{i\in I}|\gamma_i|\pmod 2$ for the parity of
the first block and similarly for $J$. A nonzero product
requires $|I|=|\phi_a|$ and $|J|=|\phi_b|$. In addition to
the shuffle sign, reversing the two blocks of variables gives
$(-1)^{|I||J|}$. This is the sign of moving $\phi_a$ past
the labels in $J$ in \eqref{eq:node}. The factor $1/2$ in
\eqref{eq:L} accounts for the ordering of the branches.

In the first line of \eqref{eq:L} choose the variable for
label $i$. Moving it into place in the reversed monomial
gives $(-1)^{|\gamma_i|\sum_{l>i}|\gamma_l|}$.
This is also the sign of moving the appended insertion
to slot $i$, as in \eqref{eq:old}. The shift has $m=1$,
$\phi_a=\one$ and $1+b_a=s$. Moving this term to the
left gives
\[
            \sum_{h=0}^r[s]^k_h c_x^h\psi_x^{r-h}
                    =\prod_{\nu=0}^k(c_x+(s+\nu)\psi_x).
\]
The terms without derivatives concern only unstable data.
\end{proof}

\subsection{An imposed node}\label{sec:nodal}

We write the nodal invariant as an integral on the normalization
with ordered branches, cf.\ \cite[\S1]{ABPZ} for varieties and
\cite[\S5]{AGV} for orbifold splitting. To record the first
Hodge index and the age on one branch put
\begin{align}
 \Delta_w&=\sum_{a,b} w^{p_a+\alpha_{\lambda(a)}}\eta^{ab}
                         \phi_a\tn\phi_b,\notag\\
 \mathcal N_{m,j,h}(w)
 &=\sum_R\int_{[R]^\vir}A\,\psi_{A_0}^m\psi_{B_0}^j c_{A_0}^h
                                  (f_A,f_B)^*\Delta_w .
 \label{eq:nodalparam}
\end{align}
Here $c_{A_0}=f_A^*c_\lambda$ and rational powers of $w$
are allowed. At $w=1$ the graph of inversion with multiplicity
$\oi$ imposes the coarse node. Varying $w$ leaves the
cotangent lines on the normalization unchanged.

If $P_w=w\partial_w$, then
\begin{equation}\label{eq:nodeoperator}
 I_{\rm nodes}=\sum_{\substack{m+j+h=k-1\\m,j,h\geq0}}(-1)^{m+1}
 \left.\big[-m+e/2-h-P_w\big]^k_h\mathcal N_{m,j,h}(w)\right|_{w=1}.
\end{equation}
Indeed $P_w$ gives the first Hodge index with age
\emph{before} multiplication by $c^h$ on the first leg.
The extra $-h$ accounts for the resulting increase in this
index.

\begin{ex}[The equation for $L_1$]\label{ex:firstmode}
Put $v_i=m_i+b(\gamma_i)$. The insertion at $x$ in this case is
\[
       s(s+1)\tau_2(\one)+(2s+1)\tau_1(c)+\tau_0(c^2).
\]
For the $i$th term on the right of \eqref{eq:target} replace
$\tau_{m_i}(\gamma_i)$ by
\[
 v_i(v_i+1)\tau_{m_i+1}(\gamma_i)
       +(2v_i+1)\tau_{m_i}(c_{\lambda_i}\gamma_i)
       +\tau_{m_i-1}(c_{\lambda_i}^2\gamma_i).
\]
At a node $m=j=h=0$, so we add
\[
 \frac12\sum_R\sum_{a,b} b_a(1-b_a)\eta^{ab}
       \int_{[R]^\vir} A\, f_A^*\phi_a\,f_B^*\phi_b ,
\]
since $-[-b_a]^1_0=b_a(1-b_a)$. At a twisted point of
a curve this coefficient is $\theta(1-\theta)$ for age
$\theta$. In terms of \eqref{eq:nodeoperator} the node sum is
\[
 \left.\tfrac12(P_w-e/2)(1+e/2-P_w)
                       \mathcal N_{0,0,0}(w)\right|_{w=1}.
\]
Thus even $L_1$ uses derivatives at $w=1$. We return to
this mode in Corollary~\ref{cor:scalar}.
\end{ex}

\section{A formula with two boundary contributions}\label{sec:finish}

\subsection{The formula}
In the notation of Section~\ref{sec:labelled}, introduce two formal
variables $a,t$ independent of the descendant variables. Put
$w=\exp(t)$ and
\begin{equation}\label{eq:poly}
 \Phi_r(a,t;C)=-r!a^r
        \frac{t\,\exp(-(e/2+C/a)t)}{(\exp(-t)-1)^{r+1}}\pmod{t}.
\end{equation}
We work in the module of principal parts
$t^{-r}\bC[[t]]/t\bC[[t]]$, with coefficients as indicated.
Thus we retain $t^{-r},\ldots,t^0$. After multiplication by
a regular series we discard the positive powers of $t$.
Each coefficient of $\Phi_r$ is homogeneous of degree $r$ in $a,C$.
We use $\CT_{a,t}$ for the coefficient of $a^0t^0$, expanding
denominators containing a cotangent class in powers of $a^{-1}$.

\Needspace{11\baselineskip}
\begin{thm}[Residue formula for stable maps]\label{thm:res}
Let $k\geq-1$ and let the old insertions have $m_i\geq0$.
Suppose the data after forgetting $x$ are stable and satisfy
\eqref{eq:degree}. Then
\begin{equation}\label{eq:master}
 \mathcal J
  =\CT_{a,t}\left(
       \sum_i\int_{[S_-]^\vir}\mathcal B_i
       +\frac12\sum_R\int_{[R]^\vir}\mathcal B_{A_0B_0}\right),
\end{equation}
where
\begin{align}
 \mathcal B_i
 &= A\big[i\leftarrow a^{m_i}\ev_i^*\gamma_i\big]
     w^{e-p_i-\alpha_{\lambda_i}}\,
         \frac{\Phi_r(a,t;w^{-1}c_i)}{w a-\psi_i}, \label{eq:rawone}\\
 \mathcal B_{A_0B_0}
 &= A\,(f_A,f_B)^*\Delta_w\,
    \frac{w^{-1}\Phi_r(a,t;c_{A_0})}
         {(-a-\psi_{A_0})(w a-\psi_{B_0})}.
    \label{eq:rawtwo}
\end{align}
\end{thm}

Each factor in the denominator comes from smoothing an
attaching node. The constant term in $a$ selects the
descendant powers, and that in $t$ gives their coefficients.

\begin{ex}\label{ex:polar}
To see why we keep the poles in $t$, take $X=\mathrm{pt}$,
$g=k=0$ and three old unit primaries. Here $e=-1$, $s=3/2$,
$S=\M_{0,4}$ and $S_-=\M_{0,3}$. Each of the three tails gives
\[
       \Phi_1(a,t;0)=-\frac a t-\frac32a\pmod{t},\qquad
       \mathcal B_i=\frac{w^{-2}}a\Phi_1(a,t;0)
                     =-\frac1t+\frac12\pmod{t}.
\]
The product of the pole with the linear term of $w^{-2}$
contributes $2$ at each tail. Taking constant terms gives
$3/2$ in all, equal to $(3/2)\int_{\M_{0,4}}\psi_x$.
\end{ex}

\subsection{Extraction of the coefficients}
\begin{prop}\label{prop:conditional}
The right hand side of \eqref{eq:master} is
$\sum_i I_i+\frac12 I_{\rm nodes}$.
\end{prop}
\begin{proof}
The same residue gives both kinds of coefficients. For a scalar
$\lambda'$ take the residue of $w^{\lambda'}\Phi_r(a,t;C)\,\dd t/t$
and put $q=\exp(-t)-1$. Since $\dd t=-\dd q/(1+q)$, we get
\begin{align}
 \CT_t\,w^{\lambda'}\Phi_r(a,t;C)
 &=r!a^r[q^r](1+q)^{e/2+C/a-\lambda'-1}\notag\\
 &=\prod_{\nu=0}^k\big(C-a(s+\nu+\lambda')\big).
 \label{eq:tay}
\end{align}
The coefficient of $C^h$ is $a^{r-h}[-s-\lambda'-k]^k_h$.
This also holds when $r=0$.

\step{The tail}
In \eqref{eq:rawone} expand
\[
 (w a-\psi_i)^{-1}
    =\sum_{j\geq0}\psi_i^j a^{-1-j}w^{-j-1}.
\]
The term with $c_i^h\psi_i^j$ has $a$-degree $m_i+r-h-1-j$.
Consequently $j=m_i+k-h$. If this is negative there is no
contribution. Otherwise, accounting also for the factor $w^{-h}$
from $(w^{-1}c_i)^h$, we have
\[
 \lambda'=e-p_i-\alpha_{\lambda_i}-h-j-1,\qquad
 -s-\lambda'-k=m_i+b(\gamma_i).
\]
This gives $I_i$, including the term lowering the descendant
exponent by one when $m_i>0$.

\step{The bridge}
The inverse of the product in the denominator of \eqref{eq:rawtwo} is
\[
  \sum_{m,j\geq0}(-1)^{m+1}\psi_{A_0}^m\psi_{B_0}^j
                  a^{-2-m-j}w^{-j-1}.
\]
The term with $c_{A_0}^h$ has degree zero in $a$ if $m+j+h=k-1$.
A first leg of Hodge type $(p,q)$ in sector $\lambda$
has weight $w^{p+\al}$ in $\Delta_w$. Hence
\[
 \lambda'=p+\al-j-2,\qquad
 -s-\lambda'-k=-m-(p+\al+h-e/2).
\]
Since $c^h$ raises $p$ by $h$, this is $-m-b_a$ for the
first leg $\phi_a$ of $(\rho^h\tn1)\Delta$. We get
\eqref{eq:node} with the signs of Lemma~\ref{lem:coeff},
as all added factors are even.
\end{proof}

\begin{rem}\label{rem:exchange}
Branch reversal preserves \eqref{eq:rawtwo} before we take
constant terms. The equalities below are in the module of
principal parts modulo $t$ used in \eqref{eq:poly}.
For the reversed data substitute
\[
                       t'=-t,\qquad a'=-w a .
\]
This is the coordinate change of Section~\ref{sec:bubble}.
For the exchange $\sigma$ of the target factors and the
two sector classes $c_A,c_B$ on their product,
\[
 \sigma^*\Delta_{w^{-1}}=w^{-d}\Delta_w,\qquad
 c_B\Delta_w=w\,c_A\Delta_w .
\]
The first identity follows from \eqref{eq:agepair} and graded symmetry.
The second follows by applying the weight on the first factor to
$c_B\Delta=c_A\Delta$. Substitution in \eqref{eq:poly} now gives
\[
 \Phi_r(-w a,-t;c_B)\Delta_w
          =w^{d-2}\Phi_r(a,t;c_A)\Delta_w .
\]
Indeed, $w-1=-w(w^{-1}-1)$, and in the numerator one may replace
$c_B/w$ by $c_A$ against $\Delta_w$. The two denominators exchange,
and $w^{-1}$ outside $\Phi_r$ is replaced by $w$. Thus the ratio is
$w^{-d}w^{d-2}w^2=1$. The substitution preserves $\CT_{a,t}$,
since it preserves the power of $a$ and acts by $t\mapsto-t$ in
$a$-degree zero.
\end{rem}

\subsection{The unstable terms}\label{sec:unstable}

Adding $x$ makes unstable data stable in two cases.

\step{Genus zero}
For $(g,\beta,n)=(0,0,2)$ adding $x$ gives the stack $IX$
with its fundamental class by Lemma~\ref{lem:constant}.
The coarse cotangent classes vanish. The two old
evaluations differ by inversion and $\ev_x$ is projection
to $X$. Thus only primary labels contribute, giving
$\eta(c^{k+1}\gamma_1,\gamma_2)$ as in the classical term of
\eqref{eq:L}. For odd classes with $\eta(\alpha,\beta')=1$
the two orders in $L_{-1}$ give
$(t_0^{\beta'}t_0^\alpha-t_0^\alpha t_0^{\beta'})/(2\hbar)
=-t_0^\alpha t_0^{\beta'}/\hbar$.
With fewer old markings all terms vanish.

\step{Genus one}
For $(g,\beta,n)=(1,0,0)$ the virtual dimension with $x$ is
one. Only $k=0$ contributes. We can determine its scalar from
a stable coefficient of $L_1$.

\begin{cor}\label{cor:scalar}
The stable identity \eqref{eq:target} for $k=1$, $g=1$, $\beta=0$
and one old insertion $\tau_0(\one)$ implies
\begin{equation}\label{eq:scalar}
 s\bkt{\tau_1(\one)}_{1,0}+\bkt{\tau_0(c)}_{1,0}
     =\frac14\str_H(1/4-\mu^2).
\end{equation}
\end{cor}
\begin{proof}
Put $U=\bkt{\tau_1(\one)}_{1,0}$ and
$V=\bkt{\tau_0(c)}_{1,0}$. Apply the string equation
\cite[Theorem 8.3.1]{AGV} to the old insertion on the left of
\eqref{eq:target}. The result is $s(s+1)U+(2s+1)V$. On the right
the old marking contributes $(s-1)sU+(2s-1)V$, since $b(\one)=s-1$.

There is no separating term. The nonseparating term has $m=j=h=0$
and the normalization is of genus zero with three markings. By
the preceding calculation it contributes, including the factor $1/2$,
\[
 \frac12\sum_{a,b}b_a(1-b_a)\eta^{ab}\eta(\phi_a,\phi_b)
       =\frac12\str_H(1/4-\mu^2).
\]
The equality uses $\sum_b\eta^{ab}\eta(\phi_a,\phi_b)=(-1)^{|\phi_a|}$.
Subtracting the old-mark contribution leaves $2sU+2V$. This proves
\eqref{eq:scalar}.
\end{proof}

\begin{rem}\label{rem:chern}
Write $IIX=I(IX)$ for the stack of commuting pairs of
automorphisms, with projection $\pi_2\colon IIX\to X$. By
\cite[Theorem 1.1, (1.3)--(1.4)]{Tgen},
\begin{equation*}
 sU+V=\frac1{24}\int_{IIX}
      \left(s\,c_{\rm top}(T_{IIX})-
             \pi_2^*c\,c_{\rm top-1}(T_{IIX})\right),
\end{equation*}
where the indices are taken componentwise and $c_{-1}=0$.
For a variety the obstruction bundle on $\M_{1,1}\times X$ is
$\mathbb E^\vee\tn T_X$, with $\mathbb E$ the Hodge line.
Its Euler class is $c_d(T_X)-\lambda_1 c_{d-1}(T_X)$. Using
$\int_{\M_{1,1}}\psi_1=\int_{\M_{1,1}}\lambda_1=1/24$ gives the scalar
\[
       \frac1{48}\int_X\big((3-d)c_d(T_X)-2c\,c_{d-1}(T_X)\big).
\]
Thus $V$ enters \eqref{eq:scalar} with a plus sign, while
$\mathbb E^\vee$ gives a minus sign in its geometric value.
In the preprint \cite{JT}, Conjecture~3.2 has $sU-V$ and
Conjecture~A.1(2) gives the opposite sign for $V$. The two
changes cancel in Conjecture~3.2$'$. On $\bP^1$ we have
$s=1$, $U=1/12$ and $V=-1/12$, so the scalar vanishes
as predicted by the eigenvalues $\pm1/2$ of $\mu$.
Section~\ref{sec:direct} proves the Chern number identity
independently.
\end{rem}

\begin{proof}[Deduction of Theorem~\ref{thm:main} from Theorem~\ref{thm:res}]
Proposition~\ref{prop:conditional} and Lemma~\ref{lem:coeff} give the
stable coefficients. The genus zero calculation above and
Corollary~\ref{cor:scalar} give the two terms without derivatives in
\eqref{eq:L}.
\end{proof}

\section{Differential forms and a trace}\label{sec:integration}

We express an invariant as a trace supported on the zero
locus of a section. For a bundle $D$ of rank $n$ with section
$u$ the Koszul complex
\[
   \cdots\longrightarrow\wedge^2D^\vee
     \xrightarrow{\iota_u} D^\vee\xrightarrow{\iota_u}\cO
\]
is exact off this locus and projects to $\det D^\vee[n]$.
For the tangent bundle of a smooth proper variety, projection
followed by Serre trace integrates the $(n,n)$ component when
$u=0$. We extend these constructions to two-term complexes.

\subsection{Conventions on complexes}\label{sec:conventions}
We use cohomological indexing. In particular, $U[1]$ for a bundle
$U$ has its nonzero term in degree $-1$. The fiber and cofiber of a
morphism $v\colon P\to Q$ are related by the triangle
\[
             \fib(v)\longrightarrow P\longrightarrow Q
                         \longrightarrow\fib(v)[1]=\Cone(v).
\]
A map into a fiber includes a specified homotopy of the composite
to zero.
Our model for $\Cone(v)$ is $Q\oplus P[1]$, with differential
$(y,x)\mapsto(\dd_Qy+v x,-\dd_P x)$. In particular, in the
triangle of a short exact sequence the arrow to the shift of the
subcomplex is represented by the \emph{negative} of the differential
of a lift, modulo the lifted differential of the quotient. Indeed in
the cone of the inclusion a lift $y$ of a cycle gives the cycle
$(y,-\dd y)$. A backward rotation introduces a second minus sign.
For a two-term complex $D=[D^0\to D^1]$ its rank is
$\rk D^0-\rk D^1$, and $\det D=\det D^0\tn(\det D^1)^\vee$.
We use the graded determinant $\dgdet P=\det(P)[\rk P]$, with
the commutativity signs for graded lines. In particular
$\det D^\vee[n]$ denotes $(\det D)^\vee[n]$ when $n=\rk D$.

For traces we use derived Deligne--Mumford stacks in characteristic
zero. Write $\bL_Y$ for the cotangent complex and
$\bT_Y=\bL_Y^\vee$. Quasi-smoothness means that $\bL_Y$ is
perfect of Tor amplitude $[-1,0]$. Locally $Y$ is a derived
zero locus in a smooth scheme. Its functions form the Koszul
algebra of the equations, with $H^0$ the functions on the
classical truncation $t_0Y$.

Unless specified otherwise, pullbacks, tensor products
and fiber products are derived. We use the classical fiber
product $t_0(Y_1\times_Y Y_2)$ for node labels
(Section~\ref{sec:impose}) and for inertia and automorphism
groups (Section~\ref{sec:inertiaRR}). The equations imposing
the nodes are pulled back in the derived sense.

For a perfect complex $D$ put
\[
 \cA^p(D)=\Sym^p(D^\vee[1])=(\wedge^pD^\vee)[p]\quad (p\geq0),\qquad
 \cA^p(D)=0\quad (p<0).
\]
In $\cA(D)=\bigoplus_{p\geq0}\cA^p(D)$ we call $p$ the
exterior degree or weight. A class of type $(p,q)$ on a
smooth stack $P$ belongs to $H^{q-p}(P,\cA^p(\bT_P))$,
where $H$ denotes hypercohomology. Given $Y\to P$, a map
$D\to\bT_P|_Y$ pulls this class back to $H^{q-p}(Y,\cA^p(D))$.
Scaling the map by $w$ multiplies the class by $w^p$, one
factor for each cotangent direction.

Write $u\in\check C^q(\Omega_P^p)$,
$v\in\check C^{q'}(\Omega_P^{p'})$ and let $u\smile v$
denote the \v Cech cup product followed by exterior
multiplication in the indicated order. We totalize with
differential $\delta+(-1)^q\dd_{\rm int}$. Passing to
$\Omega_P^p[p]$ multiplies $u$ by $(-1)^{pq}$. The product
in the shifted complex has the sign $(-1)^{p q'}$, so on
ordinary Hodge representatives it is
\[
                  u\cdot v=(-1)^{q p'}u\smile v .
\]
Indeed the exponent after undoing the shifts is
$pq+p'q'+p q'+(p+p')(q+q')\equiv q p'\pmod 2$.
The parity $q-p$ agrees with $p+q$ in \eqref{eq:pot}.

For a line with frames $e_\nu=g_{\mu\nu}e_\mu$ we use
$\dd\log g_{\mu\nu}$ for its first Chern class in
$H^1(\Omega^1)$. Appendix~\ref{app:hodge} compares this
product and this class with complex cohomology.

\subsection{The homomorphism to the determinant}\label{sec:epsilon}

For $D$ perfect of Tor amplitude $[0,1]$ and rank $n$ on $Y$,
let
\[
 p\colon\bV(D)=\Spec_Y\Sym D^\vee\longrightarrow Y,\qquad
 z\colon Y\longrightarrow\bV(D)
\]
be its total space and zero section, respectively. Given a section
$u$ of $D$, we use the same letter for the corresponding map to
$\bV(D)$. Put
\begin{equation}\label{eq:Koszul}
                    K(D,u)=u^*z_*\cO_Y .
\end{equation}
To compute this derived intersection, resolve the augmentation
of $\Sym D^\vee$ by adjoining $D^\vee[1]$ with differential
to the original generators. The combined complex of generators
is contractible. Pulling back along $u$ gives the terms
$\cA^j(D)$ with the additional differential of contraction by $u$.
For $D=[D^0\to D^1]$, besides the exterior generators from
$(D^0)^\vee[1]$ there are \emph{even} generators from $(D^1)^\vee[2]$.
Their symmetric powers cannot in general be dropped.

\begin{lem}\label{lem:eps}
There is a natural homomorphism
\begin{equation}\label{eq:eps}
           \epsilon_{D,u}\colon K(D,u)\longrightarrow\det D^\vee[n].
\end{equation}
It commutes with base change and is multiplicative for direct sums.
For $u=0$ it is zero outside weight $n$. We write
\[
             \epsilon_D\colon\cA^n(D)\longrightarrow\det D^\vee[n]
\]
for the remaining component. If $n<0$ the entire homomorphism for
the zero section is zero.
\end{lem}

\begin{proof}
Write $z^!$ for the right adjoint of $z_*$, computed by relative
module Hom. By \eqref{eq:lin} in Appendix~\ref{app:linear},
\[
                  z^!p^*(\det D^\vee[n])\simeq \cO_Y.
\]
Take the adjoint of $1$ and pull back along $u$. This defines
\eqref{eq:eps}. The calculation in the appendix gives the base
change and direct sum assertions. In particular it does not require
the augmentation module to be perfect over $\Sym D^\vee$.

Under scalar multiplication the linear functions on $D$ have
weight one, in the convention of pullback of functions. The
determinant in \eqref{eq:eps} has weight $n$. At $u=0$ the
source $\cA(D)$ has only nonnegative weights, proving both
assertions about the zero section.
\end{proof}

\begin{lem}\label{lem:fiber}
Suppose $F=\fib(D\to U)$, where $U$ is a bundle of rank $b$.
On forms pulled back from $D$ the homomorphism $\epsilon_F$ is
exterior multiplication by the $b$ equations $U^\vee\to D^\vee$,
followed by $\epsilon_D$, with the determinant factor $\det U$.
\end{lem}
\begin{proof}
The derived zero of $\bV(D)\to\bV(U)$ is $\bV(F)$.
Factor its zero section through
\[
       H_0=Y\times_{\bV(D)}\bV(F)=Y\times_{\bV(U)}Y .
\]
The map $H_0\to\bV(F)$ is the pullback of the zero section
of $\bV(D)$. For $Y\to H_0$ use the exterior pairing on
$\cO_{H_0}=\cA(U)$. Write $f\colon D\to U$ for the given
map and choose a local generator $\tau$ of $\det U^\vee[b]$.
Under $\cA(U)\to\cA(D)$ its image $f^*\tau$ is the ordered
product of the shifted equations. The calculation with the
two resolutions in Appendix~\ref{app:linear} gives
\[
             x\longmapsto (x\wedge f^*\tau)\tn\tau^\vee
\]
before applying $\epsilon_D$. The entire factor
$f^*\tau\tn\tau^\vee$ has degree zero. Moving only the
exterior product past $x$ would give the sign $(-1)^{b|x|}$.
Since $\cA(F)=\cA(D)\tn_{\cA(U)}\cO_Y$, composition with
the first adjunction proves the lemma.
\end{proof}

\subsection{A line in the source}\label{sec:homog}

\begin{lem}\label{lem:homog}
Let $L$ be a line, let $u\colon L\to D$, and put $E=\Cone(u)$.
Suppose $n=\rk D\geq0$. The composite
\begin{equation}\label{eq:homogenization}
 \cA^n(E)\longrightarrow K(D\tn L^\vee,u)\tn L^{-n}
                   \xrightarrow{\epsilon}\det D^\vee[n]
\end{equation}
is restriction to $\cA^n(D)$ followed by $\epsilon_D$. In a frame
of $L$ the first arrow sets the extra polynomial generator of the
cone equal to $1$. Restriction to $\cA^n(D)$ sets it equal to $0$.
\end{lem}
\begin{proof}
Tensor $u$ by $L^\vee$ to obtain a section
$u'\colon\cO_Y\to D'=D\tn L^\vee$ with cofiber
$E'=E\tn L^\vee$. Use the global coordinate $v$ on
$\bA^1_Y$ and the section $vu'$ of the pullback of $D'$.

Push $K(D',vu')$ forward to $Y$ and give $v$ weight one.
The resulting algebra is $\cA(E')$. Indeed the cone
adds a degree zero generator $v$ and the differential
on $\cA(D')[v]$ adds $v$ times contraction with $u'$.
Its weight $n$ part $\cA^n(E')$ has terms
\[
                   v^{n-j}\cA^j(D'),\qquad 0\leq j\leq n .
\]
By equivariance in Lemma~\ref{lem:eps} this part maps to
weight $n$ of $\det(D')^\vee[n]\tn\cO_Y[v]$. The determinant
itself has weight $n$, so only the constant coefficient
occurs. The two evaluations of the resulting morphism at
$v=0$ and $v=1$ therefore agree on $Y$.

By base change, at $0$ we project to $j=n$ and apply
$\epsilon_{D'}$, and at $1$ we obtain $\epsilon_{D',u'}$
after setting $v=1$. Tensor by $L^{-n}$. Since
$\cA^j(D')=\cA^j(D)\tn L^j$, the source becomes
$\cA^n(E)$ and term $j$ carries $L^{j-n}$. The target
becomes $\det D^\vee[n]$. The weight $n$ equivariance of
$\epsilon_D$ identifies $\epsilon_{D'}\tn L^{-n}$ with
$\epsilon_D$ by descent along the frame bundle of $L$.
This proves \eqref{eq:homogenization}.
\end{proof}

\subsection{The trace and the virtual class}\label{sec:traces}
For $Y$ proper and quasi-smooth of virtual dimension $n$ put
$K_Y=\dgdet\bL_Y$. We use the Serre trace
\[
                \Tr_Y\colon H^0(Y,K_Y)\longrightarrow\bC
\]
when $Y$ admits a finite representable quasi-smooth map,
unramified on truncations, to a smooth proper Deligne--Mumford
stack with projective coarse space. Appendix~\ref{app:dual}
constructs this trace and proves its composition rule.

For $n\geq0$, Proposition~\ref{prop:comparison} identifies
$\Tr_Y\epsilon_{\bT_Y}$ on ambient $(n,n)$ classes with
virtual integration. Appendix~\ref{app:ambient} supplies
ambient lifts of the evaluation and cotangent classes.

If $D$ is perfect of Tor amplitude $[0,1]$ and rank $n$,
an isomorphism $\det D\simeq\det\bT_Y$ identifies the target
of \eqref{eq:eps} with $K_Y$. To use \eqref{eq:comp} we
first reduce the resulting trace to one for a tangent complex.

\subsection{The diagonal with a deformed differential}\label{sec:diag}

Put $Y=Y_\lambda$. Use $\iota$ to identify the second sector
with $Y$, both in $f_B$ and on cohomology. We write
$\bar\Delta_{\xi,\lambda}$ for the diagonal of $Y$ with the
summand of first holomorphic degree $p$ multiplied by $\xi^p$.
In the notation of Section~\ref{sec:nodal},
\begin{equation}\label{eq:rigid}
 \bar\Delta_{\xi,\lambda}
   =\frac1{\oi}\sum_{\lambda(a)=\lambda,\,b}
              \xi^{p_a}\eta^{ab}\phi_a\tn\phi_b,\qquad
 \Delta_w\big|_{Y_\lambda\times Y_{\lambda^\vee}}
              =\oi w^\al\bar\Delta_{w,\lambda}.
\end{equation}
Given two maps $f_A,f_B\colon R\to Y$ with $R$ as in
Section~\ref{sec:traces}, form the derived Cartesian square
\[
 \begin{CD}
 Z @>{f}>> Y\\
 @V{i}VV @VV{\delta}V\\
 R @>{(f_A,f_B)}>> Y\times Y ,
 \end{CD}
\]
where $\delta$ is the diagonal. On $Z$ put
\[
 D_\xi=\fib\big(\bT_R|_Z\xrightarrow{\;\xi\,\dd f_A-\dd f_B\;}f^*T_Y\big).
\]
Here $\xi$ can be a scalar or a unit in a truncated power series ring.
The square identifies both pullbacks of $T_Y$ with $f^*T_Y$.
We have $D_1=\bT_Z$ and the fiber triangles identify
$\det D_\xi$ with $\det\bT_Z$.

\begin{prop}\label{prop:diag}
For $n=\vdim R-\dim Y$ and
$\theta\in H^0(R,\cA^n(\bT_R))$, we have
\begin{equation}\label{eq:weighted}
 \Tr_Z\epsilon_{D_\xi}(\theta)=
    \Tr_R\epsilon_{\bT_R}
       \big(\theta\,(f_A,f_B)^*\bar\Delta_{\xi,\lambda}\big).
\end{equation}
On the left we use the map $D_\xi\to\bT_R|_Z$ to pull back the
cotangent factors.
\end{prop}
\begin{proof}
We recall how the diagonal occurs on the right. Write $b=\dim Y$.
Take the top exterior power of the conormal map
\[
        \Omega_Y\longrightarrow\delta^*\Omega_{Y\times Y},
                 \qquad h\longmapsto(h,-h).
\]
With the dual determinant this gives a section of
$\delta^*\Omega^b_{Y\times Y}\tn\det T_Y$. Its image by the
duality counit in $H^b(Y\times Y,\Omega^b_{Y\times Y})$
is the diagonal class, by \eqref{eq:ch} and the codimension $b$
calculation of Appendix~\ref{app:comparison}. These apply since
the diagonal of a separated Deligne--Mumford stack is finite
and unramified.

Apply $\wedge^b(\xi\,\id\oplus\id)$ to the ambient cotangent bundle.
By the projection formula we may do so before the counit. In the
K\"unneth decomposition the effect is multiplication by $\xi^p$
on the first exterior degree $p$. Equivalently we have replaced the
conormal map by $h\mapsto(\xi h,-h)$.

Pull back this entire construction by $(f_A,f_B)$. The counit pulls
back to the one for $i$ by finite duality and derived base change,
as in Appendix~\ref{app:finite}. The new cotangent map, followed
by the map to $\bL_R|_Z$, is dual to
$\xi\,\dd f_A-\dd f_B$. Lemma~\ref{lem:fiber} now identifies
exterior multiplication by its top power followed by $\epsilon_{\bT_R}$
with $\epsilon_{D_\xi}$ on the indicated forms. Applying the trace
composition rule proves \eqref{eq:weighted}.
\end{proof}

For example, take $R=Y$, $f_A=f_B=\id$. Contraction with
the weighted diagonal gives
\[
             \Tr_Z\epsilon_{D_\xi}(1)
                   =\sum_{p,q}(-1)^{p+q}\xi^p h^{p,q}(Y).
\]
For $Y=\bP^1$ this gives $1+\xi$, hence the Euler
characteristic $2$ at $\xi=1$. Replacing the two maps on
the derived self-intersection by one strict map on the
truncation would give zero difference of differentials
at $\xi=1$ and miss this contribution.

\section{A residue calculation for a section}\label{sec:loc}

We calculate \eqref{eq:eps} near the intersection of one or
two divisors. For a section $qv$ on the affine line, $v$ a
unit, dividing the Koszul generator by $v$ gives differential
$q$ and top projection $1/v$. In families the denominator
also records the changes of generators.

\subsection{Modification along divisors}
Let $Y$ be quasi-smooth of finite type and of finite
cohomological dimension for quasi-coherent complexes.
Let $u$ be a section of a perfect complex $D$ on $Y$ of
amplitude $[0,1]$ and rank $N$. We use
$\ell=1$ or $2$ labelled derived Cartier divisors
$i_j\colon Y_j\to Y$, with normal lines $N_j$, and put
\[
        i\colon Z=Y_1\times_Y\cdots\times_Y Y_\ell
                        \longrightarrow Y .
\]
A derived Cartier divisor is locally the derived zero of a line
bundle section. Thus $i_{j*}\cO_{Y_j}$ has the local model
$[\cO_Y\xrightarrow{q_j}\cO_Y]$ in degrees $-1,0$.

Let $D|_{Y_j}\to B_j$ be morphisms to lines. We call them
smoothing quotients, although we require no surjectivity on
tangent spaces. Put
\[
 \begin{split}
  M_j&=B_j\tn N_j^\vee,\\
  D^\ell&=\fib\left(D\longrightarrow\bigoplus_j i_{j*} B_j\right),\\
  D_Z&=\fib\left(D|_Z\longrightarrow\bigoplus_j B_j|_Z\right).
 \end{split}
\]
We call $D^\ell$ the logarithmic modification of $D$. The
restriction to $Z$ fits into a triangle
\begin{equation}\label{eq:normal}
        \bigoplus_j M_j|_Z\longrightarrow D^\ell|_Z
                    \longrightarrow D_Z\longrightarrow
                     \bigoplus_j M_j|_Z[1].
\end{equation}
Indeed the two-term resolution of $Y_j$ identifies the fiber
of $(i_{j*}B_j)|_Z\to B_j|_Z$ with $M_j|_Z[1]$. Comparing the
two defining fibers gives \eqref{eq:normal}. Both $D_Z$ and
$D^\ell$ have amplitude $[0,1]$, as is also seen in the local
presentation in Lemma~\ref{lem:triangle}.

Fix a lift $u^\ell$ of $u$ to $D^\ell$ and a nullhomotopy
of its image $u_Z$ in $D_Z$. By \eqref{eq:normal} these data
give sections $\nu_j$ of $M_j|_Z$. We call $\nu_j$ a unit
if it trivializes this line.

For each $j$ push out \eqref{eq:normal} by projection to $M_j$.
This gives an extension of $D_Z$ by $M_j$ with a lifted section.
After identifying $K(D_Z,u_Z)$ with $K(D_Z,0)$, put
\begin{equation}\label{eq:Eulerclass}
 e_j=\nu_j+\kappa_j\quad\text{in}\quad
             H^0(Z,K(D_Z,0)\tn M_j).
\end{equation}
Here $\kappa_j$ is the connecting form. Filter the Koszul
algebra of the extension by the extra exterior generator
dual to $M_j$. The differential of a lift has scalar term
$\nu_j$. Its linear term in $D_Z^\vee[1]$, together with
differences of lifts, gives $\kappa_j$. Thus the \emph{backward}
boundary is multiplication by $e_j$. For the sign see
Section~\ref{sec:normalchar}.

\begin{lem}[Residue formula]\label{lem:loc}
Work near $Z$ and assume that $u$ has no other zeros there. Suppose
the above lift and nullhomotopy are given and every $\nu_j$ is a
unit. For two divisors assume also that the lifted sections for the
successive single modifications are nonzero at $Z$. Then restriction
is an equivalence
\begin{equation}\label{eq:restrict}
                      K(D,u)\xrightarrow{\ \sim\ }i_*K(D_Z,0)
\end{equation}
near $Z$. Under this equivalence, the contribution of $Z$ to
$\epsilon_{D,u}(\theta)$ is obtained by applying $\epsilon_{D_Z}$
to
\begin{equation}\label{eq:divide}
             \frac{\theta|_{K(D_Z,0)}}{\prod_{j=1}^\ell e_j}
\end{equation}
and then applying the counit for $i$. In particular only exterior
degree $N-\ell$ of \eqref{eq:divide} is used. The contribution
vanishes for $N-\ell<0$.
\end{lem}

The formula is an identity of morphisms. It commutes with
derived base change and tensoring by a perfect complex. Expand
$e_j^{-1}$ as $\nu_j^{-1}\sum_{a\geq0}(-\kappa_j/\nu_j)^a$.
This sum is finite in $H^0$. Indeed, let $c_Y$ bound the
cohomological dimension of $Y$. It also bounds that of $Z$, since
$i$ is affine and $i_*$ preserves upper cohomological bounds.
The term of exterior degree $m$ belongs to
$H^0(Z,\cA^m(D_Z)\tn M_j^\vee)$, which vanishes for $m>c_Y$
as $\cA^m(D_Z)$ is in degrees $\leq-m$.

\subsection{A triangle for a single modification}

Take $Z=Y_1$ and write $B,M$ for $B_1,M_1$. We work before
choosing the nullhomotopy of $u_Z$, so that the calculation
also applies at the first step for two divisors.

\begin{lem}\label{lem:triangle}
There is a triangle
\begin{equation}\label{eq:logtri}
 K(D,u)\longrightarrow K(D^\ell,u^\ell)\longrightarrow
       i_*(K(D_Z,u_Z)\tn M^\vee)[1]\longrightarrow K(D,u)[1].
\end{equation}
Write $\partial$ for the first map after rotating this triangle
backwards and $r_1$ for restriction from $K(D,u)$ to the algebra
on $Z$. Then $r_1\partial$ is multiplication by the class of the
extension with section in \eqref{eq:normal}.
\end{lem}
\begin{proof}
The first arrow is pullback. On $Z$, \eqref{eq:normal}
filters $K(D^\ell,u^\ell)|_Z$ with submodule $K(D_Z,u_Z)$
and quotient $K(D_Z,u_Z)\tn M^\vee[1]$. The second arrow
takes the coefficient of the extra exterior generator,
i.e.\ restricts and projects to this quotient. The first
arrow factors on $Z$ through the submodule, giving the
nullhomotopy of the composite.

To check the cofiber work on an affine chart, trivialize
the lines and write $D=[A^0\to A^1]$. The functional
$A^0|_Z\to B$ lifts since $A^0$ is locally free and
$H^0(\cO_Y)\to H^0(\cO_Z)$ is surjective. Adjoin
$[\cO\xrightarrow{1}\cO]$ and add its nullhomotopic
projection in degree zero to make the functional a
projection onto a line. For a local equation $q$ of $Z$,
multiply the corresponding column $D_*$ by $q$. The map
to $D$ multiplies this line by $q$ and fixes the others.

In the chosen frame resolve $i_*B$ by $\cO[\zeta]\tn B$,
$\deg\zeta=-1$, $\dd\zeta=q$. The modified generator
maps to $q$ times the frame. Sending it to $\zeta$ times
the frame and the other generators to zero gives a
nullhomotopy, hence a map to the fiber defining $D^\ell$.
This is an equivalence. Indeed cancelling the identity
between the distinguished line in $A^0$ and the degree
zero term of the resolution leaves precisely $qD_*$
in place of $D_*$.

Filter the Koszul algebras increasingly by the number of even
generators dual to $A^1$. These have degree $-2$, so the
filtration is finite in each degree in a connective affine
model. On $Z$ the homotopy $\zeta D_*$ of $qD_*$ corrects a
lift of an even generator by a multiple of the extra exterior
generator, of lower filtration.

Write $b,b'$ for the distinguished exterior generators
before and after modification. On the associated graded the
map is the identity on terms without $b$ and sends $b$ to
$q b'$. Modulo the subalgebra without $b'$, the dual column
homotopy is represented by $\zeta b'$. Indeed
$\dd(\zeta b')=q b'-\zeta\,\dd b'$ and the second term has no
$b'$. Thus the two terms of the cone of multiplication by $q$
map to the coefficients of $b'$ and of $\zeta b'$, respectively,
with the cone sign. This is the full Koszul resolution of the
restriction. For instance, if $q$ is identically zero one must
still retain the second of these terms. This proves
\eqref{eq:logtri}, even if $q$ is a zero divisor on $t_0Y$.

Map \eqref{eq:logtri} to the triangle of the two-step
filtration on $Z$, pushed forward by $i$. On the quotient
this map is the identity. Naturality therefore identifies
$r_1\partial$ with the backward boundary of the filtration.
By Section~\ref{sec:conventions} this is multiplication by the
differential of a lift of the additional exterior generator.
\end{proof}

\subsection{Compatibility with the determinant}\label{sec:res-trace}

\begin{lem}\label{lem:counit}
In the notation of Lemma~\ref{lem:triangle}, we have
\begin{equation}\label{eq:res-trace}
 \epsilon_{D,u}\partial =
 \left[\,i_*\big(\det D_Z^\vee[N-1]\tn M^\vee\big)
             \longrightarrow\det D^\vee[N]\,\right]\circ
                  i_*(\epsilon_{D_Z,u_Z}\tn 1).
\end{equation}
The arrow in brackets is the Cartier counit.
\end{lem}

\begin{proof}
Put $G=\det D^\vee[N]$. Taking determinants of the fiber sequence
defining $D_Z$ gives
\[
 i^!G=i^*G\tn N_1[-1]
      =\det D_Z^\vee[N-1]\tn B^\vee\tn N_1
      =\det D_Z^\vee[N-1]\tn M^\vee.
\]
To fix the normalization we compare two functions and use
two deformations to reduce to a calculation on a line.

\step{The universal section}
Make the construction over $V=\bV(D^\ell)$, with its universal
lifted section. All the maps in \eqref{eq:res-trace} are obtained
from the universal ones by pullback along $u^\ell$. Write
$V_Z=V\times_Y Z$. On $V_Z$ the zero of the projected universal
section of $D_Z$ is
\[
               j\colon H=\bV_Z(M)\longrightarrow V_Z
\]
by \eqref{eq:normal}. Thus the source of $\partial$ is the
pushforward of $\cO_H\tn M^\vee$ to $V$. Use the Cartier adjunction
for $V_Z\to V$. The factors $M^\vee$ on the two sides cancel. For
the remaining adjunction observe that $V_Z\to\bV_Z(D_Z)$ is
locally the projection of a product with the line $M$.
Indeed \eqref{eq:normal} is an extension by $M$, split locally
since $D_Z$ has amplitude $[0,1]$. The map $j$ is the pullback of
the zero section of $\bV_Z(D_Z)$. Thus \eqref{eq:lin} gives
\[
 R\operatorname{Hom}_{V_Z}
    (j_*\cO_H,\det D_Z^\vee[N-1])\simeq R\Gamma(H,\cO_H).
\]
Here and below we omit pullbacks of the coefficient lines.

The right hand side of \eqref{eq:res-trace} corresponds to
$1$. Under scaling of the universal section the extra
generator in the source of $\partial$ has weight one.
The determinants of $D_Z^\vee$ and $D^\vee$ have weights
$N-1$ and $N$, respectively. Hence the function on the
left has weight zero.

To use this invariance here and in the two deformations
below, split the polynomial algebra of $H\to Z$ before
taking derived global sections. We have
\[
          \Sym M^\vee=\cO_Z\oplus\bigoplus_{m>0}(M^\vee)^{\tn m}.
\]
Let $[2]$ denote multiplication by $2$ on the line.
On the second summand $[2]^*-\id$ has inverse
$(2^m-1)^{-1}$ in degree $m$. It is therefore invertible
also after applying $R\Gamma$. Thus the invariant function
comes from $H^0(Z,\cO_Z)$.

\step{Deformation to the normal line}
We use the deformation of the quasi-smooth immersion $Z\to Y$ to its
normal bundle, with its base change property
\cite[Theorem 4.1.13]{KR}. In a line presentation with equation
$q$ this is the derived equation
\[
                           q=\tau w
\]
in the total space of the line times $\bA^1_\tau$. The divisor
$w=0$ is $Z\times\bA^1$. The fiber at $1$ recovers the given pair
and at $0$ we have the zero section of the normal line on $Z$.
Pull $D$ back to the deformation space. On the divisor use the
pullback of $D|_Z\to B$. Form its modification and repeat the
universal construction there.

The Cartier resolution and \eqref{eq:lin} give compatibility
of the triangle, determinant maps and adjunctions with
restriction to the fibers. Scaling $\tau,w$ with weights
$1,-1$ fixes the function on $Z\times\bA^1_\tau$, since
the normal characters in $M^\vee$ and $i^!G$ cancel.
Applying the same argument to the trivial line shows that
the values at $\tau=0,1$ agree.

\step{Splitting the quotient}
Over the normal line all the data for $D$ are pulled back from
$D_Z\to D|_Z\to B$ on $Z$. Multiply the extension map
$B\to D_Z[1]$ by a parameter and take its fiber. This family of
triangles is equivariant for scaling the parameter and $D_Z$ with
the same weight, fixing $B$. The determinants of $D_Z$ occur with
the same character on both sides. Constancy in the parameter
therefore reduces us to $D_Z\oplus B$ with projection to $B$.

\step{The backward boundary}
To keep track of the shifts we retain the common factor
$P=K(D_Z,u_Z)$ pulled back from $\bV_Z(D_Z)$, ordering
the remaining line last in exterior products and determinants.
Write $q$ for the normal coordinate in $N_1$ and $v$ for the
component of the universal lift in $M=B\tn N_1^\vee$.
In degrees $-1,0$ put
\[
 K=[B^\vee\xrightarrow{qv}\cO],\qquad
 K'=[M^\vee\xrightarrow{v}\cO],\qquad
 C=[B^\vee\xrightarrow{q}M^\vee].
\]
Thus $P\tn C$ represents the source of $\partial$ by the
Cartier resolution. The first map $f\colon P\tn K\to P\tn K'$
of \eqref{eq:logtri} is the identity on $P$ and sends
a local generator $b$ of $B^\vee$ to $q b'$ for a frame
$b'$ of $M^\vee$. Denote these frames in $C$ by $b_0,m_0$.

By Section~\ref{sec:conventions} the differential of
$\Cone(f)[-1]$ is $(y,x)\mapsto(-\dd y-fx,\dd x)$,
with the primed term first. For $p$ homogeneous in $P$
write $\sigma=(-1)^{|p|}$ and omit tensor signs. The map
to $P\tn C$ in Lemma~\ref{lem:triangle} is
\[
        (p b',0)\longmapsto\sigma p m_0,\qquad
        (0,p b)\longmapsto-p b_0 .
\]
It kills the two unit summands. The first formula takes
the coefficient of $b'$, with the shift past $p$. The
second uses the homotopy for $q m_0=\dd b_0$ with the
cone sign. A section is given by
\[
 s(p b_0)=(0,-p b),\qquad
 s(p m_0)=(\sigma p b',-v p).
\]
These formulas are intrinsic, using the identity maps
of the lines and contraction by $v$. To check the
differential we compute
\[
 \begin{aligned}
 \dd s(p b_0)&=(q p b',-(\dd p)b-\sigma qv p)=s(\dd(p b_0)),\\
 \dd s(p m_0)&=(-\sigma(\dd p)b',-v\dd p)=s(\dd(p m_0)).
 \end{aligned}
\]
The kernel of the retraction is the shifted cone of
$\id_P$ on the unit summands, contracted by
$(y,x)\mapsto(0,-y)$. Thus $s$ is a homotopy inverse.

The backward boundary is minus projection to $x$. On
the section $s$ this gives
\[
       P\tn C\xrightarrow{\;\id_P\tn(\id,v)\;}P\tn K .
\]
Projection to $B^\vee[1]$ in the last factor has sign $+1$.
To compare with the Cartier counit, apply $\epsilon_{D_Z,u_Z}$.
Moving the Cartier generator past the resulting line of
degree $-(N-1)$ gives $(-1)^{N-1}$. The counit with
coefficient $G$ of degree $-N$ gives $(-1)^{N+1}$ by
Appendix~\ref{app:finite} in rank one. The signs cancel,
proving \eqref{eq:res-trace}.
\end{proof}

\begin{proof}[Proof of Lemma~\ref{lem:loc}]
Where the modified section is nonzero, some degree $-1$
Koszul generator has invertible differential locally. Dividing
the generator by its differential gives a primitive of $1$,
so the middle term of \eqref{eq:logtri} vanishes there.
In the one-divisor case $M\to D^\ell|_Z$ is injective on $H^0$ on geometric fibers by the
amplitude of $D_Z$. Hence the unit $\nu_1$ suffices. Now $\partial$
is invertible, and $r_1\partial$ is multiplication by $e_1$ by
Lemma~\ref{lem:triangle}. Substituting $\partial e_1^{-1}$ for
$r_1^{-1}$ in Lemma~\ref{lem:counit} proves the assertion.

For two divisors use $Y_1$ in $Y$, then $Z$ in $Y_1$.
Since the two fibers commute, the second smoothing quotient
restricts to the fiber of the first. On $Z$ the second
modification is the pushout of \eqref{eq:normal} by projection
to $M_2$. Its lifted section is nonzero since $\nu_2$ is a
unit. By the hypothesis on the first modification and the
one-divisor argument, both connecting maps
$\partial_1,\partial_2$ are equivalences near $Z$.

Denote the restriction maps by $r_1,r_2$ and the first connecting
class on $Y_1$ by $e'_1$. Omitting the pushforwards and line factors
from the notation, we have
\[
             r_2r_1\partial_1\partial_2
                 =r_2(e'_1)e_2=e_1 e_2
\]
as a multiplication operator. The first equality uses that $r_2$
is a homomorphism of algebras. For the second, pull back the first
extension to the fiber of the second quotient. This is the
pushout of the simultaneous extension by projection to $M_1$.
The specified lift and nullhomotopy restrict to the ones defining
$e_1$. Only on $Z$ do we need both Euler factors to be invertible.
We can now apply \eqref{eq:res-trace} twice. By transitivity of
the counits the resulting map is the counit for $i$. Exchanging
the two directions introduces the same signs in the exterior
products and in the graded determinants. Finally
Lemma~\ref{lem:eps} at the zero section of $D_Z$ selects weight
$N-\ell$. This proves the lemma.
\end{proof}

\subsection{Excision and unordered nodes}\label{sec:unordered}

Put $K=K(D,u)$ and $G=\det D^\vee[N]$. Suppose the support
of $K$ is a finite disjoint union of closed pieces. For each
piece remove all the others. Since $K$ is acyclic on the
overlaps, descent expresses $\op{Map}_Y(K,G)$ as the product
of the mapping spaces on these opens. The traces add.

\step{Excision}
Work near one such piece $W$. Let $U\to Y$ be representable
and \'etale, inducing an isomorphism over $W$. We claim that
restriction gives an equivalence
\[
 \op{Map}_Y(K,G)\ \xrightarrow{\ \sim\ }\
                 \op{Map}_U(K|_U,G|_U).
\]
In the \v Cech diagram for $U$ and $Y\setminus W$ only
$U^{\times_Y r}$, $r\geq1$, meet the support. The small
diagonal in each is open by the unramified diagonal criterion
on a presentation
(\href{https://stacks.math.columbia.edu/tag/05W1}{Stacks Project,
Tag 05W1}) and contains the inverse image of $W$.
Cover the product by this diagonal and the complement of
that inverse image. Since $K$ vanishes on the complement,
restriction to the diagonal is an equivalence on mapping
spaces. These restrictions identify the diagram with a
constant one, compatibly with faces and degeneracies.
The diagonal need not be closed.

\step{The unordered pair}
Let $i\colon Z\to Y$ impose an unordered pair of nodes.
Write $q\colon\mathcal N\to Z$ for the family of individual
nodes and $p\colon\widetilde Z\to Z$ for the torsor of
orderings, with involution $\tau$. Choosing the first node
identifies these two finite \'etale covers of degree two.

We use a representable \'etale map $\varpi\colon U_{\rm ord}\to Y$
fitting into a Cartesian square
\[
 \begin{CD}
 \widetilde Z @>{\widetilde i}>> U_{\rm ord}\\
 @V{p}VV @VV{\varpi}V\\
 Z @>{i}>> Y .
 \end{CD}
\]
Suppose $\widetilde Z$ is open and closed in the intersection
of two labelled derived Cartier divisors on $U_{\rm ord}$.
Remove the complementary closed part from $U_{\rm ord}$
and assume the hypotheses of Lemma~\ref{lem:loc} near
$\widetilde Z$. We do not require $\varpi$ to be finite.

On $\mathcal N$ write $B_q$ for the smoothing quotient
and $N_q$ for the normal line. The normal bundle of $i$
is $q_*N_q$ and
\[
       D_Z=\fib\big(D|_Z\longrightarrow q_*B_q\big).
\]
Indeed $p^*$ splits each pushforward into the two labelled
lines exchanged by $\tau$. The lift and nullhomotopy of
Section~\ref{sec:null} are independent of the order and give
$i^*K\to K(D_Z,0)$ on $Z$. Its adjoint \eqref{eq:restrict}
is an equivalence near $Z$ since this can be checked after
pullback to $U_{\rm ord}$.

\step{Descent of the Euler factors}
Put $M_q=B_q\tn N_q^\vee$. Its norm is the line
\[
 M_Z=\op{Nm}_q(M_q)
     =\det(q_*B_q)\tn\det(q_*N_q)^\vee,
 \qquad p^*M_Z=M_1\tn M_2 .
\]
Indeed the two signs of transposition in the determinants
cancel, leaving the ordinary exchange of the line factors.
By the fiber sequence for $D_Z$ and the normal bundle formula,
\[
        i^!G=i^*G\tn\det(q_*N_q)[-2]
             =\det D_Z^\vee[N-2]\tn M_Z^\vee .
\]

The involution exchanges the extensions defining $e_1,e_2$,
so their product is invariant. Put
\[
 e_Z=\tfrac12\Tr_p(e_1e_2)\in H^0(Z,K(D_Z,0)\tn M_Z).
\]
Since $\widetilde Z\times_Z\widetilde Z$ is the union of the
disjoint graphs of $1,\tau$, we have $p^*\Tr_p=1+\tau^*$.
Thus $p^*e_Z=e_1e_2$. The same average of $(e_1e_2)^{-1}$
gives the inverse by the projection formula.

\step{Comparison on the ordering cover}
Compare division by $e_Z$ followed by $\epsilon_{D_Z}$
with the adjoint of $\epsilon_{D,u}$ under \eqref{eq:restrict}.
After pullback by $p$ both maps have target
$p^*i^!G\simeq\widetilde i^!\varpi^*G$. By \'etale base change
for the Cartier counits, Lemma~\ref{lem:loc} on the single
neighborhood $U_{\rm ord}$ of Section~\ref{sec:impose}
identifies the maps on the \emph{whole} ordering cover.

Equality on separate charts would not suffice. For example,
a nonzero class in $H^1(\bP^1,\Omega^1_{\bP^1})$ gives a map
$\cO_{\bP^1}\to\Omega^1_{\bP^1}[1]$ vanishing on each
standard affine. For our finite \'etale cover the composite
\[
 i^!G\longrightarrow p_*p^*i^!G
       \xrightarrow{\ \frac12\Tr_p\ }i^!G
\]
is the identity. By adjunction $p^*$ is therefore injective
on $\operatorname{Hom}_Z(K(D_Z,0),i^!G)$, with no boundedness
assumption on the source. The maps agree on $Z$. By trace
composition the contribution of $Z$ is half that of
$\widetilde Z$.

\begin{rem}
A stratum of negative virtual dimension can be nonempty.
Let $X$ be a smooth projective variety of dimension four.
Take $g=2$, $\beta=0$, $n=0$ and $k=-1$, so $N=r=0$.
At a nonseparating node the normalized maps have truncation
$\M_{1,2}\times X$, since a degree zero map is constant.
After matching, the smoothing fiber has rank $-2$ and its
zero-section homomorphism vanishes by Lemma~\ref{lem:eps}.
\end{rem}

\subsection{Two local examples and the sign of the normal term}%
\label{sec:localchecks}
Consider first the derived zero of $q^2$ on the affine line, with
algebra $\bC[q,\eta]$, $\deg\eta=-1$, $\dd\eta=q^2$.
The Euler derivation taking $q,\eta$ to $q,2\eta$ vanishes at the
reduced point. On the derived divisor $q=0$ the remaining value
$2\eta$ is nonzero in the obstruction summand. This explains the
need for the nullhomotopy on the entire derived stratum.

Next take $\bC[x,y,\eta]$, $\deg\eta=-1$, $\dd\eta=xy$.
Use the divisors $x=0,y=0$, the complex with differential
$(y,\xi x)$ from a plane to a line, and the section $(\xi x,-y)$,
where $\xi$ is a unit. Let $c_x,c_y$ be the exterior
generators and take $z$ to be the negative of the shifted
dual generator for the line in degree one. Then
\[
   \dd c_x=\xi x,\qquad \dd c_y=-y,\qquad
   \dd z=yc_x+\xi xc_y,\qquad \deg z=-2 .
\]
The generators $\eta+xc_y$ and
$z-c_xc_y$ are closed. Eliminating the two contractible pairs
leaves an exterior generator and an even generator, just as for
$K(D_Z,0)$. Both equations are zero divisors on the ordinary space.

In the application $B_j=N_j$ before twisting. For local
equations $q_\nu=g_{\mu\nu}q_\mu$ the logarithmic covectors
satisfy
\[
               \dd\log q_\nu-\dd\log q_\mu=\dd\log g_{\mu\nu}.
\]
The $q_\mu$ are conormal frames. With the shift of
Section~\ref{sec:conventions} this difference represents the first
Chern class of the \emph{normal} line in the connecting form.
Thus a normal character $\lambda$ for a scalar automorphism
parameter $a$ gives the class $c_1(N_j)+\lambda a$. We will
calculate the character using the local equation of the curve.

One can check the relative sign on $\bP^1$ with the field
$z\partial_z$. For $\cO([0])$ use the frames $1/z,1$. A
degree zero cochain of the Koszul algebra has values $1,0$ on the
two affine charts and $-\dd\log z$ on their overlap. It is closed
since the \v Cech difference $-1$ cancels the signed contraction
of $-\dd\log z$. Homogenize by replacing $1,0$ by $a,0$ and the
field by $az\partial_z$. At $a=0$ the trace is
$\int_{\bP^1}c_1(\cO([0]))=1$. At $a=1$ the residue at zero has
numerator and normal derivative equal to $1$. The residue at
infinity vanishes. Exterior product with a top class of integral
one on $\bP^{N-1}$ gives the same check in rank $N\geq1$.

\section{Twisting the deformations of a pointed map}\label{sec:twist}

For stable data satisfying \eqref{eq:degree} we vary the
map from a line in Lemma~\ref{lem:homog} in a formal
parameter. This gives the Hodge weights in \eqref{eq:master}.

\subsection{The derived stable-map stack}\label{sec:derived}

Write $\mathfrak P$ for the stack of pointed balanced prestable
twisted curves with the prescribed marking indices. It is a
smooth Artin stack locally of finite type over $\bC$
\cite[Theorem 1.10]{Ols}, \cite[\S4.1]{AGV}. For its universal
curve $\mathfrak C$ take the derived mapping stack over
$\mathfrak P$ from $\mathfrak C$ to $X\times\mathfrak P$.
Restrict to the open locus of representable stable maps
of the given degree and sectors on the truncation. Including
$x$ gives the derived enhancement of $S$. We keep the
notation $S,S_-$ and $R$ for the resulting derived stacks.

To see algebraicity, work on a smooth atlas of $\mathfrak P$
by affines of finite type over $\bC$. Their rings are noetherian
$G$-rings with dualizing complexes. Both source and target are of
finite presentation. The source is flat and proper, hence formally
proper by \cite[Corollary 4.3.2 and Example 4.3.3(1)]{HLP}. The
target is smooth with finite, hence quasi-affine, diagonal.
We can therefore apply \cite[Theorem 5.1.1]{HLP} and descend
the mapping stack. The stable part is Deligne--Mumford
with proper truncation by \cite{AV,AGV}. For varieties see
\cite[\S2.2]{STV}.

Let $\pi\colon C\to S$ and $f\colon C\to X$ be universal.
With the curve fixed, a derivation with coefficients
in a module on $S$ is a derivation of $f$ with coefficients
in its pullback. Adjunction and the projection formula give
\[
                  \bT_{S/\mathfrak P}=R\pi_*f^*T_X .
\]

To check perfectness, first push $f^*T_X$ to the relative
coarse curve. In a quotient chart the averaging idempotent
$|G|^{-1}\sum_{g\in G}g$ cuts out a summand flat over the
base and compatible with base change, since the chart is flat
even at a node. Over an affine base the polarization of
Appendix~\ref{app:bundles} gives a finite affine cover of
the coarse curve with affine intersections. The alternating
\v Cech complex is bounded in \v Cech degree with flat terms,
so totalization commutes with derived base change. On the
truncation we obtain a bounded coherent complex by properness,
with fiber amplitude $[0,1]$ since the fibers are curves.
It is therefore perfect. The perfectness criterion over a
connective base gives the same conclusion on $S$.

Let $p\colon S\to\mathfrak P$ forget the map. The relative
cotangent complex $(R\pi_*f^*T_X)^\vee$ has amplitude
$[-1,0]$, so $p$ is quasi-smooth. The prestable tangent
also has amplitude $[-1,0]$. Stability kills
the degree $-1$ cohomology of the absolute tangent on geometric
fibers. Thus $S$ is quasi-smooth, of virtual dimension $N$.

Since $t_0S$ is quasi-compact, we may restrict $\mathfrak P$
to a smooth open substack of finite type containing the
image. On $t_0S$ the universal derivation gives
\[
   (R\pi_*f^*T_X)^\vee|_{t_0S}\longrightarrow
                    \bL_{t_0S/\mathfrak P}.
\]
This is the relative obstruction theory of
\cite[\S4.5]{AGV}, cf.\ \cite[\S2.2, p.~13]{STV} for
varieties. Since $p$ is of Deligne--Mumford type and the
base is classical, \cite[\S3.3]{Khan} identifies its
virtual pullback with that for this obstruction theory.
Since $\mathfrak P$ is smooth, functoriality for
$S\to\mathfrak P\to\Spec\bC$ \cite[Theorem~3.12]{Khan} gives
\[
                  [S]^\vir=p^![\mathfrak P].
\]
Thus Appendix~\ref{app:comparison} uses the usual virtual class
of stable maps.

\subsection{Two deformation complexes}

Let $D_0^{\rm pts}$ be the sum of the old marked gerbes on $C$,
and put $D_x^{\rm pts}=D_0^{\rm pts}+x$. We use the complexes
\begin{equation}\label{eq:deformations}
 F_J=\Cone\left(
   \RHom(\bL_{C/S},\cO_C(-J))
          \xrightarrow{\;\dd f\;} f^*T_X\right),\qquad
 J=D_0^{\rm pts},\ D_x^{\rm pts}.
\end{equation}
Here $\RHom$ is the sheaf Hom complex. At a smooth unmarked
point $F_J$ is $[T_{C/S}\to f^*T_X]$ in degrees $-1,0$.
At a node the derived dual of $\bL_{C/S}$ includes the
smoothing direction.

\begin{lem}\label{lem:tangent}
For $J=D_x^{\rm pts}$ there is a canonical equivalence
$\bT_S\simeq R\pi_*F_J$ compatible with the relative mapping
complex, the pointed curve deformation, and restriction to the
markings.
\end{lem}
\begin{proof}
For each marked gerbe $i\colon\Sigma_i\to C$, let $T_i$
be its normal line. The map $\Sigma_i\to S$ has zero relative
cotangent complex. Thus the absolute tangent triangle gives a
projection $\bT_C|_{\Sigma_i}\to T_i$ with kernel $\bT_{\Sigma_i}$.
Let
\[
        \widetilde{\bT}_C=
        \fib\left(\bT_C\longrightarrow\bigoplus_{i\in J} i_*T_i\right).
\]
This operation replaces the relative tangent by
$\bT_{C/S}(-J)$ and leaves the quotient $\pi^*\bT_S$ unchanged.

The absolute differential of $f$ gives a diagram of triangles
\[
 \begin{CD}
 \bT_{C/S}(-J) @>>> \widetilde{\bT}_C @>>> \pi^*\bT_S\\
 @| @VVV @VVV\\
 \bT_{C/S}(-J) @>>> f^*T_X @>>> F_J .
 \end{CD}
\]
By adjunction the last arrow gives a comparison of triangles
\[
 \begin{CD}
 R\pi_*f^*T_X @>>> \bT_S @>>> \bT_{\mathfrak P}|_S\\
 @| @VVV @VVV\\
 R\pi_*f^*T_X @>>> R\pi_*F_J @>>> R\pi_*\bT_{C/S}(-J)[1] .
 \end{CD}
\]
The first vertical map is the relative mapping equivalence.
The last is the pointed Kodaira--Spencer map, pulled back
from $\mathfrak P$. It is an equivalence on fibers since
derivations vanishing at the markings and their extensions
describe pointed deformations. In twisted charts we take
invariants, which retain the smoothing class at a balanced
node. Thus the middle map is an equivalence.
Restriction in the first diagram gives the evaluation maps
and the action on the marking ideals modulo their squares.
\end{proof}

Put $F'=F_{D_x^{\rm pts}}$ and $F=F_{D_0^{\rm pts}}$.
In $F$ we allow the field to be nonzero at $x$ without
stabilizing the curve.

\subsection{A line bundle on the universal curve}

Let $T$ be the tangent line at $x$. Pull the curve and map
back to the completion $S_{\rm form}$ of $\bV(T)$ along the
zero section. In a relative coordinate $z$ centered at $x$
write $t\partial_z$ for the tautological vector. Our line
bundle $\cL_t$ has frames $e_*$ off $x$ and $e_z$ near $x$
related by
\begin{equation}\label{eq:line}
                         e_z=\exp(t/z)e_* .
\end{equation}
Modulo $t^{h+1}$ this line comes from the torsor of lifts
of the tautological principal part in
\[
              0\longrightarrow\cO_C\longrightarrow\cO_C(x)
                         \longrightarrow x_*T\longrightarrow0
\]
after tensoring over the base with the nilpotent ideal of
the zero section. In characteristic zero the finite exponential
and logarithm identify this ideal with the units reducing to
$1$, also over a derived base. The local lifts $t/z$ and
zero then give \eqref{eq:line}. In a coordinate
$y=A(z+bz^2+pz^3+\cdots)$ we have $t_y=At$ and
\[
 \frac{e_y}{e_z}=\exp(t_y/y-t/z),\qquad
 \left.\frac{e_y}{e_z}\right|_x=\exp(-bt).
\]
The exponent of the first ratio is regular at $x$ and these
ratios satisfy the cocycle identity.

Define
\[
 D_t=R\pi_*(F'\tn\cL_t),\qquad E_t=R\pi_*(F\tn\cL_t),\qquad
 L_t=T\tn\cL_t|_x .
\]
Since the cofiber of $F'\to F$ is $x_*T[1]$, we have a triangle
\begin{equation}\label{eq:cone}
 L_t\xrightarrow{\;u_t\;}D_t\longrightarrow E_t
                             \xrightarrow{\;a\;}L_t[1].
\end{equation}
Under $D_0\simeq\bT_S$ of Lemma~\ref{lem:tangent}, $u_0$ is
the differential of moving $x$. To see this, lift a velocity
at $x$ locally to a source field $v$. Backward rotation
gives $+\dd f(v)$ and the differences of the lifts in the
pointed source term. These represent the motion in the
first diagram of the lemma.

By the fiber criterion for perfect complexes on each nilpotent
thickening, $D_t$ and $E_t$ have amplitude $[0,1]$ and
$[-1,1]$, respectively. In $\cA(E_t)$ the last map of
\eqref{eq:cone} is a linear form of cohomological degree zero with
values in $L_t$. It records the value of the source field at $x$.
In a frame we denote its component also by $a$. Lemma~\ref{lem:homog}
compares the calculations at $a=0$ and $a=1$.

\subsection{The old insertions}\label{sec:old}
At an old marking put $o=o_{\lambda_i}$. Band-preserving
trivializations of its gerbe differ by tensoring with a
$\mu_o$-torsor. Thus restriction of $f$ gives evaluation to
\[
 \big[\,\op{Map}^{\rm rep}(B\mu_o,X)/B\mu_o\,\big]
           \simeq \ovI_o X,
\]
where $B\mu_o$ acts by precomposition and $\ovI_o X$
denotes the union of the order $o$ components.

Indeed the universal action gives
$I_oX\to\op{Map}^{\rm rep}(B\mu_o,X)$. On truncations this
identifies the mapping stack with cyclotomic inertia and
the quotient with rigidification \cite[\S\S3.2--3.4]{AGV}.
By tameness the mapping tangent is the invariant part
$V_0$ of the pullback of $T_X$ in degree zero, as in
\eqref{eq:age}. The gerbe of trivializations has zero
relative cotangent complex, so passage to the quotient
adds no tangent term.

We use here the cotangent criterion. For these locally
finitely presented stacks a map inducing an isomorphism on
truncations and having zero relative cotangent complex is
an equivalence. Indeed lifts through successive square-zero
extensions are unique up to contractible choice and the
stacks are nilcomplete.

The field vanishes at the old marking and $\cL_t$ has its
outside frame there. Restricting the target term of $F$ to
$\Sigma_i$ and taking invariants consequently gives
\[
                    E_t\longrightarrow \ev_i^*T_{Y_{\lambda_i}} .
\]
For $\psi_i$ project $F$ to $\bT_{C/S}(-D_0^{\rm pts})[1]$.
Write $\mathcal I_i$ for the ideal of $\Sigma_i$. Fields
preserving the marking act on
$(\mathcal I_i/\mathcal I_i^2)^{\tn o}$, the pullback of
$\mathbb L_i$ to $\Sigma_i$. This gives $E_t\to\cO[1]$.
In a parameter $u$ on the cover, $u\mapsto\exp(\lambda)u$
scales the coarse coordinate $u^o$ by $\exp(o\lambda)$.
Transport of covectors therefore gives the vertical
coefficient $-o\alpha(0)$ for $u\alpha(u)\partial_u$.
In the shifted term a field acts on points by its negative
as in \eqref{eq:cone}, giving $+o\alpha(0)$.

These maps give the lift of the ordered old insertions
\begin{equation}\label{eq:oldlift}
       \alpha_t\in H^0(S_{\rm form},\cA^{N-r}(E_t)).
\end{equation}
Its degree is $\sum_i(q_i-p_i)=0$ by \eqref{eq:degree}.
On $D_0$ the diagrams of Lemma~\ref{lem:tangent} identify
our maps with the differentials of evaluation and of the
classifying maps of the coarse cotangent lines. Hence
$\alpha_t$ restricts to $A$ with the $\psi$ classes on $S$.

\subsection{The determinant of cohomology}\label{sec:det}

The homomorphism \eqref{eq:homogenization} for $D_t$ takes values in
$\det D_t^\vee[N]$. To apply the trace on $S$ we need a factor
\[
                  \mathcal R_t=\det D_t\tn(\det D_0)^{-1}.
\]
A relative coordinate $z$ and a frame of $f^*\det T_X$ on the
disc at $x$ give a frame $\sigma_z$ of this line, reducing to
$1$ at $t=0$.

\Needspace{8\baselineskip}
\begin{lem}\label{lem:det}
Change the coordinate to $y$ and multiply the target
determinant frame by a unit $G(z)$. Write
\[
 y=A(z+bz^2+pz^3+\cdots),\qquad
             g=G'(0)/G(0),\qquad P=p-b^2 .
\]
Then
\begin{equation}\label{eq:det}
 \frac{\sigma_y}{\sigma_z}
       =\exp\left(t\big(g+(1-e)b\big)-\frac e2t^2P\right).
\end{equation}
\end{lem}
\begin{proof}
We first calculate with $E_t$, using two finite flat divisors
on the disc. There $F$ has rank $e=d-1$ and determinant
$f^*\det T_X\tn\omega_{C/S}$.

\step{The two divisors}
Fix $h>0$ and work modulo $t^{h+1}$. Put $D_-=h[x]$, and let
$D_+$ be defined by the monic polynomial
\[
 Q(z)=z^h\exp(-t/z)=
             \sum_{\nu=0}^h\frac{(-t)^\nu}{\nu!}z^{h-\nu}.
\]
Under a change to $y$ the equation is multiplied by the unit
$(y/z)^h\exp(t/z-t_y/y)$. Thus $D_+$ is well defined and finite
flat of degree $h$. In fact
\[
               Q(z)\big(z^h\exp(t/z)\big)=z^{2h}
                         \pmod{t^{h+1}} .
\]
Both factors are polynomials in $z$, so $D_+\subset 2h[x]$.
On this infinitesimal neighborhood we need $t/z-t_y/y$
modulo $z^{2h}$. Since it equals
$(t/z)(1-Az/y)$, the jet of $y$ through order $2h+1$
suffices. This bound also suffices for $y'$ and the
changes of bundle frames below.

The equality $Q(z)e_z=z^h e_*$ identifies $\cL_t$ with $\cO(D_+-D_-)$.
Cancel the common term $F(-D_-)$ in the restriction sequences
for $F\tn\cL_t$ and $F$. We obtain
\begin{equation}\label{eq:twoquot}
 \frac{\det E_t}{\det E_0}=
 \det\pi_*\big((F\tn\cL_t)|_{D_+}\big)
       \tn\det\pi_*\big(F|_{D_-}\big)^\vee .
\end{equation}
Use the basis $1,z,\ldots,z^{h-1}$ on both divisors, frames
of $F$ in each degree and $e_z$ on $D_+$. Since the determinant
of multiplication by a matrix over a finite flat algebra is
the norm of its determinant, only the frame of $\det F$
matters. At $t=0$ the two frames cancel.

To see compatibility under truncation, reduce modulo $t^h$.
Then $Q$ is $z$ times the polynomial of order $h-1$.
This smaller monic polynomial times $e_z$ generates the
extra kernel on $D_+$ and corresponds to $z^{h-1}$ on $D_-$.
Replacing the last monomial by a monic polynomial of the
same degree leaves the determinant unchanged.

\step{Norms and monomials}
We may take $z_1,\ldots,z_h$ to be $t$ times the roots of
$\sum_{\nu=0}^h(-1)^\nu z^{h-\nu}/\nu!$ over $\bC$, counted
with multiplicities. Then $Q(z)=\prod_i(z-z_i)$. From
\[
  -\sum_{j\geq1}\frac{\sum_i z_i^j}{jz^j}
          =\log(Q/z^h)=-t/z
\]
we obtain
\begin{equation}\label{eq:moments}
               \sum_i z_i=t,\qquad \sum_i z_i^j=0\quad(j>1).
\end{equation}
In particular for a unit $H(z)$ the ratio of its norms on the
positive and negative divisors is $\exp(tH'(0)/H(0))$.
The change of frame of $\det F$ is $G\,y'$, giving the factor
$\exp(t(g+2b))$.

Each unit of rank contributes two more factors.
For the norm of $e_y/e_z$ on $D_+$ the logarithm is
\[
     \sum_i(t_y/y(z_i)-t/z_i)=-hbt-Pt^2 ,
\]
where we first expand the regular difference in $z$.
For the change of monomial bases the logarithm of the
determinant ratio is
\begin{equation}\label{eq:divisor}
 \sum_{i<j}\log\frac{y(z_i)-y(z_j)}{A(z_i-z_j)}
                     =(h-1)bt+\tfrac12 Pt^2 .
\end{equation}
Indeed evaluation at the roots gives Vandermonde
determinants. After cancellation of differences the
identity is polynomial for each finite jet, so holds
over our nilpotent ring. The linear
terms in the logarithm are $b(z_i+z_j)$ and the mixed quadratic
term is $(p-b^2)z_i z_j$. The pure squares sum to zero and
$\sum_{i<j} z_i z_j=t^2/2$. For a symmetric pair of monomials
of positive exponents $a_1,a_2$, the sum over distinct indices
is the product of the two power sums minus the power sum of
degree $a_1+a_2$. By \eqref{eq:moments} this vanishes in degree
greater than two. This proves \eqref{eq:divisor}.

\step{The marked point}
By \eqref{eq:cone}, $\det D_t=\det E_t\tn L_t$.
Use $e_z|_x$ for the additional ratio $L_t/L_0$. The logarithm
of the full change of frame is therefore
\[
 t(g+2b)+e\big(-hbt-Pt^2+(h-1)bt+Pt^2/2\big)-bt
          =t\big(g+(1-e)b\big)-et^2P/2 .
\]
This proves \eqref{eq:det} on the ordinary spaces of
$(2h+1)$-jets of coordinates and frames. Pullback to the
jet torsors and \eqref{eq:twoquot} give the construction
over the derived base.
\end{proof}

\section{A residue at the moving marking}\label{sec:jet}

The lift of the insertion at $x$ should take values in
$\mathcal R_t$ and restrict at $a=0$ to the product in
\eqref{eq:target}. We construct it by a one-variable residue
using jets of a source field and a change of target frame.

\subsection{The available jets}\label{sec:jets}

For $r=k+1=0$ only the value $a$ in \eqref{eq:cone} is
needed. Assume $r\geq1$ for the rest of this subsection.

Choose a parameter $z$ and a frame of $f^*\det T_X$ as in
Lemma~\ref{lem:det}. In the inside frame of \eqref{eq:line}
write the source field as
\[
        v(z)\partial_z,\qquad
        v(z)=a+l z+v_2z^2+v_3z^3+\cdots .
\]
We construct the first $r+1$ coefficients and a variable $C$
for $\det T_X$ as even linear forms of degree zero in
$\cA(E_t)$.

The Atiyah bundle $\At(\det T_X)$ of invariant fields on
the frame torsor is an extension of $T_X$ by the vertical
scalars $\cO_X$. For $g\colon U\to X$ between smooth stacks,
a tangent vector on the pullback torsor consists of a vector
on $U$ and a lift of its image under $\dd g$. Thus
\[
 \At(g^*\det T_X)=T_U\times_{g^*T_X} g^*\At(\det T_X).
\]
On our disc use the relative version and write
$H=f^*\At(\det T_X)$, $J=T_{C/S}\times_{f^*T_X}H$.
A frame on the disc suffices to split $J$.

On the disc the map of complexes in degrees $-1,0$
\[
            [J\longrightarrow H]\longrightarrow
                         [T_{C/S}\longrightarrow f^*T_X]
\]
has acyclic kernel $[\cO\xrightarrow{1}\cO]$. Invert this
quasi-isomorphism and project to $J[1]$. Tensoring by $\cL_t$,
restricting to $(r+1)x$ and pushing forward gives
\begin{equation}\label{eq:jetmap}
       E_t\longrightarrow
                  \pi_*\big((J\tn\cL_t)|_{(r+1)x}\big)[1].
\end{equation}
Keep the field through order $r$ and the \emph{negative}
$C$ of the vertical coefficient at $x$. These define a
quotient of jet bundles. Indeed a frame change by $G(z)$
multiplies the fiber coordinate by $G^{-1}$ and hence adds
$ga$ to $C$ before we change the inside frame of $\cL_t$.
Here $g=G'(0)/G(0)$ as in Lemma~\ref{lem:det}.
This construction needs no global lift of a vector field.

\step{Restriction to the pointed complex}
Projection to $a$ gives the last arrow of \eqref{eq:cone}.
Its nullhomotopy on $D_t$ factors the jet map through the
subbundle $a=0$, shifted by one. We identify the maps
$l,C\colon D_0\to\cO_S[1]$ on the universal curve.

Put $J^0=J\times_{T_{C/S}}T_{C/S}(-x)$ on the disc.
At $t=0$ the same acyclic kernel as above identifies
$[J^0\to H]$ with the pointed complex $F'$ near $x$.
There is a restriction map
\[
 [J^0\longrightarrow H]\longrightarrow
      x_*[\,\cO_S\longrightarrow\ev_x^*\At(\det T_X)\,] .
\]
In degree $-1$ a field vanishes at $x$, so its lift there
is vertical. In degree zero we restrict $H$ to $x$.
The complex on the right resolves $x_*\ev_x^*T_X$ by the
Atiyah sequence. After pushforward the map is therefore
$\dd\ev_x$ by Lemma~\ref{lem:tangent}. Projection of this
resolution to the shifted scalar gives the Atiyah boundary.
Its negative, composed with $\dd\ev_x$, is $C$ by construction.

For $l$ project $J^0$ to $T_{C/S}(-x)$ and let the field
act on $\mathcal I_x/\mathcal I_x^2=T^\vee$, where
$\mathcal I_x$ is the ideal of the marking. This is the
calculation of Section~\ref{sec:old} with $o=1$, giving
$l=v'(0)$.

To check the signs, choose local lifts of a deformation
fixing the coordinate and frame. For
$y=Az+O(z^2)$ the second coordinate lift minus the first
has linear coefficient $-\dd\log A$ in the first coordinate.
For a frame change $G$ the vertical difference is
$\dd\log G$ at $x$ since the source field vanishes there.
Thus $l$ and $C$ are represented in \v Cech degree one
by $-\dd\log A$ and $-\dd\log G$, respectively. Undoing
the shift as in Section~\ref{sec:conventions} gives
$\psi_x$ and $c_x$.

\subsection{An invariant polynomial}

Let $\cP_r$ be the sheaf of principal parts, including the
constant term, on the formal tangent line. In a frame it is
\[
        \cP_r=t^{-r}\cO_S[[t]]/t\cO_S[[t]].
\]
It is the quotient of the $(-r)$th power of the ideal of the
zero section by the first power, and is an invertible module
on the thickening of order $r$. In the following formal
calculation temporarily invert the indeterminate $a$. Put
\begin{equation}\label{eq:residue}
       I_z(v,t)=-\frac1t\Res_{z=0}
                \frac{a}{v(z)}\,\exp(-t/z)\,\dd z .
\end{equation}
The constant term is $1$. The differential compensates for
a change of coordinate and the exponential for a change of
frame of $\cL_t$. To cancel \eqref{eq:det}, put
\begin{equation}\label{eq:invariant}
 \mathcal W_r=(-1)^r r!\left(\frac a t\right)^r
 I_z(v,t)^{-r-1}\exp\left(\frac{t}{a}
                \left(\frac e2 l-C\right)\right)\sigma_z\pmod{t}.
\end{equation}

\begin{lem}\label{lem:jet}
Formula \eqref{eq:invariant} is polynomial in the jet variables
and gives a well-defined element of
$H^0(S_{\rm form},\cA^r(E_t)\tn\mathcal R_t\tn\cP_r)$.
Its restriction to $\cA^r(D_t)$ is supported at $t=0$, with
constant coefficient
\[
                      \prod_{\nu=0}^k(c_x+(s+\nu)\psi_x).
\]
\end{lem}
\begin{proof}
For $r=0$ we retain only the constant coefficients in
\eqref{eq:invariant}. Since $\sigma_z|_{t=0}=1$, we get
the empty product $\mathcal W_0=1$ in $\cP_0=\cO_S$
without using $l$ or $C$. For $r\geq1$ we check the pole
order, the change of frames and the restriction.

\step{The pole in $a$}
The coefficient of $t^\nu$ in \eqref{eq:residue} is
\[
               \frac{(-1)^\nu}{(\nu+1)!}[z^\nu]\frac{a}{v(z)}.
\]
Expanding the reciprocal of $1+\sum_{i\geq1}v_i z^i/a$,
with $v_1=l$, shows that we need jets only through order
$\nu$ and that the denominator divides $a^\nu$. The same
bounds hold for inverse powers of $I_z$, whose constant
term is $1$, and for the exponential in \eqref{eq:invariant}.
Since only $\nu\leq r$ enters, multiplication by $a^r$
gives a homogeneous polynomial of degree $r$. No class
in cohomology has been inverted.

\step{Change of frames}
Use the notation of Lemma~\ref{lem:det}. By the chain rule, the
change of vertical coefficient just described, and \eqref{eq:line},
\begin{align*}
 v_y(y)&=y'(z)\exp(t/z-t_y/y)\,v(z),&
 C_y&=\exp(bt)(C+ga),\\
 a_y&=A\exp(bt)a,&
 l_y&=\exp(bt)\big(l+(2b+tP)a\big).
\end{align*}
Indeed $t/z-t_y/y=bt+tPz+O(z^2)$. In the residue the equality
\[
 \frac{\exp(-t_y/y)}{v_y(y)}\,\dd y
      =\frac{\exp(-t/z)}{v(z)}\,\dd z
\]
gives $I_y(v_y,t_y)=\exp(bt)I_z(v,t)$. To determine the
exponents in \eqref{eq:invariant}, consider
\[
 \left(\frac at\right)^r I_z(v,t)^\nu
          \exp\!\left(\frac{t}{a}(u_1l+u_2C)\right)\sigma_z .
\]
The three factors $(a/t)^r I_z^\nu$, the exponential and
$\sigma_z$ contribute in order to the logarithm of the
transition function, giving
\[
 (r+\nu)bt
 +\left((2bu_1+gu_2)t+u_1Pt^2\right)
 +\left((g+(1-e)b)t-ePt^2/2\right).
\]
The coefficients of $g$ and $P$ vanish for $u_2=-1$
and $u_1=e/2$. The coefficient of $b$ then gives $\nu=-r-1$.
The factor $(-1)^r r!$ makes the coefficient of $C^r$ equal
to $1$.

For $h=r$ the bound of Lemma~\ref{lem:det} gives
coordinate and frame jets through order $2r+1$. The
transformed field through order $r$ uses at most the
$(r+2)$-jet of $y$ by the formula for $v_y$, and
$r+2\leq2r+1$. Clearing denominators thus gives an
identity of finite jet representations. The polynomial
descends along the coordinate and frame torsors, and
pullback by \eqref{eq:jetmap} gives the class.

\step{Restriction}
At $a=0$ only a pole of order $r$ can cancel $a^r$.
By the bound above this occurs only in the constant term
in $t$. We may replace $v(z)$ by $a+lz$ since a term
$v_i z^i/a$ with $i>1$ has smaller pole order than
$z$-degree. For this linear field
\[
            I_z=\frac{\exp(u)-1}{u},\qquad u=lt/a .
\]
The remaining coefficient is
\[
 (-1)^r r!l^r[u^r]\left(\frac{u}{\exp(u)-1}\right)^{r+1}
                 \exp\big((e/2-C/l)u\big).
\]
As in \eqref{eq:tay}, the substitution $q=\exp(u)-1$ gives
\begin{equation}\label{eq:bern}
 r![u^r]\left(\frac{u}{\exp(u)-1}\right)^{r+1}\exp(hu)
   =r![q^r](1+q)^{h-1}=\prod_{i=1}^r(h-i).
\end{equation}
Substituting $h=e/2-C/l$ and multiplying by $(-l)^r$ gives
$\prod_{\nu=0}^k(C+(s+\nu)l)$. This is a polynomial identity
also at $l=0$. At $t=0$ the frame $\sigma_z$ is $1$, and
Section~\ref{sec:jets} identifies the two variables with $c_x$
and $\psi_x$.
\end{proof}

\begin{ex}
For $k=2$ put $B=C+(s+1)l$. Expanding the first three
coefficients of \eqref{eq:residue}, the polynomial multiplying
$\sigma_z$ in \eqref{eq:invariant} is
\[
 B^3-B l^2-a\left(
 \frac{3B^2-l^2+4v_2 a}{t}
 -\frac{6aB}{t^2}+\frac{6a^2}{t^3}-4Bv_2-v_3a\right).
\]
The terms with $v_2,v_3$ are needed for a general coordinate
change. Both will vanish in the coordinates used on the
two kinds of rational components.
\end{ex}

\subsection{The class to be integrated}\label{sec:theta}

Take
\begin{equation}\label{eq:Theta}
 \Theta=\alpha_t\,\mathcal W_r
 \ \in H^0\big(S_{\rm form},\cA^N(E_t)\tn\mathcal R_t\tn\cP_r\big).
\end{equation}
Apply \eqref{eq:homogenization} with coefficients
$\mathcal R_t\tn\cP_r$. The determinant ratio cancels,
giving target $\det D_0^\vee[N]\tn\cP_r$. Push forward from
the order $r$ thickening to $S$, take the coefficient of
$t^0$ and apply $\Tr_S$. Since $t$ changes linearly, this
coefficient is the weight zero projection for fiber scaling.
By base change and the projection formula it commutes with
counits for divisors pulled back from $S$.

At $a=0$ Lemma~\ref{lem:jet} puts $\mathcal W_r$ in the
constant summand of $\cP_r$, which is killed by $t$.
Thus the other factors restrict to $t=0$ and we get
$\mathcal J$ by \eqref{eq:oldlift} and \eqref{eq:comp}.
By Lemma~\ref{lem:homog} we can compute the same number at
$a=1$. We do this on the nodal strata.

\section{The nodal strata and their deformation complexes}\label{sec:faces}

The residue formula imposes a node by setting its smoothing
parameter equal to zero. The nodal invariant matches two
evaluations on the normalization. We need the matching
complex to restrict the insertions, and the comparison of
determinants in Proposition~\ref{prop:tangentmatch} to take
the trace.

\subsection{Where the section vanishes}\label{sec:support}

Since the thickening is nilpotent we may test the support
at geometric points with $t=0$. By \eqref{eq:cone} and
stability, the kernel of $T\to H^0(D_0)$ is $H^{-1}(E_0)$,
the infinitesimal automorphisms after erasing $x$.
A field killed by $\dd f$ vanishes on each nonconstant
component in characteristic zero. On a contracted component
it vanishes at the other special points. At a stacky point
such fields are the invariant lifts of fields vanishing
at the coarse point. The bands have no infinitesimal
automorphisms.

On the normalization of the component through $x$, a
nonzero field forces genus zero or one. In genus one
it has no zeros, so the curve is contracted with only
$x$ marked. In genus zero it has at most two zeros, and
stability requires two other special points. Stability of
the old data excludes the elliptic case and a rational
component forming the whole curve with two other markings
or one self-node.

Thus $u_0$ vanishes exactly on the tails and bridges of
Section~\ref{sec:strategy}. Call the three-pointed component
$B$ the bubble and its attaching nodes the distinguished
nodes. After cutting at these nodes we label the preimages
on the remaining curve by $i$ for a tail and by $A_0,B_0$
for an ordered bridge. In the latter case the remaining
curve gives a point of $R$ in Section~\ref{sec:labelled}.
Other nodes are unrestricted.

\subsection{The three-pointed component}\label{sec:three}

Use the coordinate $z$ on the coarse curve with $x=0$ and the
other two points $\infty,1$. On a tail put $i$ at $\infty$.
On an ordered bridge attach $A_0$ at $\infty$ and $B_0$ at $1$.
Denote the sector at $1$ on $B$ by $\delta$ and put $o=o_\delta$.

\begin{lem}\label{lem:constant}
The sector at $\infty$ on $B$ is $\delta^\vee$. The derived
stack of these degree zero three-pointed maps is $X_\delta$.
The evaluations at $x,1,\infty$ are $\pi_\delta,q_\delta,
\iota q_\delta$, respectively. Its universal curve is the product
with
\begin{equation}\label{eq:cover}
 B_o=[\bP^1_u/\mu_o],\qquad u^o=1-z,\qquad
                 \zeta\cdot u=\zeta u .
\end{equation}
The map on this curve factors through
$X_\delta\times B\mu_o\to X$. In particular its differential
relative to $X_\delta$ is zero with the homotopy from this
factorization.
\end{lem}
\begin{proof}
As in the proof of \cite[Proposition 8.2.1]{AGV}, an object
of $X_\delta$ gives a faithful $\mu_o$-action. Pull the
corresponding map $B\mu_o\to X$ back along $B_o\to B\mu_o$.
The two ends have opposite tangent characters and the lift
$u=1$ of $x$ gives the underlying object. Conversely, on a
geometric fiber a coarse constant map factors through the
residual gerbe of its image. The monodromies about $1$ and
$\infty$ are inverse. Representability gives equal indices $o$,
and the pullback to the cyclic cover is constant since $\bP^1$
has no nontrivial connected finite \'etale cover. The markings
at $1,\infty$ are the corresponding root constructions.
This gives the asserted family and evaluations.

To check the morphism from $X_\delta$ on derived stacks,
observe that the three-pointed twisted curve is rigid. On
the cover the pullback of $T_X$ is constant with characters
\eqref{eq:age}. Its derived sections on $B_o$ are
\[
           \left(R\Gamma(\bP^1,\cO)\tn
                  \bigoplus_{h=0}^{o-1}V_h\right)^{\mu_o}
                        =V_0=T_{X_\delta}.
\]
The derivative identifies the tangent of $X_\delta$ with
these invariant constant sections. The cotangent criterion
of Section~\ref{sec:old} gives the derived equivalence.
Finally $B\mu_o$ has zero cotangent complex. Thus the
relative differential vanishes compatibly with evaluation
and infinitesimal automorphisms of the source.
\end{proof}

Thus $\delta=\lambda_i^\vee$ on a tail and $\delta=\lambda$
on a bridge with $A_0$ of type $\lambda$. This determines
the age in \eqref{eq:agefactor}.

\subsection{Imposing the nodes}\label{sec:impose}

Let $\mathfrak P'$ be the classical prestable stack
$\mathfrak P$ with one node chosen for a tail or two
distinct ordered nodes for a bridge. To impose the chosen
nodes on stable maps we form the derived product
\begin{equation}\label{eq:stratum}
               S\times_{\mathfrak P}\mathfrak P'.
\end{equation}
\step{The local equations}
At a balanced node of index $o$ the family in an \'etale chart
has equation
\begin{equation}\label{eq:uv}
 [\,uv=q\,/\,\mu_o\,],\qquad
       \zeta\cdot(u,v)=(\zeta u,\zeta^{-1}v).
\end{equation}
The twisted and coarse smoothing parameters are $q$ and
$q^o$. Distinct nodes give independent parameters on
$\mathfrak P$. Indeed balance makes each smoothing invariant,
and vanishing of $H^2$ on the curve gives surjectivity onto
the local smoothings in the deformation sequence.

\step{Choosing the labels}
Let $\Lambda\to\mathfrak P$ be the relative coarse space
of the singular locus of the universal twisted curve.
It is representable and unramified since locally this locus
is the gerbe $u=v=0$ over $q=0$. It is finite by properness
and finiteness of the fibers. Put
\[
       \Lambda^{(2)}
       =t_0(\Lambda\times_{\mathfrak P}\Lambda)
                                      \setminus\Delta_\Lambda .
\]
The diagonal in this classical square is open by
unramifiedness and closed by separatedness. Thus
$\mathfrak P'=\Lambda$ for a tail and
$\mathfrak P'=\Lambda^{(2)}$ for a bridge are both finite
over $\mathfrak P$.

On a smooth chart $\Spec A$ of $\mathfrak P$ put $\bar A=A/(q)$.
Choosing the same node twice in the derived square gives
\[
 \bar A\tn_A^{\mathbf L}\bar A\simeq\bar A[\varepsilon],
          \qquad |\varepsilon|=-1,\qquad \dd\varepsilon=0 .
\]
The diagonal corresponds to the augmentation, an
isomorphism only after truncation. The extra generator
persists on any classical base where $q=0$. For distinct
nodes the classical and derived intersections agree since
the parameters form a regular sequence on the chart.
Regularity can fail on $t_0S$, so in \eqref{eq:stratum}
we pull their Koszul complex back to $S$.

Cut at the chosen nodes. The connected components of the
partial normalization separate \'etale locally. Their genera,
degrees, sectors at the new markings and distributions of
the old markings are locally constant. A genus zero component
of degree zero with three special points admits no further
stable splitting. Thus prescribing the bubble and the data
on its complement cuts out an open and closed piece of
\eqref{eq:stratum}, finite over $S$.

\step{Forgetting the order}
A tail is indexed by $i$. For a bridge let $\Gamma$ be
the ordered data indexing $R$ in Section~\ref{sec:labelled}
and $Z'_\Gamma$ the corresponding piece. Reversal gives
an isomorphism $Z'_\Gamma\simeq Z'_{\tau\Gamma}$. It replaces
the first sector $\lambda$ by $\lambda^\vee$, even if the
complement is connected. For a disconnected complement it
also exchanges the genera, degrees and sets of labels.

For the orbit $[\Gamma]=\{\Gamma,\tau\Gamma\}$ put
\[
 \widetilde Z'_{[\Gamma]}=
       \coprod_{\Gamma'\in[\Gamma]} Z'_{\Gamma'},\qquad
 Z'_{[\Gamma]}=
       [\widetilde Z'_{[\Gamma]}/\mathfrak S_2].
\]
This gives the finite \'etale torsor of orderings.
For $\Gamma\ne\tau\Gamma$ each summand maps isomorphically
to the quotient. For $\Gamma=\tau\Gamma$ the single summand
has degree two. The quotient retains any automorphism
exchanging the nodes.

The tails and unordered bridges are disjoint derived closed
substacks of $S$. Indeed on a presentation of $S$ reversal
acts freely on orderings, so the maps on truncations are finite,
representable and unramified. A geometric map determines the
component through $x$ and its attaching nodes. Each fiber
thus has at most one point, and $1$ generates the finite
algebra by Nakayama's lemma.

\step{An \'etale neighborhood}
Let $W$ be the reduction of one such stratum. In
$\Lambda_W^{\rm cl}=t_0(\Lambda\times_{\mathfrak P}W)$
the distinguished nodes form an open and closed summand
finite \'etale over $W$. Indeed ordering them gives
disjoint sections of a separated unramified map.

Take the \'etale envelope of $\Lambda\to\mathfrak P$.
Since the label map is finite on a locally noetherian base,
the envelope is representable, of finite presentation and
commutes with base change \cite[Theorem 1.2(ii), (v), (vi)]{Rydh}.
Pull it back to $S$ together with its closed divisor
$\Lambda$, using derived pullback for the equation $q=0$.

Over $W$ the envelope of the distinguished summand is
open in the restricted envelope and separated over $W$
by \cite[Theorem 1.2(iv), (viii)]{Rydh}. Its section from
$W$ is closed, and the complement of this section consists
of the distinguished labels. These labels are therefore
open over $W$. Since $W$ is closed, all other choices over
$W$ form a closed subset of the full envelope. Delete it.

For a tail we now have an isomorphism over $W$ as required
for excision. For a bridge take the fiber square of this
neighborhood over $S$ and remove the locus of equal labels
in the joint divisor. This locus is closed since the label
family is closed in the neighborhood and separated over
$S$. Write $U_{\rm ord}$ for the resulting open.

The two projections give derived Cartier divisors on
$U_{\rm ord}$. Their intersection is open in
\eqref{eq:stratum} by regularity of the distinct smoothing
parameters on $\mathfrak P$.
The open and closed part with data in $[\Gamma]$ is
$\widetilde Z'_{[\Gamma]}$. Its inclusion in $U_{\rm ord}$
and the quotient by reversal give a map
\[
 \widetilde Z'_{[\Gamma]}\longrightarrow
                 U_{\rm ord}\times_S Z'_{[\Gamma]} .
\]
Both sides are \'etale over $Z'_{[\Gamma]}$. Over $W$
the map is the identity on the two orderings. By invariance
of the \'etale site under reduction it is an isomorphism,
giving the Cartesian square of Section~\ref{sec:unordered}.
Choosing the first node on this cover imposes no further
smoothing equation.

\step{Cohomological dimension}
The neighborhoods inherit representability and finite
presentation over $S$ from the envelope, since opens in
a noetherian truncation are quasi-compact. Each thickening
in $t$ is finite over $S$. As $t_0S$ is proper, at each
order the neighborhoods are quasi-compact and quasi-separated
of finite type over $\bC$ with finite geometric stabilizers.
Their classical inertia is of finite presentation by base
change of the diagonal. Hence \cite[Definition 1.1.8 and
Theorem 11.2.6(a)]{DG} gives the bound in Lemma~\ref{lem:loc}
even for a nonseparated neighborhood. This bound may
depend on the order, since mode $k$ uses only order
$r=k+1$ by Section~\ref{sec:theta}.

\subsection{Normalization and matching}\label{sec:match}

From now on $Z'$ denotes a tail stratum or a single
ordered bridge piece $Z'_\Gamma$. On a bridge put
\[
 Z=R\times_{Y_\lambda\times Y_{\lambda^\vee}}Y_\lambda
\]
using $(f_A,f_B)$ and the graph of inversion. On a tail put
$Z=S_-$. The map to $Y_\delta$ is $f_A$ on a bridge and
$\iota\ev_i$ on a tail.

\begin{prop}\label{prop:match}
There is an equivalence of derived stacks
\begin{equation}\label{eq:gerbe}
                        Z'=Z\times_{Y_\delta}X_\delta .
\end{equation}
In particular $Z'\to Z$ is a $\mu_o$-gerbe. The virtual dimension
of $Z'$ is $N-\ell$, where $\ell$ is the number of distinguished
nodes.
\end{prop}
\begin{proof}
Partial normalization identifies the two marking gerbes
at each cut with the node gerbe, with opposite bands.
Restriction thus maps $Z'$ to the derived product of the
normalized mapping stacks over $\ovI X$, using inversion
on one branch. The identifications of the maps on the
gerbes supply the matching homotopies. We check this
comparison on truncations and on tangent complexes.

\step{Gluing on the truncations}
For a separating node use the Cartesian gluing square of
\cite[Proposition 5.2.2]{AGV}. For a nonseparating node the two labelled gerbes
$\Sigma_+,\Sigma_-$ lie on the same normalized curve
$\widetilde C$. By Section~\ref{sec:old} a rigidified matching
gives a band-inverting equivalence
$\vphi\colon\Sigma_+\to\Sigma_-$ and a $2$-isomorphism of
the maps to $X$ on $\Sigma_+$. Apply
\cite[Corollary~A.1.2]{AGV} to the two embeddings of
$\Sigma_+$ in $\widetilde C$, the second through $\vphi$.
The pushout has a balanced node, and its universal property
descends the map to $X$ as in \cite[Proposition 5.2.1(2)]{AGV}.
Replacing the two markings by branches preserves stability.

Cutting recovers these data. At $q=0$ in \eqref{eq:uv} the
algebra of the axes is the fiber product of the branch
algebras over the node algebra. The difference of restrictions
is split surjective over the base, so this description commutes
with base change. The universal property also identifies
morphisms with morphisms preserving the gluing data. On a
bridge we glue twice, with a self-gluing at the second step
precisely when the complement of $B$ is connected.

\step{The tangent of the matching problem}
Let $\nu\colon\widetilde C\to C$
be the partial normalization over $Z'$, and let $\Sigma_j$
denote the gerbe of a distinguished node. For the relative
mapping complexes use the normalization sequence
\begin{equation}\label{eq:normmap}
 f^*T_X\longrightarrow
   \nu_*(f\nu)^*T_X\longrightarrow
            \bigoplus_j (f^*T_X)|_{\Sigma_j}.
\end{equation}
The last arrow is the difference of restrictions to the
node gerbes, viewed on $C$. Indeed tensor the normalization
sequence of functions with $f^*T_X$. The splitting in the
two-axis chart is equivariant, so the sequence persists
under derived base change. On pushing forward, each node
term becomes the invariant tangent of its sector by
\cite[Lemma 3.6.1]{AGV}. This identifies the relative
mapping tangent with the fiber of the difference of evaluation
differentials, using the gluing of the target bundles.

The curve deformations are those of the normalized pointed
curves. Indeed the stack of band-inverting equivalences of the
two marking gerbes is \'etale locally $B\mu_o$ over the base of
the normalized curves and has zero relative tangent. This is
the argument of \cite[Proposition 5.1.2]{AGV}, which applies
also to two markings on the same curve. Thus the tangent map
is an equivalence on the curve quotient as well as on the
relative mapping terms. We conclude by the cotangent
criterion of Section~\ref{sec:old}.

\step{The remaining gerbe}
By Lemma~\ref{lem:constant} on a tail we match $q_\delta$
to $\iota\ev_i$. On a bridge both evaluations from the
\emph{same} $X_\delta$ equal $q_\delta$ after inversion at
one end. First matching along the diagonal of $Y_\delta$
gives $Z$, then pulling back along $q_\delta$ gives
\eqref{eq:gerbe}. Thus either construction gives one gerbe
of degree $1/o$. The dimension follows from \eqref{eq:stratum}.
\end{proof}

We retain the complexes in the splitting formula
\cite[Propositions 5.3.1 and 5.3.2]{AGV} because in
Section~\ref{sec:elim} we weight one differential in
\eqref{eq:normmap} by $w$.

\subsection{The smoothing quotients}\label{sec:smoothings}

Let $N_j$ be the normal line for keeping the $j$th node.
It descends from the product of the branch tangent lines on
the node gerbe, since their characters cancel by balance.
By \eqref{eq:uv} its $o$th power is the product of the
\emph{coarse} branch tangent lines. Write $Y'_j$ for the
divisor where the node is kept. Before tensoring by
$L_t^\vee$ in \eqref{eq:homogenization}, project $D_t|_{Y'_j}$
to the source term of \eqref{eq:deformations} and then to
the local smoothing. This gives the quotient
\[
            B_j=N_j\tn\cL_t|_{\Sigma_j},
\]
where the line at the node descends with its outside frame.
Put
\[
 D_{Z',t}=\fib\left(D_t|_{Z'}\longrightarrow
                              \bigoplus_j B_j|_{Z'}\right).
\]
Write $D_t^\ell$ for the logarithmic modification of
Section~\ref{sec:loc}. We keep this notation over the
thickening of $Z'$ in the tangent line.

\step{Removing a smoothing before restriction}
Work on a smooth presentation of the prestable stack near
one of the distinguished nodes. In \eqref{eq:uv}, $q$ is
a coordinate on the \emph{base}. With $A'$ the ring of the
remaining parameters, the completed rings of the base and
the total chart are
\[
             A'[[q]]\longrightarrow R=A'[[u,v]],\qquad q\longmapsto uv .
\]
In $R$, $u,v$ form a regular sequence and $q$ is a
nonzerodivisor. At the node $\dd q=v\,\dd u+u\,\dd v$
vanishes in the cotangent space of the total chart.

Put $I=(u,v)$ and $R_0=R/(q)$. In these coordinates the
relative tangent complex in degrees $0,1$ is
\[
                      [\,R^2\xrightarrow{(v,u)}R\,] .
\]
Its cokernel $R/I$ represents the node smoothing line in
the chosen frame. Taking the fiber of the projection to
this cokernel replaces $R$ in degree one by $I$. Since
$u,v$ form a regular sequence the resulting complex is
quasi-isomorphic to $R(u\partial_u-v\partial_v)$ in
degree zero. Denote its restriction to $q=0$ by
$\mathcal D_{\rm opp}$.

\step{Removing a smoothing after restriction}
If we first set $q=0$ and then remove the smoothing,
we get $[R_0^2\to (u,v)R_0]$. Its kernel
$\mathcal D_{\rm ind}$ consists of the independent fields
\[
           u\alpha(u)\partial_u,\qquad v\beta(v)\partial_v .
\]
Indeed $vh_1+uh_2=0$ on the two axes says that $h_1$
vanishes on the $v$-axis and $h_2$ on the $u$-axis.
These are the fields on the normalization vanishing at
the two preimages of the node.

Near the node $\Sigma_j$ we have an exact sequence
\[
 0\longrightarrow\mathcal D_{\rm opp}
  \longrightarrow\mathcal D_{\rm ind}
  \xrightarrow{\ \chi_j\ }\cO_{\Sigma_j}\longrightarrow0,
\]
where $\chi_j$ sends the above pair to $\alpha(0)+\beta(0)$.
Indeed a pair comes from a multiple of
$u\partial_u-v\partial_v$ precisely when $\alpha(u)$ and
$-\beta(v)$ have the same constant term. Such a multiple
is unique, and $u\partial_u$ on the first branch maps to
$1$. Intrinsically $\chi_j$ is the sum of the actions on
the two branch cotangent lines. Hence the sequence is
independent of the parameters, equivariant for $\mu_o$ and
invariant under exchange of the branches.

The three modules are $R_0$, $uA'[[u]]\oplus vA'[[v]]$
and $R/I$, all flat over $A'$. The sequence thus persists
under derived base change. Leave the other nodes unchanged,
form the cones with the common map term in
\eqref{eq:deformations}, tensor by $\cL_t$ and push forward.
The first procedure gives $D_t^\ell|_{Z'}$ and the second
gives $D_{Z',t}$. The quotient at each node accounts for
$M_j$ in \eqref{eq:normal}. We determine the sign of the
resulting form in Section~\ref{sec:normalchar}.

\subsection{Comparison of the two tangent triangles}\label{sec:compare}

Let $\widetilde\pi=\pi\nu\colon\widetilde C\to Z'$ be the
partial normalization followed by projection. Put
$J=D_x^{\rm pts}$, $\widetilde J=\nu^*J$ and let $P'$ be
the sum of the separated ends. The two complexes
\[
 \mathcal T_{\rm map}=R\pi_*f^*T_X,\qquad
 \mathcal T_{\rm cur}=R\widetilde\pi_*
       \big(\bT_{\widetilde C/Z'}(-\widetilde J-P')\big)[1]
\]
describe deformations of the map with the curve fixed
and deformations of the pointed partial normalization,
respectively. We use them in this order in taking determinants.

\begin{prop}\label{prop:tangentmatch}
Let $N_{\rm sm}=\bigoplus_j N_j|_{Z'}$. There is a diagram of
fiber sequences on $Z'$
\begin{equation}\label{eq:comparison}
 \begin{CD}
       \bT_{Z'} @>>> \bT_S|_{Z'} @>>> N_{\rm sm}\\
       @V{\sim}VV @V{\sim}VV @|\\
       D_{Z',0} @>>> D_0|_{Z'} @>>> N_{\rm sm}.
 \end{CD}
\end{equation}
The left arrow preserves the filtration by the relative
mapping complex. On this complex it gives the identification
\eqref{eq:normmap} after pushforward, and on the quotient
it gives the pointed Kodaira--Spencer equivalence for the
partial normalization. Its graded determinant is the
determinant comparison for the matching problem of
Proposition~\ref{prop:match}.
\end{prop}
\begin{proof}
We construct the left arrow by taking the fiber of the
right square with its specified homotopy. We then compute
its determinant on the two graded pieces.

\step{The smoothing map}
The top row follows from \eqref{eq:stratum} by cotangent
transitivity and base change. For the middle arrow use
Lemma~\ref{lem:tangent}. In both rows the map to $N_{\rm sm}$
factors through the deformations of the pointed curve.
Restricting the universal cotangent triangle to the chosen
nodes gives a homotopy between the projections under the
pointed Kodaira--Spencer map. We pull it back by the map
forgetting $f$ to obtain the right square of \eqref{eq:comparison}.

We check the projections on the smooth classical stratum
$\mathfrak P'$ before derived pullback. Indeed
$\bT_{\mathfrak P}|_{\mathfrak P'}$ has amplitude $[-1,0]$
and the smoothing lines are in degree zero. Thus the mapping
space to these lines is discrete and the map is determined
on $H^0$.

In the chart $uv-q=0$ the lift of $\partial_q$ fixing $u,v$
has differential $-1$ in the unshifted tangent complex of
the equation. The boundary to the shifted relative tangent
takes its negative by Section~\ref{sec:conventions}. Modulo
$(u,v)$ we obtain $1$, so the projection on the prestable
base is $+\dd q$.

\step{The two graded pieces}
Since the square is obtained on the curve terms, taking its
fiber leaves the map on $\mathcal T_{\rm map}$ unchanged.
It is the identity of Lemma~\ref{lem:tangent}, written on the
normalization as the fiber of the differences in
\eqref{eq:normmap}.

On the curve quotient the fiber in the top row is the pullback
of $\bT_{\mathfrak P'}$. In the bottom row it is
$\mathcal T_{\rm cur}$ by Section~\ref{sec:smoothings}.
Indeed the two branch fields vanish independently at the
separated ends and the complex is unchanged elsewhere.

Cut the universal family over $\mathfrak P'$ at the chosen
nodes. Absolute derivations on the two branches preserving
the separated ends and lifting the same base derivation
induce that derivation on the common node algebra. They
therefore act on the fiber product of the branch algebras.
For relative derivations the common action is zero. This
description of gluing gives a map of pointed tangent
triangles, since the band identifications have zero relative
tangent by Section~\ref{sec:match}. By naturality of the
boundary the induced map on the quotient is the pointed
Kodaira--Spencer map of the normalized family.

By naturality of the determinant for fiber sequences, the
left arrow induces the product of these comparisons on
\[
          \dgdet\mathcal T_{\rm map}\tn\dgdet\mathcal T_{\rm cur}.
\]
We need only this assertion about determinants. On a split
extension, for instance, adding a map from the quotient to
the subobject does not change the two graded maps.
\end{proof}

\step{The normalized complex}
For the restriction of the insertions we need the actual
map in the cone defining $D_{Z',t}$. We describe it on the
curve before tensoring by $\cL_t$. Let $\mathcal I$ be the
ideal of the chosen nodes on $C$. Then
$\mathcal I=\nu_*\cO_{\widetilde C}(-P')$, since
$(u,v)R_0$ consists of pairs with both values zero.
Precomposition with the cotangent map of $\nu$,
adjunction and inclusion of the ideal give
\begin{align*}
 \nu_*\RHom(\bL_{\widetilde C/Z'},
           \cO_{\widetilde C}(-\widetilde J-P'))
 &\longrightarrow\RHom(\bL_{C/Z'},\mathcal I(-J))\\
 &\longrightarrow\RHom(\bL_{C/Z'},\cO_C(-J)).
\end{align*}
We first lift this composite to the smoothing fiber on the
classical prestable family. Near each distinguished node the
source is a sheaf in degree zero and the smoothing quotient
is a sheaf in degree one supported at the node. The mapping
space between them is contractible by the standard
$t$-structure. This gives the nullhomotopy for the lift.
It identifies the source with the fiber by the independent
branch fields of Section~\ref{sec:smoothings}. We then pull
back to $Z'$.

By functoriality of the cotangent map, composing with
$\dd f$ amounts to applying $\dd(f\nu)$ before extending
the sections by their common zero value via
\begin{equation}\label{eq:ideal}
         \nu_*\big((f\nu)^*T_X(-P')\big)
                                  \longrightarrow f^*T_X .
\end{equation}
Write $j_0$ for \eqref{eq:ideal}. In the description
\eqref{eq:normmap} of its target as a fiber, the two marking
ideals supply homotopies of the endpoint restrictions to zero.
Their difference gives the matching homotopy. We obtain
$D_{Z',t}$ by tensoring the cone of $j_0\circ\nu_*\dd(f\nu)$
by $\cL_t$ and pushing forward. Here the fields vanish along
$\widetilde J+P'$, and we forget the vanishing along
$\widetilde J$ in the target of $\dd(f\nu)$.

\subsection{The lift and its nullhomotopy}\label{sec:null}

At the chosen nodes make the same modification in the source
terms of $F'$ and $F$. This leaves the sequence at $x$
unchanged, so $u_t$ lifts to every logarithmic modification
in use. Denote by $u_{Z',t}$ its
induced map to $D_{Z',t}$. Put
\[
 \bar E_t=\Cone(L_t|_{Z'}\to D_{Z',t}),\qquad
 E_t^\ell=\Cone(L_t\to D_t^\ell).
\]
Thus $\bar E_t$ uses the normalized pointed deformation with
the requirement of vanishing at $x$ removed.

\begin{lem}\label{lem:split}
On $Z'$ the map $\bar E_t\to L_t[1]$ has a canonical splitting
and
\begin{equation}\label{eq:bubble-split}
 \begin{aligned}
 \bar E_t
  &\simeq D_{Z',t}\oplus
  R\pi_{B*}\big(T_{B/Z'}(-y_1-y_2)\tn\cL_t|_B\big)[1]\\
  &\simeq D_{Z',t}\oplus L_t[1].
 \end{aligned}
\end{equation}
Here $y_1,y_2$ are the two special points on $B$ different from
$x$ and $\pi_B$ is its projection. This splitting supplies the
nullhomotopy of $u_{Z',t}$ required in Lemma~\ref{lem:loc}.
\end{lem}
\begin{proof}
By Lemma~\ref{lem:constant} the relative differential of the
map on $B$ is zero. By \eqref{eq:ideal} its source term maps by
zero also in the matching fiber, including the homotopies at
the endpoints. Thus this source term splits off. The logarithmic
tangent line $T_{B/Z'}(-y_1-y_2)$ is the pullback of
$T_{\bP^1}(-[1]-[\infty])=\cO_{\bP^1}$ from the coarse component.
Indeed at a root marking the logarithmic derivative on the
coarse parameter is $o$ times that on the cover, an invertible
multiple. With $x$ marked the line is the pullback of
$\cO_{\bP^1}(-1)$. Its pushforward complex is zero by exactness
of the coarse pushforward and cohomology of $\bP^1$.
It stays zero after twisting by $\cL_t$, by nilpotent base
change and the perfect complex criterion on fibers. Evaluation
at $x$ is therefore an equivalence of the pushforward of the
first line after twisting with $L_t$.

Use its inverse on $B$ and zero on the remaining curve. This
gives a section of the last arrow in the cone triangle for
$u_{Z',t}$, hence the asserted nullhomotopy. It is defined
over the entire derived stratum. Both evaluation and its
inverse are independent of the ordering of $y_1,y_2$.
\end{proof}

\Needspace{11\baselineskip}
\subsection{The form for a normal direction}\label{sec:normalchar}

Before setting $a=1$, take the cofibers of the maps from
$L_t$ in \eqref{eq:normal}. We obtain
\begin{equation}\label{eq:logcone}
 \bigoplus_j M_j|_{Z'}\longrightarrow E_t^\ell|_{Z'}
   \longrightarrow \bar E_t\longrightarrow
                          \bigoplus_j M_j|_{Z'}[1],
\end{equation}
where $M_j=B_j\tn N_j^\vee$ carries the outside frame.
Let $\delta_j\colon\bar E_t\to M_j[1]$ be the $j$th
component of the last arrow. The form in \eqref{eq:Eulerclass}
is $-\delta_j$. Indeed the forward boundary is minus the
differential of a lift (Section~\ref{sec:conventions}), while
in the shifted dual algebra we use the differential of a lift,
including the differences on overlaps. Under
\eqref{eq:bubble-split} the two components of $-\delta_j$
in a frame are $\kappa_j$ on $D_{Z',t}$ and $\nu_j a$
on $L_t[1]$. At $a=1$ we obtain $e_j$.

To check the sign, take $L=M=\cO$ and a unit $\nu$.
Put $E^\ell=[L\xrightarrow{\nu}M]$ in degrees $-1,0$.
The triangle and the differential of the shifted dual are
\[
 M\longrightarrow E^\ell\longrightarrow L[1]
          \xrightarrow{-\nu[1]}M[1],\qquad
 \dd b=\nu a\quad\text{in }\Sym((E^\ell)^\vee[1]),
\]
where $b,a$ are dual to $M,L$ and have degrees $-1,0$.
For a local equation $q$ the section $q\nu$ thus gives Euler
coefficient $\nu$ at $a=1$ and residue $1/\nu$. A product of
two factors would miss a simultaneous change of signs.

\step{The boundary on the universal curve}
Omit the twist by $\cL_t$ for the moment. The comparison
of cones is the identity on the common map term $f^*T_X$,
including the matching data by \eqref{eq:normmap} and
\eqref{eq:ideal}. Projection to the shifted source terms
thus induces an equivalence on the fibers of the comparison
maps. By naturality the boundary factors through the
shifted source term for independent fields.

We compute the resulting morphism on the classical universal
prestable curve with the distinguished nodes kept. The target
of its $j$th component is supported at $\Sigma_j$, so by
adjunction we can work near this node. There the negative
of the boundary is a map
\[
          \mathcal D_{\rm ind}[1]\longrightarrow
                                   \cO_{\Sigma_j}[1],
\]
where we view the target as a complex on the curve.
Both sides are sheaves after removing the common shift.
We can therefore determine the morphism
in the chart of Section~\ref{sec:smoothings}.

Use its rings $R,R_0$ and ideal $I$.
The shifted source differential is
$-(v,u)$ in degrees $-1,0$. To compare the two procedures
on this complex, observe that $I$ is flat over $A'[[q]]$.
Indeed $R$ is flat over that ring and $R/I$ has the
two-term resolution for $q=0$. Thus removing the smoothing
and restricting gives $I/qI$ in degree zero. Reversing the
order gives $(u,v)R_0$. The degree $-1$ terms agree and
in degree zero we have
\begin{equation}\label{eq:normalrow}
 0\longrightarrow (q)/qI\longrightarrow I/qI
       \longrightarrow (u,v)R_0\longrightarrow0.
\end{equation}
Multiplication by the nonzerodivisor $q$ identifies $R/I$
with the first term. Lift a pair of independent fields to
the middle complex. Its differential in $I/qI$ is
\[
       -q\big(\alpha(u)+\beta(v)\big)
          \equiv -q\big(\alpha(0)+\beta(0)\big)\pmod{qI}.
\]
Thus the map is $-\chi_j[1]$. By flatness
(Section~\ref{sec:smoothings}) this calculation pulls
back to the derived stratum $Z'$.

Tensor by $\cL_t$ and push forward. The node term becomes
$N_j\tn N_j^\vee\tn\cL_t|_{\Sigma_j}=M_j$. We use the
outside frame, since derivatives of a frame change multiply
the zero value of the field at the node. Thus $-\delta_j$
is minus the sum of the branch cotangent characters, each
$1/o$ times the coarse character.

At $t=0$ we have $D_{Z',0}\simeq\bT_{Z'}$ by
\eqref{eq:comparison}. A change $q'=gq$ of smoothing
equation contributes $\dd\log g$ on overlaps. With the
shift this gives $\kappa_j=c_1(N_j)$ as in
Section~\ref{sec:localchecks}.

For general $t$ we use the branch characters separately.
By \eqref{eq:table}, the cotangent classes on the remaining
curve are pulled back along $D_w\to\bT_R|_Z$ on a bridge,
where $w=\exp(t)$. On a tail they are classes on $S_-$.
For the characters on $B$ see \eqref{eq:aut}.

On $B$ a logarithmic field nonzero at $x$ has simple zeros at
the other two special points on the coarse curve. The normal
components on $L_t[1]$ are therefore units at $a=1$.
For a single modification the corresponding line injects
on $H^0$ of every geometric fiber by \eqref{eq:normal},
since the smoothing fiber has amplitude $[0,1]$. This
verifies the nonvanishing in Lemma~\ref{lem:loc}.
The symmetry of the splitting in Lemma~\ref{lem:split}
gives the descent required in Section~\ref{sec:unordered}.

\section{Calculation on the three-pointed component}\label{sec:bubble}

To evaluate \eqref{eq:divide} for $\Theta$ we need the
normal characters, the restrictions of the insertions and
the determinant of cohomology.

\subsection{The source field}

Use the coordinate $z$ of Section~\ref{sec:three} and put
$w=\exp(t)$. Since $\exp(t/z)$ is a unit off $x$, the
frame $e_z=\exp(t/z)e_*$ extends over $B$. It equals
$e_*$ at $\infty$ and $we_*$ at $1$. The unique logarithmic
field with value $a$ at $x$ in this frame is
\[
                         a(1-z)\partial_z .
\]
Indeed it vanishes at $1$ and at $\infty$, where it is
$a(z'-z'^2)\partial_{z'}$ for $z'=1/z$. On the cover it
is $-(a/o)u\partial_u$ by \eqref{eq:cover}. Its Taylor
coefficients at $x$ and coarse cotangent characters are
\begin{equation}\label{eq:aut}
       l=-a,\qquad v_i=0\ (i>1),\qquad
       \psi_{\infty}=a,\quad\psi_{1}=-w a.
\end{equation}
By \eqref{eq:bubble-split} the jet map uses this field
through order $r$, hence just $a$ for $r=0$. The last two
entries are lifted characters in the outside frame.
The ordinary cotangent classes on $B$ vanish. Adding the
contributions from the remaining curve as in
Section~\ref{sec:normalchar} gives the Euler factors on
an ordered bridge
\begin{equation}\label{eq:euler}
       \frac{-a-\psi_{A_0}}{o}\quad\text{at }\infty,\qquad
       \frac{w a-\psi_{B_0}}{o}\quad\text{at }1 .
\end{equation}
The factor $1/o$ applies to both branches of the node.
On a tail we use only the second expression, with $\psi_i$
on $S_-$ in place of $\psi_{B_0}$.

For this field
\[
   I_z=-\frac1t\Res_{z=0}\frac{\exp(-t/z)}{1-z}\,\dd z
                    =\frac{\exp(-t)-1}{-t}.
\]
Consequently \eqref{eq:invariant} becomes
$\Phi_r(a,t;C)\sigma_z$ with $\Phi_r$ as in \eqref{eq:poly}.
On exchanging the ends of a bridge the new coordinate is
$y=z/(z-1)$. We have $t_y=-t$, $e_y/e_z=\exp(-t)$ and
$a_y=-w a$. These give the substitutions in Remark~\ref{rem:exchange}.

\subsection{The invariant value and the insertions}\label{sec:elim}

We use the normalized cone of Section~\ref{sec:compare},
with the restrictions in \eqref{eq:normmap} and \eqref{eq:ideal}.
By Lemmas~\ref{lem:constant} and \ref{lem:split} its pointed
source term on $B$ is acyclic. The map term there in frame
$e_z$ is the pullback of $V_0=T_{X_\delta}$. Write $V$ for the
variation in this column. We identify $V_0$ with the tangent
of the rigidified sector, using inversion when needed.

\step{The tail}
In the outside frame at $1$ the matching row is
$wV-\dd\ev_i$. The isomorphism $w\,\id_{V_0}$ eliminates
$V$ and its matching homotopy. Thus the fiber is the
pullback of $\bT_{S_-}$, with $V=w^{-1}\dd\ev_i$.
At the old marking $\infty$ the two frames agree. Hence
a class of type $(p_i,q_i)$ acquires $w^{-1}$ on each of
its $p_i$ cotangent factors. Its descendant factor becomes
$a^{m_i}$ by \eqref{eq:aut}.

\step{The bridge}
The two rows in the outside frames are
\[
                   V-\dd f_A,\qquad w V-\dd f_B .
\]
Write $h_A,h_B$ for the corresponding nullhomotopies.
Subtracting $w$ times the first row from the second replaces
the second row and its nullhomotopy by
\[
                w\,\dd f_A-\dd f_B,\qquad h_B-wh_A .
\]
The first row has identity coefficient on $V$. Eliminating
it sets $V=\dd f_A$ and removes a contractible pair.
Hence $D_{Z',t}$ is the pullback of $D_w$ of
Section~\ref{sec:diag}, also for dependent equations.

\step{The determinant variable at $x$}
For $r\geq1$ we also need $C$. Near the lift $u=1$ of $x$
in \eqref{eq:cover} the map comes from the base. A frame of
$\pi_\delta^*\det T_X$ constant in $u$ gives a lift of the
source field with zero vertical coefficient. For the target
term of \eqref{eq:jetmap}, Section~\ref{sec:jets} identifies
the inverse image of $V_0$ in $\pi_\delta^*\At(\det T_X)$ with
$\At(\pi_\delta^*\det T_X)$, preserving the scalar subbundle.

It follows that $C$ is the class $c_1(\pi_\delta^*\det T_X)$
evaluated on $V$. If the line has nontrivial band character,
its $o$th power descends along $q_\delta$. Dividing the first
Chern class of this power by $o$ gives $c_\delta$ on
$Y_\delta$. In particular all the eigenbundles in
\eqref{eq:age} contribute to the class, although only $V_0$
occurs in the matching rows.

With pullbacks to $Z'$ understood we obtain
\begin{equation}\label{eq:table}
 \begin{array}{c|ccc}
        &D_{Z',t}& C & \alpha_t\\ \hline
  \text{tail} &\bT_{S_-}&w^{-1}c_i&
         A\big[i\leftarrow a^{m_i}w^{-p_i}\ev_i^*\gamma_i\big]\\[2pt]
  \text{bridge} &D_w&c_{A_0}& A .
 \end{array}
\end{equation}
For $r=0$ omit the $C$ column. The remaining curve carries
the frame $e_*$, so its classes pull back unchanged.

\subsection{The age in the determinant}\label{sec:frames}

Compare the frame $\sigma_z$ of Section~\ref{sec:det}
with the determinants in \eqref{eq:table} at $t$ and at $0$.
On a bridge the two fiber sequences for $D_w$ and $D_1$
have the same source and target and thus identify their
determinants.

\begin{lem}\label{lem:frames}
In these identifications the value of $\sigma_z$ is
\begin{equation}\label{eq:frames}
  \begin{cases}
      w^{\,e-\alpha_{\lambda_i}}&\text{on a tail},\\
      w^{\,\al-1}&\text{on a bridge with $A_0$ of type $\lambda$}.
  \end{cases}
\end{equation}
\end{lem}
\begin{proof}
Keep $V_0$ as a separate column. The divisors of
\eqref{eq:twoquot} miss the nodes. In the normalization
triangles the remaining curve, smoothing lines and matching
rows use $e_*$ at both $t$ and $0$. Thus we need only compare
the monomial bases on $B$ with the cohomology bases given by
$e_z$. We start with $F$, allowing a nonzero value at $x$.

\step{The two lines on the coarse curve}
Let $K=\cO_{\bP^1}(-\varepsilon[\infty])$, $\varepsilon=0,1$,
with its usual frame on the affine $z$-line. In
\eqref{eq:twoquot}, for $\varepsilon=0$ the global section
$e_z$ gives the first basis vector on $D_+$. For $\varepsilon=1$
there is no global section. The remaining vectors map to
$H^1(K(-h[0]))$. On the standard overlap they are represented by
\[
               z^j\exp(t/z),\qquad 1-\varepsilon\leq j<h.
\]
Indeed we divide out the powers $\geq h$ from the chart of $0$
and those $\leq-\varepsilon$ from the chart of $\infty$.
In the resulting monomial basis this matrix is triangular
with unit diagonal. The calculation for $D_-$ sets $t=0$.
Thus the determinant ratio is one for either $K$, also after
tensoring by a vector bundle from the base.

\step{The source}
The logarithmic tangent line on $B$ occurs in degree $-1$
of $F$ with global frame the lift of $(1-z)\partial_z$.
Thus $\dd z$ is $1-z$ times the dual frame, giving norm
ratio $\exp(-t)=w^{-1}$ by \eqref{eq:moments}.
Passing from $E_t$ to $D_t$ in \eqref{eq:cone} uses the
same inside frame at $x$, hence gives no further factor.

\step{The target}
For the summand $V_b$ take sections satisfying
$s(\zeta u)=\zeta^b s(u)$ on the cover. We obtain the
constant bundle for $b=0$. For $0<b<o$ the scalar
generators at $0$ and $\infty$ are $u^b$ and $u^b/z$.
Indeed in the parameter $1/u$ at $\infty$ we have
\[
            \frac{u^b}{z}=\frac{1-z}{z}\,u^{b-o},
\]
a unit times $(1/u)^{o-b}$. The transition $z^{-1}$ gives
the coarse sheaf $\cO(-[\infty])\tn V_b$. Since coarse
pushforward is exact and $\cL_t|_B$ comes from the coarse
curve, the calculation for $K$ gives determinant ratio one
in these frames.

At $x$ we used the constant frame on the cover. Relative
to $u^b$ the change is $u^{-b}=(1-z)^{-b/o}$, with value
$1$ at our lift of $x$. Its norm ratio is $w^{b/o}$ by
\eqref{eq:moments}. Before eliminating $V_0$ we get
\begin{equation}\label{eq:agefactor}
                  \prod_{b=1}^{o-1}w^{(b/o)\rk V_b}
                                =w^{\alpha_\delta}.
\end{equation}
Each factor is the determinant of a scalar on $V_b$,
independent of its frame.

\step{Eliminating the invariant column}
On a bridge we eliminate $V_0$ by the identity and a
row operation of determinant one (Section~\ref{sec:elim}).
On a tail the pivot is $w\,\id_{V_0}$, contributing
$w^{d_\delta}$. Transport between the evaluation bundles
cancels in the ratio at $t$ and $0$. Thus the source and
target on a bridge give $w^{\al-1}$ since $\delta=\lambda$.
On a tail $\delta=\lambda_i^\vee$, so \eqref{eq:agepair}
gives $w^{-1+\alpha_\delta+d_\delta}=w^{e-\alpha_{\lambda_i}}$.
\end{proof}

\subsection{The sum of the contributions}

\begin{proof}[Proof of Theorem~\ref{thm:res}]
By Section~\ref{sec:theta} the value at $a=0$ is $\mathcal J$
and $\CT_t$ commutes with the counits. At $a=1$ apply
Lemma~\ref{lem:loc} to $D_t\tn L_t^\vee$ and $u_t$ over the
order $r$ thickening, with the coefficients of \eqref{eq:Theta}.
Section~\ref{sec:impose} gives the cohomological bound,
and Sections~\ref{sec:null} and \ref{sec:normalchar} give the
lift, nullhomotopy and units.

Twisting by $L_t^\vee$ contributes $L_t^\ell$ from the
inverse Euler factors and $L_t^{N-\ell}$ from the dual
determinant, cancelling $L_t^{-N}$ in \eqref{eq:homogenization}.
Taking determinants in the smoothing fiber sequences at $t$
and $0$ gives
\[
   \mathcal R_t|_{Z'}\simeq
   \frac{\det D_{Z',t}}{\det D_{Z',0}}\tn
   \bigotimes_j (B_j\tn N_j^\vee).
\]
Each $B_j\tn N_j^\vee=M_j$ cancels the $M_j^\vee$ from
division in \eqref{eq:divide}. Apart from $\cP_r$ the
remaining coefficient is therefore
\[
       \det D_{Z',0}^\vee[N-\ell]\simeq K_{Z'}
\]
by Proposition~\ref{prop:tangentmatch}. We use the normalized
cone of Section~\ref{sec:compare} to restrict the insertions.
For the absolute trace on $Z'$ only the determinant comparison
is needed, by Appendix~\ref{app:absolute}.

In the frame on $B$ give $a$ and each exterior generator
weight one. The numerator has weight $N$ and the denominator
weight $\ell$. A term of exterior degree $j$ therefore has
power $a^{N-\ell-j}$ in the expansion in $a^{-1}$. The
zero-section homomorphism selects $j=N-\ell$, precisely
$\CT_a$. Both vanish for $N<\ell$. Otherwise $S_-$ on a
tail and $R$ on a bridge have nonnegative virtual dimension
as required in \eqref{eq:comp}.

\step{The tail}
All entries of \eqref{eq:table} on a tail come from $S_-$.
By Lemma~\ref{lem:gerbetrace} the gerbe degree $1/o$ cancels
the $o$ from \eqref{eq:euler}. Substituting $C=w^{-1}c_i$
and combining $a^{m_i}w^{-p_i}$ with \eqref{eq:frames}
gives \eqref{eq:rawone}.

\step{The bridge}
After the gerbe trace, \eqref{eq:table} leaves $\epsilon_{D_w}$
on $Z$. With the determinant identification of
Lemma~\ref{lem:frames}, Proposition~\ref{prop:diag} inserts
$\bar\Delta_{w,\lambda}$ on $R$ coefficient by coefficient.
The inverse normal factors, gerbe degree and frame give
\[
          o^2\cdot\frac1o\,w^{\al-1}\bar\Delta_{w,\lambda}
                =w^{-1}\Delta_w|_{Y_\lambda\times Y_{\lambda^\vee}}
\]
by \eqref{eq:rigid}. With $D_w$ eliminated by
\eqref{eq:weighted}, we apply \eqref{eq:comp} to $\bT_R$
and obtain \eqref{eq:rawtwo}.

By Section~\ref{sec:unordered} the trace on $Z'_{[\Gamma]}$
is half the trace on $\widetilde Z'_{[\Gamma]}$. As
$[\Gamma]$ varies, each ordered piece $Z'_\Gamma$ occurs
once in these covers by Section~\ref{sec:impose}. Adding
the tails and taking $\CT_t$ gives \eqref{eq:master}.
\end{proof}

\section{Examples and checks}\label{sec:checks}

We use the examples to check the grading, the multiplicities
at the nodes and the contribution of the moving part of
$T_X$ to $c_\lambda$. Throughout we use
\[
 \int_{\M_{0,l}}\prod_{i=1}^l\psi_i^{a_i}
       =\frac{(l-3)!}{\prod_i a_i!},\qquad \sum_i a_i=l-3 .
\]
Indeed some $a_i$ is zero, so this follows by induction from
the string equation and $\int_{\M_{0,3}}1=1$.

\subsection{The low modes and the dual grading}\label{ex:low}

The nodal sum is empty for $k=-1,0$. For $k=-1$ the
polynomial in \eqref{eq:invariant} is $1$. On a tail
$\CT_a$ selects $j=m_i-1$, giving the string equation.

For $k=0$ the polynomial multiplying $\sigma_z$ is
$C+s l-a/t$. The $i$th marking contributes $m_i+b(\gamma_i)$
times the original invariant, together with the invariant with
$\tau_{m_i-1}(c_{\lambda_i}\gamma_i)$ in slot $i$ if $m_i>0$.
By \eqref{eq:degree} the ages cancel in the sum
\[
 \sum_i(m_i+b(\gamma_i))
  =(1-g)(d-3)+\int_\beta c+n-\frac{e n}{2}
  =\int_\beta c+s(2g-2+n).
\]
Since $c$ is untwisted, this is the coefficient given by
the divisor and dilaton equations for $c_x+s\psi_x$
\cite[Theorem 8.3.1]{AGV}.

\step{Positive degree on $\bP^1$}
Take $g=0$, degree $D\geq1$ and no old markings. Then
$k=2D-2$ by \eqref{eq:degree}. We compute the two sides of
\eqref{eq:target} independently, using only genus zero
recursion and the string and divisor equations.

Let $H$ be the point class. Put
\[
 A_D=\bkt{\tau_{2D-1}(\one)}_{0,D},\qquad
 B_D=\bkt{\tau_{2D-2}(H)}_{0,D},\qquad
 \mathsf H_m=\sum_{i=1}^m\frac1i .
\]
Evaluation identifies $\M_{0,1}(\bP^1,1)$ with $\bP^1$
and the cotangent line with $\Omega^1_{\bP^1}$. Thus
$A_1=-2$ and $B_1=1$. For $D\geq2$ add two primaries $H,H$
to each bracket. Applying the divisor equation twice and
genus zero topological recursion \cite[\S1.3]{LT} gives
\[
             D^2 A_D+2D B_D=A_{D-1},\qquad
             D^2 B_D=B_{D-1}.
\]
Indeed either divisor can lower the descendant of $\one$
and multiply its class by $H$. A second such multiplication
gives zero. In the recursion the component with both primaries
has three markings. Its degree zero term contains $H^2$,
and in degree $a>0$ its dimension $2a+1$ forces $a=1$ and
a third point class. Three distinct points give
$\bkt{H,H,H}_{0,1}=1$. The dual insertion on the other
component is $\one$, which we remove by string.

It follows that $B_D=1/(D!)^2$ and
$A_D/B_D=A_{D-1}/B_{D-1}-2/D$, so $A_D=-2\mathsf H_D B_D$.
The insertion at $x$ is $\prod_{\nu=1}^{2D-1}(2H+\nu\psi_x)$,
where we suppress the pullback of $H$. Since $H^2=0$, we get
\[
 \mathcal J=(2D-1)!\big(A_D+2\mathsf H_{2D-1}B_D\big)
  =\frac{2(2D-1)!}{(D!)^2}(\mathsf H_{2D-1}-\mathsf H_D).
\]

For \eqref{eq:node} take an ordered splitting $D=d_1+d_2$.
Stability requires $d_1,d_2>0$. At $h=0$ the first class is
$\one$ or $H$. In either case $m+b_a=2d_1-1$ by dimension,
so the factor at $\nu=2d_1-1$ gives $[-(2d_1-1)]^k_0=0$.
At $h=1$ we have
$(\rho\tn1)\Delta=2H\tn H$, cancelling the factor $1/2$.
Now $b_a=1$, $m=2d_1-2$ and $j=2d_2-2$. In taking the coefficient
of $y$ in the rising product we must take $y$ from the
unique factor with zero constant term. Thus
\[
       (-1)^{m+1}[-m-b_a]^k_1=(2d_1-1)!(2d_2-1)! .
\]
The two integrals are $B_{d_1}$ and $B_{d_2}$.
Since $\rho^2=0$, we obtain
\[
       \tfrac12 I_{\rm nodes}=
        \sum_{\substack{d_1+d_2=D\\d_1,d_2>0}}
          \frac{(2d_1-1)!(2d_2-1)!}{(d_1!)^2(d_2!)^2}.
\]

To sum the convolution, let $U=x(1+U)^2$, $U(0)=0$, and
put $F=\log(1+U)$. Lagrange inversion gives
\[
 [x^D]G(U)=\frac1D[z^{D-1}]G'(z)(1+z)^{2D}.
\]
Indeed take the residue of $x^{-D}\dd G(U)$ and substitute
$x=z/(1+z)^2$. Applying this first to the logarithm and
then to its square gives
\begin{align*}
 [x^D]F&=\frac1D\binom{2D-1}{D-1}=\frac{(2D-1)!}{(D!)^2},\\
 [x^D]F^2&=\frac2D[z^{D-1}](1+z)^{2D-1}\log(1+z)\\
 &=\frac2D\binom{2D-1}{D-1}(\mathsf H_{2D-1}-\mathsf H_D)
 =\mathcal J .
\end{align*}
The last line follows by differentiating $\binom{u}{D-1}$
at $u=2D-1$. Thus $\tfrac12 I_{\rm nodes}=\mathcal J$,
including the empty sum in degree one.

If we used $-m-1+b_a$ in \eqref{eq:node}, the arguments
for $h=0$ would be $-2d_1$ and $2-2d_1$. Both products
would still vanish. For $h=1$ the zero factor would occur
at $\nu=2d_1-2$, giving $-(2d_1-2)!(2d_2)!$ after the sign
$(-1)^{m+1}$. The sum would be negative for every $D\geq2$.
For instance, in degree two we get $-2$ in place of
$\mathcal J=6A_2+22B_2=1$.

\subsection{A point and a classifying stack}\label{ex:point}

For a point $c=0$, $b=1/2$, $s=3/2$ and $S=\M_{g,n+1}$.
Since $D_0=T_S$, the fiber criterion makes $D_t$ a bundle
on each thickening. Independent node parameters and trivial
target matching give the ordinary Koszul complex. Only the
source contributes to \eqref{eq:frames}, giving $w^{-1}$.

Write $\bkt{\tau_{m_1}\cdots\tau_{m_n}}_g$
for the integral of the corresponding cotangent classes.
Put $\tau_I=\prod_{i\in I}\tau_{m_i}$ and let $\tau$
denote the product for the full list. Multiplying
\eqref{eq:target} by $2^{k+1}$ gives
\begin{equation}\label{eq:point}
\begin{aligned}
 &(2k+3)!!\bkt{\tau_{k+1}\tau}_g\\
 &=\sum_i \frac{(2m_i+2k+1)!!}{(2m_i-1)!!}
                       \bkt{\tau_{m_i+k}\tau_{\widehat i}}_g\\
 &\quad+\frac12\sum_{\substack{m+j=k-1\\m,j\geq0}}
                       (2m+1)!!(2j+1)!!\\[-2pt]
 &\qquad\quad{}\cdot\left(
       \bkt{\tau_m\tau_j\tau}_{g-1}
       +\sum_{\substack{g_1+g_2=g\\ I\sqcup J=\{1,\ldots,n\}}}
          \bkt{\tau_m\tau_I}_{g_1}
          \bkt{\tau_j\tau_J}_{g_2}\right).
\end{aligned}
\end{equation}
Here $(-1)!!=1$, $\widehat i$ means deletion of $i$,
and we omit unstable terms. In $[-m-1/2]^k_0$ the first
$m+1$ factors are negative.
Reading them backwards gives the first double factorial
and the remaining $j+1$ give the second. This is the
labelled recursion of \cite[\S6.1]{Get}, written there
with Gamma functions.

\step{Counting the orderings}
Take $g=0$, $k=1,2$ and $k+3$ old unit primaries. Each
stable splitting has a side with two labels. Putting it
first gives exponents $0,k-1$ and coefficient $-[-1/2]^k_0$,
unchanged by reversal (Remark~\ref{rem:exchange}). There
are $\binom42=6$ ordered splittings of type $2+2$ and
$2\binom52=20$ of types $2+3$ and $3+2$. Thus
\[
 \begin{aligned}
   k=1,\quad &\frac{15}4=4\cdot\frac34
                   +\frac12\cdot6\cdot\frac14,\\
   k=2,\quad &\frac{105}8=5\cdot\frac{15}8
                   +\frac12\cdot20\cdot\frac38 .
 \end{aligned}
\]
For instance, $(\{1,2\},\{3,4\})$ and its reverse index
two distinct pieces of the same ordering cover.

Both kinds of nodes occur for $g=2$, $n=0$, $k=3$, as in the
first calculation of \cite[\S6.1]{Get}. The nonseparating
terms have $(m,j)=(0,2),(1,1),(2,0)$. The separating term
has two genus one factors and $m=j=1$. By string and
dilaton, $\bkt{\tau_0\tau_2}_1=\bkt{\tau_1\tau_1}_1
=\bkt{\tau_1}_1=1/24$. Thus
\[
 945\bkt{\tau_4}_2
       =\frac12\left(\frac{15+9+15}{24}+
                               \frac{9}{24^2}\right),
 \qquad \bkt{\tau_4}_2=\frac{1}{1152}.
\]

\step{A classifying stack}
For a finite group $G$ take the sector units of $BG$ indexed
by conjugacy classes $C_i$. All ages vanish. Following
\cite[Proposition 3.4 and Lemma 3.5]{JK} put
\[
 \Omega_g(C_1,\ldots,C_n)=
 \frac1{|G|}\#\left\{
 \begin{array}{c}
 (a_l,b_l)_{l=1}^g\in(G^2)^g,\quad h_i\in C_i\\
 \displaystyle\prod_{l=1}^g[a_l,b_l]\prod_{i=1}^nh_i=1
 \end{array}\right\},
 \qquad [a,b]=aba^{-1}b^{-1}.
\]
The monodromy data on a smooth curve are taken modulo
simultaneous conjugation, giving degree $\Omega_g$ over
$\M_{g,n}$. Reversing the handles and interchanging $a_l,b_l$
inverts the product of commutators as in \cite{JK}.
Since $T_{BG}=0$, the virtual class is the ordinary class.
The cotangent classes come from $\M_{g,n}$, so $\Omega_g$
multiplies the point invariant. An extra untwisted marking
leaves the degree unchanged.

For a class $C$ and $h\in C$ write $z_C=|Z_G(h)|$.
Its sector is $BZ_G(h)$ before rigidification, so the
inverse pairing with the inverse class is $z_C$.

At a separating node let $a(h)$ and $b(h^{-1})$ count the data
on the two components with the last element fixed as indicated,
before division by $|G|$. Both are class functions. Hence
\[
 z_C\frac{|C|a(h)}{|G|}\frac{|C|b(h^{-1})}{|G|}
       =\frac{1}{|G|}\sum_{h'\in C}a(h')b((h')^{-1}).
\]
Summing over $C$ restores the uncut degree, since the two
relations determine the intermediate element uniquely.
The order of classes is immaterial. The move
$(u,v)\mapsto(uvu^{-1},u)$ exchanges adjacent classes
while preserving the product. To move a handle conjugate
both its entries together.

At a nonseparating node we sum over $h\in C$ and
$h'\in C^{-1}$. There are exactly $z_C$ elements $b$ for
which $h'=bh^{-1}b^{-1}$. Multiplication by the inverse
pairing therefore replaces $hh'$ by $[h,b]$ and restores
the missing handle. Hence every term of \eqref{eq:point}
is multiplied by $\Omega_g$.

\step{A loop with inverse sectors}
Take $G=\mu_D$, $g=k=1$ and one old unit. For $\zeta\in\mu_D$
of order $o$, both evaluations on $R=B\mu_D$ after inversion
land in $B(\mu_D/\langle\zeta\rangle)$. There are $D/o$
matching isomorphisms, each with stabilizer of order $D$.
Thus $Z$ has degree $1/o$. Together with the gerbe and
the inverse normals we get $(1/o)(1/o)o^2=1$.

Each ordered label contributes $-[-1/2]^1_0=1/4$.
After division by two, distinct inverse labels contribute
$1/4$ together and a self-inverse label contributes $1/8$. The loop gives $D/8$.
Using $\Omega_1(\{1\})=D$, string and $\bkt{\tau_1}_1=1/24$
we obtain
\[
                 \mathcal J=\frac{15D}{96}
                    =\frac{3D}{96}+\frac D8=I_1+\frac D8 .
\]

\subsection{Opposite twisted markings on a root stack}\label{ex:root}

Let $X=\sqrt[D]{(Y,L)}$ be the $D$th root of a smooth divisor
$L$ in a smooth projective variety $Y$, $D\geq2$. Since a
constant map meets at most one component of $L$ we may assume
$L$ connected. Locally a transverse parameter is the $D$th
power of one on the cyclic cover. Put $\theta=b/D$, $0<b<D$.
Write $\alpha_\theta$ for the class induced by
$\alpha\in H^*(L)$ on the sector of age $\theta$, and
$\delta_\theta$ for its unit. The corresponding inertia
component is the root gerbe with band $\mu_D$. The element
has order $o=D/\gcd(b,D)$, so rigidification leaves a
stabilizer of order $D/o$. Hence
\[
 \eta(\alpha_\theta,\beta'_{1-\theta})
                   =\frac1D\int_L\alpha\beta',
 \qquad
 c_\lambda=c_1(T_L)+\frac1D c_1(N_{L/Y}) .
\]
The second equality follows since the $D$th power of the
normal line of the root gerbe comes from $N_{L/Y}$.

\step{The common geometry}
In genus zero and degree zero take opposite twisted
markings and $n-2$ ordinary ones, $n\geq3$. The virtual class
pushes forward to $[L\times\M_{0,n}]/D$. Indeed the coarse
map is constant with value in $L$. Over a fixed image and a
smooth pointed curve the monodromies specify a unique bundle
up to isomorphism, with automorphism group $\mu_D$, as in
Section~\ref{ex:point}. This accounts for the degree even
when $b$ and $D$ have a common factor.

On a tree the product-one relation on each component
propagates the two monodromies along the path joining
the markings. The other nodes are untwisted. By
Section~\ref{sec:frames} the coarse invariant normal
line is $\cO(-1)$ on each component of the path and
$\cO$ on the others. A twisted node has no fixed normal
direction. At the remaining nodes, differences of constants
on each attached tree give an isomorphism onto the node
terms, starting at the attachment to the path. Thus the
normal line has neither $H^0$ nor $H^1$. The tangent
directions along $L$ are constant and have no $H^1$.
This proves the assertion about the virtual class. The
cotangent classes come from $\M_{0,n}$.

We will also use this argument for $\bP^1\times X$ in
degree $(1,0)$. Replace $\M_{0,n}$ by
$\M_{0,n}(\bP^1,1)$, allowing $n=2$. The extra tangent
summand has no $H^1$ by convexity, and the underlying
coarse map to $\bP^1$ is already stable.

\step{A root of a point}
Take $X=\mathcal C=\sqrt[D]{(\bP^1,\infty)}$, $k\geq0$
and $r=k+1$. To see which grading occurs at a node we
compare two lists of old insertions
\[
    \tau_\varepsilon(\delta_\theta),\quad
    \delta_{1-\theta},\quad
    \underbrace{\one,\ldots,\one}_{r+\varepsilon},
           \qquad \varepsilon=0,1 .
\]
Here $s=1$ and $c$ restricts to zero at the common image.
The old units give zero. If the two twisted markings stay
together, $b_a$ at the node is $0$ or $1$, and
$[-m-b_a]^k_0=0$ for $0\leq m\leq k-1$.

Otherwise put the vertex with the first marking first.
This accounts for both orders. If $l+\varepsilon$ units
lie there, the two exponents are $m=l-1$ and $j=r-l-1$,
$1\leq l\leq r-1$. The first node class has age $1-\theta$.
By Remark~\ref{rem:modes} the coefficient is
\[
 C_l=(1-\theta)_l(\theta)_{r-l},\qquad 0\leq l\leq r ,
\]
where we include the end values for convenience. The
vertex degrees and inverse pairing give $D^{-2}D$.
The first cotangent integral is
$\binom{l+\varepsilon-1}{\varepsilon}$ and the second is
one. Using the same genus zero multinomial formula at
the moving and old markings gives
\[
\begin{array}{c@{\quad}ccc}
 \toprule
 \varepsilon&D\mathcal J&D\sum_i I_i&(D/2)I_{\rm nodes}\\
 \midrule
 0&r!&C_0+C_r&\displaystyle\sum_{l=1}^{r-1}\binom rl C_l\\[5pt]
 1&(r+1)!&(1+\theta)_r+rC_r&
             \displaystyle\sum_{l=1}^{r-1} l\binom{r+1}{l+1} C_l\\
 \bottomrule
\end{array}
\]
In the first row \eqref{eq:target} is Vandermonde's identity
$\sum_l\binom rl C_l=r!$, obtained by taking the coefficient of
$z^r$ in $(1-z)^{-(1-\theta)}(1-z)^{-\theta}=(1-z)^{-1}$.
For the second row use
\[
 l\binom{r+1}{l+1}=(r+1)\binom rl-\binom{r+1}{l+1},
 \qquad
 \sum_{l=0}^r\binom{r+1}{l+1}C_l=(1+\theta)_r .
\]
For the last equality multiply by $-\theta$ and use the
same identity for $-\theta,\theta$ in degree $r+1$,
omitting the term $(\theta)_{r+1}$. Including $l=r$
in the node sum accounts for $rC_r$ and proves the
second row.

Using $-m-1+b_a$ interchanges $C_l$ and $C_{r-l}$.
The first row is symmetric. In the second row with $k=2$
the node sum is $6C_1+8C_2$, so the right hand side of
\eqref{eq:target} would change by $-2\theta(1-\theta)(1-2\theta)/D$.
For $D=3$, $b=1$ the old and nodal terms give
$520/81+128/81=8$, whereas the interchange gives
$520/81+124/81=644/81$.

\step{A root of a line}
Now let $X=\sqrt[D]{(\bP^2,L)}$ for a line $L$ and put
$H=c_1(\cO_L(1))$. On a nonidentity sector we have
\[
     c_\lambda=C_D H,\qquad C_D=2+\frac1D,\qquad
                    c_1(T_{Y_\lambda})=2H .
\]
Take $k\geq1$ and the old primary insertions
$\delta_\theta,\delta_{1-\theta}$ and $k$ units. Put
\[
       y=\theta-\tfrac12,\qquad
       F(v)=[v]^k_1=\frac{\dd}{\dd v}(v)_{k+1}.
\]
Exactly one divisor is required to integrate over $L$.
Since $s=1/2$ and $\int_{\M_{0,k+3}}\psi_x^k=1$, we have
$\mathcal J=(C_D/D)F(1/2)$. All old terms and splittings
have the same factor $C_D/D$. We divide by it and group
the terms according to the sector on which $\rho$ acts.

If the twisted markings separate, take the vertex carrying
$\delta_\theta$ first. Suppose $l$ of the units lie there.
The two curve integrals require
$m=l-1$, $j=k-l-1$, hence $h=1$. Both vertices integrate
over $L$, so the diagonal contributes $D$ times the inverse
pairing on $L$ and the two generic degrees give $D^{-2}$.
The first node insertion after multiplication by $c_\lambda$
has first Hodge index one and age $1-\theta$. Thus
$b_a=1-y$ and $-m-b_a=y-l$. Including the two old twisted
markings gives the normalized sum
\[
 T=F(y)+F(-y)+\sum_{l=1}^{k-1}(-1)^l\binom{k}{l}F(y-l).
\]

If the twisted markings stay together, take their vertex
first and put $l$ units on it. The node is untwisted. The
other vertex integrates the top class of $X$, leaving the
unit on the first leg before multiplication by $c$. We have
$m=l$, $j=k-l-2$, $h=1$ and $b_a=1/2$. The restriction of
$c$ to the common image again gives $C_D H$. With the $k$
old units the normalized sum is
\[
 U_0=kF(-1/2)+\sum_{l=0}^{k-2}(-1)^{l+1}
                         \binom{k}{l}F(-1/2-l).
\]
In both cases the choice of first vertex accounts for the
two orders, even if $\theta=1/2$, since the markings are
labelled.

By Remark~\ref{rem:modes}, $F(-k-v)=(-1)^k F(v)$. The
$k$th backward difference of $F$ is $(k+1)!$, since $F$
has degree $k$ and leading coefficient $k+1$. At $v=y$
the last term of this difference is $F(-y)$. At $v=-1/2$
the last two terms are $-kF(-1/2)$ and $F(1/2)$. Hence
\[
             T=(k+1)!,\qquad U_0=F(1/2)-(k+1)! ,
\]
which proves \eqref{eq:target} in this case. Replacing
$c_\lambda$ by $2H$ only on the twisted sectors would
decrease the right hand side by $T/D^2=(k+1)!/D^2$.

For example, with $D=3$, $b=1$, $k=2$, the normalized sums
from old markings, twisted nodes and untwisted nodes are
$11/3$, $11/6$ and $1/4$, respectively. They add up to
$23/4=F(1/2)$. Multiplying by $7/9$ gives
$\mathcal J=161/36$.

\subsection{An obstruction line on a root curve}\label{ex:lineobs}

On $\mathcal C=\sqrt[D]{(\bP^1,\infty)}$ consider two
examples with $\beta=0$, $k=1$ and the same obstruction
line. Only separating nodes occur in the first example
and only nonseparating nodes contribute in the second.

\step{The virtual class}
Take $l$ markings of ages $\theta_i$ with
$\sum_i\theta_i=2-g$, $g=0,1$, allowing ordinary markings
of age zero. The image is the stacky point. On the universal
curve over the stack of maps to $B\mu_D$ with these
monodromies let $L$ be the line of character one. A section
of $L$ on an irreducible component is zero or nowhere
vanishing, since $L^D$ is trivial. It vanishes on a component
with a twisted marking, hence everywhere by connectedness.
Riemann--Roch gives
\[
             H^0(L)=0,\qquad h^1(L)=g-1+\sum_i\theta_i=1 .
\]
In a local chart of $\mathcal C$ a deformation away from
the gerbe over a square-zero extension gives a section of
$L$ with coefficients in the ideal. The vanishing of $H^0$
excludes these deformations successively. The classical
space is therefore the stack of maps to $B\mu_D$, smooth
over twisted curves since $\mu_D$ is finite \'etale.
The extra obstruction $E=R^1\pi_*L$ contributes $c_1(E)$.

\step{The Riemann--Roch calculation}
Write $B(v)=\{v\}^2-\{v\}+1/6$, using the fractional part,
and $B_0=B(0)$. We describe how to integrate $-2c_1(E)$
against a monomial in coarse cotangent classes. The sign and
factor $2$ come from $R\pi_*L=-E$ and $2!$ in
\cite[(7.3.7.2)]{TsRR}. By
\cite[Proposition 3.4 and Lemma 3.5]{JK}, the degree over
$\M_{g,l}$ is $D^{2g-1}$. The terms away from the nodes give
\[
       D^{2g-1}\left(B_0\kappa_1-\sum_i B(\theta_i)\psi_i\right),
       \qquad \kappa_1=\pi_*(\psi_{l+1}^2),
\]
where here $\pi$ forgets an ordinary marking. In evaluating
the $\kappa_1$ term we can use the old cotangent classes on
$\M_{g,l+1}$, since the correction divisors have zero product
with $\psi_{l+1}^2$.

At a node of order $o$ the factor $o^2$ cancels the degree
$1/o$ of the node gerbe and the factor $1/o$ from the coarse
smoothing parameter, as in \cite[\S7.4]{TsRR}. We can
therefore integrate on the normalization using the degrees
of Section~\ref{ex:point}. For a separating node of age $u$
the coefficient is
$D^{2g_1-1}D^{2g_2-1}D B(u)=D^{2g-1}B(u)$.
Here $u$ is determined up to inversion by the markings on
one side and $B(u)=B(-u)$. The two orders cancel $1/2$.
For a nonseparating node in genus one the normalized degree
$1/D$ cancels the inverse pairing $D$. We sum
$\frac12 B(a/D)$ over $0\leq a<D$.

\step{Five twisted markings in genus zero}
For $l\geq4$ and $\sum_i\theta_i=2$ denote by $P_l(j)$
the integral of $c_1(E)\psi_j^{l-4}$. We obtain
\begin{align*}
 -2D P_l(j)={}&\binom{l-2}{2}B_0-B(\theta_j)
             -(l-3)\sum_{i\ne j}B(\theta_i)\\
 &+\sum_{\substack{a<b\\a,b\ne j}} B(\theta_a+\theta_b).
\end{align*}
Indeed the integral of $\psi_j^{l-4}\psi_{l+1}^2$ on
$\M_{0,l+1}$ is $\binom{l-2}{2}$. On the boundary the
component away from $j$ must be three-pointed, hence carries
just the pair $a,b$ besides the node.

Take $D=5$ and five old primaries $\delta_{2/5}$.
Using $B_0=25/150$, $B(2/5)=-11/150$ and $B(1/5)=1/150$
gives
\[
\begin{array}{clc}
 \toprule
 l & \text{ages, with the $j$th one first} & P_l(j)\\
 \midrule
 6 & 0,2/5,2/5,2/5,2/5,2/5 & -1/5\\
 5 & 2/5,2/5,2/5,2/5,2/5 & -3/25\\
 4 & 4/5,2/5,2/5,2/5 & -1/25\\
 \bottomrule
\end{array}
\]
No divisor term survives. In each of the ten splittings of
type $2+3$ the node on the first vertex has age $1/5$.
This vertex contributes $1/5$, cancelling the inverse
pairing. The second vertex gives the last row of the table.
Thus \eqref{eq:target} reads
\[
          2\left(-\frac15\right)
       =5\cdot\frac25\frac75\left(-\frac3{25}\right)
          +10\cdot\frac15\frac45\left(-\frac1{25}\right).
\]

\step{A twisted nonseparating node in genus one}
Take two old primaries $\delta_\theta,\delta_{1-\theta}$
and put $t=\theta(1-\theta)$. Write
\[
 P=\int_{1,2}c_1(E)\psi_1,\qquad
 Q=\int_{1,3}c_1(E)\psi_x^2 ,
\]
where the subscripts refer to maps to $B\mu_D$ with
these monodromies and $x$ is ordinary. The two old markings
give the same integral $P$ by the symmetry of $B$.
A separating node is untwisted, with both markings on the
rational tail. Its coefficient $b_a(1-b_a)$ is zero.
By Example~\ref{ex:firstmode} we have to check
\[
       2Q=2(1-t)P+\frac D2\sum_{a=1}^{D-1}u(1-u)R_u,
                  \qquad u=a/D ,
\]
where $R_u$ is the genus zero integral of $c_1(E)$ with
ages $\theta,1-\theta,u,1-u$. We compute both sides
independently.

Applying the preceding rule gives
\[
\begin{array}{c@{\quad}cccc}
 \toprule
 &\kappa_1&\text{markings}&\text{nonseparating}&\text{separating}\\
 \midrule
 -2P& 2DB_0/24&-2DB(\theta)/24&1/(12D)&0\\
 -2Q& 4DB_0/24&-D(B_0+4B(\theta))/24&1/(12D)&DB_0/24\\
 \bottomrule
\end{array}
\]
In fact string and dilaton give
$\bkt{\tau_0\tau_1\tau_2}_1=2/24$ and
$\bkt{\tau_0^2\tau_2^2}_1=4/24$ for the two $\kappa_1$
integrals. For the marking terms we also use
$\bkt{\tau_0^2\tau_3}_1=1/24$.
The two loop integrals on the normalized curve spaces are
one, and $\frac12\sum_{a=0}^{D-1}B(a/D)=1/(12D)$.
Only the tail carrying the two twists with $x$ on the
genus one component contributes to the last column. It
leaves $\psi_x^2$ on $\M_{1,2}$. Summing gives
\[
       P=-\frac{Dt+D^{-1}}{24},\qquad
       Q=-\frac{2Dt+D^{-1}}{24}.
\]

The formula for $P_4(j)$ gives
\begin{align*}
 -2D R_u&=2B_0-2B(\theta)-2B(u)+B(\theta+u)+B(\theta-u)\\
        &=2\min(\theta,1-\theta,u,1-u).
\end{align*}
For the second equality use inversion and interchange the
pairs to reduce to $0<\theta\leq u\leq1/2$, then expand.
We may suppose $b\leq D/2$. The finite sum we need is
\[
 \sum_{a=1}^{D-1}a(D-a)\min(a,D-a,b)
       =\frac{b(D-b)\big(D^2+b(D-b)+1\big)}6 .
\]
Both sides vanish at $b=0$, and their first differences
from $b-1$ to $b$ equal $\sum_{a=b}^{D-b}a(D-a)$.
Consequently the loop contributes
\[
   -\frac{t}{12}\big(D(1+t)+D^{-1}\big)=2Q-2(1-t)P .
\]
For $D=2$ the old and loop contributions are both $-1/16$,
giving $2Q=-1/8$.

\subsection{Degree one on a product with a root curve}\label{ex:orbpos}

Take $X=\bP^1\times\mathcal C$, genus zero, degree $(1,0)$
and $k=3$. Use three old primary insertions
$\delta_\theta,\delta_{1-\theta},\one$ from the second
factor. By Section~\ref{ex:root}, after multiplication by
$D$ the integrals reduce to degree one integrals on $\bP^1$,
with $c=2H$ for the point class $H$.

Here and in Section~\ref{ex:odd} we use the polynomial
\[
                F_k(v)=-2[v]^k_0+2[v]^k_1 .
\]
Indeed string removes the other primaries on the line
factor. We are left with the one-point integrals of
$\psi$ and $c$ in degree one, equal to $-2$ and $2$ by
Section~\ref{ex:low}. Writing $y=\theta-1/2$ we get
\[
 D\mathcal J=F_3(1/2)=\frac{247}{8},\qquad
 D\sum_i I_i=F_3(-1/2)+F_3(y)+F_3(-y)
                    =-4y^4+28y^2+\frac{191}{8}.
\]

For the nodes take the degree one vertex first. The constant
vertex contains $q=2$ or $3$ old markings, so $j=q-2$ by
integration on $\M_{0,q+1}$. In the first target factor its
node insertion has to be $H$, and the first leg starts with
$1$. In the second target factor there are two cases.
\begin{itemize}
\item If the two twisted markings are on the constant vertex,
the matching is untwisted. Its second leg is the unit and
its first leg is the point class of integral one on
$\mathcal C$. The first grading before multiplication by
$c^h$ is $v=1/2$.
\item If one twisted marking is on each vertex, the other
marking on the constant vertex is the unit. The first
grading is $v=y$ or $-y$. The two factors of $1/D$ for
the vertices combine with the inverse pairing $D$.
\end{itemize}
In either case the common multiplier $D$ cancels the
remaining $1/D$. We have $m=2-h-j$, and the first grading
after multiplication is $v+h$. Thus $-m-b_a=-2+j-v$.
String removes the $3-q$ old primaries on the line factor.
Including $(-1)^{m+1}$ in the two terms of $F_3$ gives
\[
    J(j,v)=2(-1)^j\big([-2+j-v]^3_0+[-2+j-v]^3_1\big)
             =(-1)^{j+1}F_3(v-j-1).
\]
The last equality uses Remark~\ref{rem:modes}. The four splittings give
\begin{align*}
 J(0,y)+J(0,-y)&=4y^4-28y^2+8,\\
 J(0,1/2)+J(1,1/2)&=\tfrac18-\tfrac98=-1 .
\end{align*}
Their sum is $4y^4-28y^2+7$. Adding the old insertions gives
$247/8$ as required. For instance, when $D=6$ and $b=2$, the two
factors in the pairing are $1/3$ from rigidification and $1/2$
from the stabilizer of the rigidified sector.

\subsection{Lines in projective space}\label{ex:flag}

Take $X=\bP^d$, $d\geq1$, genus zero, degree one and one old
insertion $\tau_m(H^p)$ for the hyperplane class. Dimension
gives $k=2d-1-p-m$. We take $k\geq-1$. There are no node
terms since a contracted vertex would need at least two
old markings. We check in particular the shift $h=k+1$.

The one-mark space is the flag variety
$F=\bP_G(S_2)$, where $G=\op{Gr}(2,d+1)$ and $S_2$ is its
tautological two-plane. The two-mark space is $F\times_G F$.
Indeed distinct points of the line give the open set off
the diagonal, and on the diagonal we attach the unique
three-pointed contracted component. Equivalently this fiber
product is the universal curve over the one-mark space.
These spaces have ordinary fundamental classes by convexity.
Write $H_i,H_x$ for the hyperplane classes. On the first
flag space write $H_i,H_i'$ for the roots of $S_2^\vee$,
with $H_i$ from the chosen line subbundle. The cotangent
class at the single mark is $\psi=H_i'-H_i$. This follows
from the tangent of a projective line at a point, which is
the Hom from the line representing the point to its quotient
in $S_2$. The diagonal is the zero of the map from the line
of $x$ to that quotient, hence has class $H_x-H_i'$.
Adding this divisor in the cotangent comparison gives
\[
                      \psi_i=H_x-H_i,\qquad\psi_x=H_i-H_x .
\]

For the projective bundle over the first flag space, pushing
a polynomial $P(H_x)$ down gives
$(P(H_i')-P(H_i))/(H_i'-H_i)$ by the projective bundle
relation. Thus the pushforward of the left integrand of
\eqref{eq:target} is
\[
 H_i^p\frac{\psi^m\prod_{j=0}^k
  \big((d+1)H_i+(d+1-s-j)\psi\big)
    -\delta_{m0}\big((d+1)H_i\big)^{k+1}}{\psi}.
\]
The numerator is divisible by $\psi$ as a polynomial.
Reversing the order of factors and using
$d+1-s-k=m+p+(1-d)/2$ gives \eqref{eq:old}. The subtraction
of the diagonal value occurs exactly when $m=0$, removing
the last shift.

\subsection{Hodge weights and the supertrace}\label{ex:hodge}

Take $g=1$, $\beta=0$, $k\geq1$ and $n$ old insertions
$\tau_{m_i}(\one)$ on any target of Theorem~\ref{thm:main}.
By \eqref{eq:degree} we may assume $\sum_i m_i=n-k$.
With $U,V$ as in the proof of Corollary~\ref{cor:scalar}, put
\[
 \mathbf m=(m_1,\ldots,m_n),\qquad
 C_{k,\mathbf m}=\frac{k(k+1)(n-1)!}{\prod_i m_i!}.
\]
Let $J_{\rm sep}$ and $J_{\rm loop}$ be the contributions
of separating and nonseparating nodes to $\tfrac12 I_{\rm nodes}$.
We claim that
\[
 \mathcal J-\sum_i I_i-J_{\rm sep}=C_{k,\mathbf m}(sU+V),
 \qquad J_{\rm loop}=C_{k,\mathbf m}\mathfrak c_X .
\]
Thus \eqref{eq:target} reduces to \eqref{eq:scalar}. We
compute the loop directly. For the other terms we first
treat primary units and then use string to allow descendants.
Together with Section~\ref{sec:direct} this gives a check
independent of Theorem~\ref{thm:res}.

\step{The loop}
In \eqref{eq:node} the normalization has genus zero and
$n+2$ markings. The sum of the cotangent exponents is
$n-1-h$. Thus at least one old marking is a primary unit.
As long as more than three markings remain, remove such
a unit by string \cite[Theorem~8.3.1]{AGV}. Each step lowers
both the sum of exponents and the number of old markings by
one. If $h>0$, after $n-1-h$ steps all exponents are
zero and $3+h$ markings remain. One more application of
string gives zero.
For $h=0$ we reach the three-point pairing of
Section~\ref{sec:unstable}. We get
\[
 \bkt{\prod_i\tau_{m_i}(\one)\,\tau_m(\phi_a)\tau_j(\phi_b)}_{0,0}
   =\frac{(n-1)!}{m!\,j!\prod_i m_i!}\eta(\phi_a,\phi_b),
                \qquad m+j=k-1 .
\]
Indeed the coefficient is $1$ for $n=1$, and string gives
the multinomial recursion.

Write $\nabla f(v)=f(v)-f(v-1)$. Since
$\nabla(v)_l=l(v)_{l-1}$, the signed sum for the first leg is
\[
 \sum_{m=0}^{k-1}(-1)^{m+1}\binom{k-1}{m}[-m-b_a]^k_0
 =-\left.\nabla^{k-1}(v)_{k+1}\right|_{v=-b_a}
 =\frac{(k+1)!}{2}b_a(1-b_a).
\]
The multinomial coefficient and the factor $1/2$ leave
$(n-1)!/(2(k-1)!\prod_i m_i!)$ outside the sum.
Contracting with the inverse pairing as in
Corollary~\ref{cor:scalar} gives
\[
 J_{\rm loop}=\frac{C_{k,\mathbf m}}4
       \sum_a(-1)^{|\phi_a|}b_a(1-b_a)
      =C_{k,\mathbf m}\mathfrak c_X ,
\]
since $b_a-1/2$ is the eigenvalue of $\mu$ on $\phi_a$.

\Needspace{8\baselineskip}
\step{Primary units}
Suppose $n=k$, so all $m_i=0$. Put
\[
             Q_k(v)=(v)_{k+1},\qquad
             P_k(v)=UQ_k(v)+VQ_k'(v).
\]
For $\mathcal J$ remove all $k$ units by string. For $I_i$
remove the $k-1$ units other than the changed marking.
In both cases the exponent left at the last marking is
$1-h$ for the term in $c^h$. This gives $U$ for $h=0$
and $V$ for $h=1$. The corresponding coefficients are
$Q_k,Q_k'$. Since $b(\one)=s-1$, we obtain
\[
             \mathcal J=P_k(s),\qquad
             \sum_i I_i=kP_k(s-1).
\]

For a separating node put the rational vertex first.
The two orders give equal contributions by
Remark~\ref{rem:modes}, cancelling $1/2$. If $l$ old
units lie on this vertex, stability requires $l\geq2$.
String reduces its bracket to $\eta(\one,\phi_a)$ and
forces $m=l-2$. Thus the first leg has untwisted top
degree and $b_a=2-s$. Its bracket argument in
\eqref{eq:node} is $s-l$. Contracting $\eta(\one,-)$
against $(1\tn\rho^h)\Delta$ leaves $c^h$ on the other
leg. There $j=k-l+1-h$, so removing the $k-l$ units
again leaves exponent $1-h$. With the sign $(-1)^{l-1}$
and the choice of the $l$ labels we get
\[
         J_{\rm sep}=\sum_{l=2}^k(-1)^{l-1}
                             \binom{k}{l}P_k(s-l).
\]
Consequently
\[
  \mathcal J-\sum_i I_i-J_{\rm sep}
       =\nabla^kP_k(s)=(k+1)!(sU+V),
\]
since $\nabla^kQ_k(v)=(k+1)!\,v$ and differentiation
commutes with $\nabla$. Here $C_{k,\mathbf 0}=(k+1)!$.

\step{Unit descendants}
For $\mathcal E_k=-Z_X^{-1}L_k Z_X$ take the labelled
coefficient
\[
 R_k(\mathbf m)=[\hbar^0 Q^0]\left.
  \partial_{m_1,0}\cdots\partial_{m_n,0}\mathcal E_k
                  \right|_{t(z)=0}.
\]
For $k\geq1$ this is
$\mathcal J-\sum_i I_i-J_{\rm sep}-J_{\rm loop}$
by Lemma~\ref{lem:coeff}. At $k=0$ we have
\[
             R_0(\varnothing)=sU+V-\mathfrak c_X ,
\]
and $R_0$ on a nonempty list vanishes by the divisor and
dilaton equations as in Section~\ref{ex:low}.

For $k\geq1$ apply $L_{-1}$ to $Z_X\mathcal E_k=-L_k Z_X$.
String and the unstable terms of Section~\ref{sec:unstable}
give $L_{-1}Z_X=0$. Hence only the vector field part acts
on $\mathcal E_k$. Using $[L_{-1},L_k]=-(k+1)L_{k-1}$ from
Appendix~\ref{app:operator} gives
\[
  \left(\partial_{0,0}-
       \sum_{l\geq1}\sum_a t_l^a\partial_{l-1,a}\right)\mathcal E_k
      =(k+1)\mathcal E_{k-1}.
\]
Since $\sum_i m_i<n$ we may write $\mathbf m=(0,\mathbf u)$
after reordering. Taking labelled coefficients gives
\[
 R_k(0,\mathbf u)=(k+1)R_{k-1}(\mathbf u)
                  +\sum_{i:u_i>0}R_k(\mathbf u-\mathbf e_i),
\]
where $\mathbf e_i$ is the $i$th unit vector. Equal
exponents are counted with their labels.

We prove $R_k(\mathbf m)=C_{k,\mathbf m}R_0(\varnothing)$
by induction on $n$. The primary and loop calculations
give the case $n=k$. For $n>k$ substitute the induction
hypothesis and use
\[
 \frac{(k+1)C_{k-1,\mathbf u}}{C_{k,\mathbf m}}
     =\frac{k-1}{n-1},\qquad
 \sum_{i:u_i>0}\frac{C_{k,\mathbf u-\mathbf e_i}}{C_{k,\mathbf m}}
     =\sum_i\frac{u_i}{n-1}=\frac{n-k}{n-1}.
\]
For $k=1$ we take $C_{0,\mathbf u}=0$ since $\mathbf u$
is nonempty and $R_0(\mathbf u)=0$. The two ratios add
to one. Adding back $J_{\rm loop}$ proves the first formula.

\Needspace{11\baselineskip}
\step{Two primary units on a variety}
Take $k=n=2$ and put $b=s-1$. Write
\[
       \chi=\int_X c_d,\qquad H_c=\int_X c\,c_{d-1},\qquad
       T_2=\str_H(\mu^2).
\]
By Remark~\ref{rem:chern}, $U=\chi/24$ and $V=-H_c/24$.
Thus $\mathcal J=P_2(s)$, $\sum_i I_i=2P_2(b)$ and
\[
  J_{\rm sep}=-P_2(b-1)
       =\frac{b(1-b)(1+b)\chi-(1-3b^2)H_c}{24},\qquad
  J_{\rm loop}=\tfrac32(\chi/4-T_2).
\]
It follows that $R_2(0,0)=(12T_2-d\chi-2H_c)/8$, zero
by the Libgober--Wood identity \cite[Proposition~2.6]{Get}.
For an elliptic curve grading by half the total degree
would give $T_2=1/2$ in place of $0$.

\subsection{An odd pairing across a node}\label{ex:odd}

Let $X=\bP^1\times Y$ with $Y$ as follows.
\begin{enumerate}
\item $Y=C_0$ is a smooth projective curve of positive
genus. Put $D=1$, $\theta=0$ and $s=1/2$.
\item $Y=\sqrt[D]{(\bP^2,C_0)}$ for a smooth plane cubic
$C_0$, with $D\geq2$, $\theta=b/D$, $0<b<D$. Here $s=0$.
\end{enumerate}
Take genus zero, degree $(1,0)$ and $k=2$. Choose classes
$\alpha,\beta'$ on $C_0$ of types $(p,1-p),(1-p,p)$ with
$\int_{C_0}\alpha\beta'=1$. Use the old insertions in order
\[
          \tau_1(\alpha_\theta),\qquad
          \tau_0(\beta'_{1-\theta}),\qquad\tau_0(\one),
\]
omitting sector subscripts in the first case. In both cases
$N=5$ and the two sums in \eqref{eq:degree} equal $2$.

For $D>1$ take two opposite twisted markings and any
number of untwisted markings. With $l$ markings in all,
the virtual class pushes forward to
$[\M_{0,l}(\bP^1,1)\times C_0]/D$ by Section~\ref{ex:root}.
For $D=1$ the same formula follows from convexity.

Let $H$ be the point class on $\bP^1$. The odd classes exhaust
the degree on $C_0$, leaving only $2H$ from $c$. Put
$v=1+b(\alpha_\theta)=s+p+\theta$. The polynomial of
Section~\ref{ex:orbpos} is now $F_2(v)=-2v^3+8v+4$.
On the line the first marking gives the dilaton factor
$-2+2=0$ for $I_2,I_3$ and $-2+3=1$ for $\mathcal J$.
String at the last two markings then gives
$D\mathcal J=F_2(s)$ and $D I_1=F_2(v)$.
We continue to multiply every contribution by $D$.

The two orders cancel the factor $1/2$. Put the degree
one vertex first. The constant vertex requires $H$ at
the node on $\bP^1$. It carries all three markings or
just the last two, since $\psi_1$ vanishes on $\M_{0,3}$.
In the first case $\int_{\M_{0,4}}\psi_1=1$. In both
cases $j=0$ and $m=1-h$.

Let $1-u$ be the grading of the first leg before
multiplication by $c^h$. Then $b_a=1-u+h$, so
$-m-b_a=u-2$. With the sign $(-1)^{m+1}=(-1)^h$,
the one-point integrals $-2$ and $2$ on the line give
\[
 -2\big([u-2]^2_0+[u-2]^2_1\big)=-F_2(-u)
\]
by Remark~\ref{rem:modes}.

Suppose all three old markings lie on the constant vertex.
Its virtual class pushes forward to
$[\bP^1\times C_0\times\M_{0,4}]/D$, giving the entire
factor $1/D$. The degree one vertex has only an untwisted
node. Its source is a smooth rational curve, so the map
to $Y$ is constant and $H^1(\bP^1,\cO)=0$. Its moduli
space is therefore $\M_{0,1}(\bP^1,1)\times Y$ with its
ordinary fundamental class. The node class on $Y$ at the
constant vertex is the unit. Thus the first leg carries
the point class of integral one, so $u=s$ and the
contribution is $-F_2(-s)$.

Now suppose the odd markings separate. For $D>1$ each
vertex has two opposite twists, counting the node. Each
contributes $1/D$ and the inverse pairing supplies $D$,
giving $D^{-2}D=1/D$ before rescaling. The first leg
carries the unit on $\bP^1$ and the class complementary
to $\alpha$ on $C_0$ in the inverse sector.
It pairs with $H\alpha_\theta$, of grading $v$, so $u=v$.
The full dual of $\alpha_\theta$ would have grading $2-v$.

Keeping the old insertions in order gives
\[
 \int_{C_0\times C_0}
       \op{pr}_1^*\alpha\,\op{pr}_2^*\beta'\,[\Delta_{C_0}]
                         =\int_{C_0}\alpha\beta'=1 .
\]
Indeed the sign of moving the first odd node class past
$\beta'$ cancels the sign of $\int_{C_0}\beta'\alpha=-1$.
The dilaton factor on the line is $-2+1=-1$,
so the contribution is $F_2(-v)$. Thus \eqref{eq:target}
reduces to
\[
            F_2(s)+F_2(-s)=F_2(v)+F_2(-v)=8 .
\]
For $D=1$ and for $(D,b)=(3,1)$ the three contributions
sum to the last column.
\[
\begin{array}{cc@{\qquad}r@{\qquad}r@{\qquad}r@{\qquad}r}
 \toprule
 \theta&p&D I_1&-F_2(-s)&F_2(-v)&D\mathcal J\\
 \midrule
 0&0&31/4&-1/4& 1/4&31/4\\
 0&1&37/4&-1/4&-5/4&31/4\\
 1/3&0&178/27&-4&38/27&4\\
 1/3&1&268/27&-4&-52/27&4\\
 \bottomrule
\end{array}
\]

\subsection{Lines in genus one with both kinds of nodes}\label{ex:lineone}

Let $X=\bP^d$, $d\geq1$, and consider genus one and degree one
with no old markings. Dimension gives $k=d+1$. In this
subsection write
\[
      [v]_h=[v]^{d+1}_h,\qquad M=d+1,\qquad B=\binom M2 .
\]
Use $F,G$ of Section~\ref{ex:flag}, with $H,H'=H+\psi$ the
classes on $F$. We calculate the extra insertion on the universal
curve by means of the obstruction bundle and the two node
terms on the genus zero flag spaces.

\step{The obstruction bundle}
We have $F=\bP(T_{\bP^d})$ with $\psi$ the hyperplane class
of this second projective bundle description. Let $U$ be
the quotient of $T_{\bP^d}$ by the tangent to the line at
the chosen point. By the Euler sequence and the projective
bundle formula,
\begin{equation}\label{eq:flagint}
 c(U)=\frac{(1+H)^M}{1-\psi},\qquad
 \int_F H^{d-i}\psi^{d-1+i}=(-1)^i\binom{d+i}{i},
                          \quad 0\leq i\leq d .
\end{equation}
Indeed pushing forward $\psi^{d-1+i}$ gives the degree
$i$ part of $(1+H)^{-M}$.

The unmarked moduli space is $F\times\M_{1,1}$. A degree
one map has one component mapped isomorphically to a line.
Two distinct points of the line cannot have the same image.
Thus a connected contracted part cannot be attached in two
places, and stability and the genus condition leave a single
contracted genus one tail. We check the scheme structure as
well. At the attachment, smoothing maps to
$H^1(\cO_{\rm tail})\tn T_{\bP^d}$ by the inclusion of the
tangent to the line tensored with the coboundary for a
simple pole at the attachment $p$. In fact if the map on the
line has expansion $f(0)+v u+O(u^2)$ in a local coordinate
$u$, the substitution $u=q/v'$ for a tail coordinate $v'$
gives the principal part $qv/v'$ at first order. The
coboundary is from the sequence
\[
 0\longrightarrow\cO_{\rm tail}\longrightarrow
 \cO_{\rm tail}(p)\longrightarrow T_p{\rm tail}
                                      \longrightarrow0 .
\]
It is an isomorphism by duality, since the genus one
differential is nonzero at the smooth point $p$. This also
holds for the nodal one-pointed genus one curve. The
smoothing obstruction is therefore injective. On the
normalization the line has no map obstruction and the
matching is surjective by variation of the constant value.

Thus the tangent dimension equals $\dim(F\times\M_{1,1})$.
The gluing is proper since its source is proper and its
target separated. By uniqueness of the attachment it is
bijective on geometric points and preserves stabilizers,
hence is representable and finite. Thus the tangent
dimension is also the local dimension. The moduli stack is smooth
and the finite birational gluing is an isomorphism.
The remaining obstruction bundle is $\mathbb E^\vee\tn U$, where $\mathbb E$ is the
Hodge line on $\M_{1,1}$. The virtual class on the smooth
stack is therefore the Euler class
\[
                          c_{d-1}(U)-\lambda_1c_{d-2}(U).
\]
We set Chern classes of negative index equal to zero.
For $d=1$ the obstruction bundle has rank zero.

\step{The extra marking}
Write $J=\mathcal J$. Adding $x$ pulls the virtual class
back to the universal curve by the forgetful axiom.
This curve has the tail part $F\times\M_{1,2}$ and the
line part $(F\times_G F)\times\M_{1,1}$. Their fundamental
cycles add. On the tail only the term with $\psi_x^2$
and $c_x^d$ contributes. Indeed the term with a factor
$\lambda_1$ would need $H^{d+1}$. Using
$\int_{\M_{1,2}}\psi_x^2=1/24$ and
$\int_F H^dc_{d-1}(U)=1$ gives $M^d[s]_d/24$.

On the line the class of the cotangent at $x$ is $H-H_x$,
since the relative dualizing line includes the attachment,
as in Section~\ref{ex:flag}. We must take the term with
$\lambda_1$ to integrate over $\M_{1,1}$, so the line part
vanishes for $d=1$. The projective bundle divided difference
at $H,H'$ gives
\[
 24J=M^d[s]_d-
  \int_F c_{d-2}(U)
       \frac{\prod_{j=0}^{d+1}(M H+(M-s-j)\psi)-(M H)^{d+2}}{\psi}.
\]
Reversing the factors shows that the divided difference is
$\sum_{h=0}^{d+1}M^h[-s]_h H^h\psi^{d+1-h}$. For
$0\leq h\leq d$ the integral of
$c_{d-2}(U)H^h\psi^{d+1-h}$ is, by \eqref{eq:flagint},
\[
 [z^{d-h}](1+z)^{-M}\sum_{i=0}^{d-2}\binom Mi z^i
  =\delta_{h,d}-B\delta_{h,1}+M(B-1)\delta_{h,0}.
\]
For the last equality subtract the missing terms of
$(1+z)^M$ in degrees $d-1,d,d+1$. The term with $h=d+1$
vanishes since $H^{d+1}=0$. Thus
\begin{equation}\label{eq:lineone}
 24J=M\big((1-B)[-s]_0+B[-s]_1\big)
                         +M^d\big([s]_d-[-s]_d\big).
\end{equation}

\step{The separating node}
Choose the line leg first, cancelling the factor $1/2$ by
the two orders. The other leg is on
$\bP^d\times\M_{1,1}$ with virtual class
$M H^d-B\lambda_1 H^{d-1}$. Write $p$ for the exponent of
$H$ on the first leg before multiplication by $c^h$.
The constant vertex requires $(p,j)=(d,1)$ or $(d-1,0)$.
On the line we have $p+h\leq d$ and $m+j+h=d$. Thus
only the triples
\[
                (m,j,h)=(d-1,1,0),\ (d,0,0),\ (d-1,0,1)
\]
occur. Their bracket argument is $s-k$ in all three cases.
By \eqref{eq:flagint}, the three contributions after factoring
out $(-1)^d M/24$ are
$[s-k]_0,-B[s-k]_0,-B[s-k]_1$, respectively. Consequently
\[
 24J_{\rm sep}=(-1)^d M\big((1-B)[s-k]_0-B[s-k]_1\big)
              =M\big((1-B)[-s]_0+B[-s]_1\big).
\]
The last equality uses the reversal identity of
Remark~\ref{rem:modes}.

\step{The nonseparating node}
The normalization is $F\times_G F$. Put $D=d-h=m+j$.
The evaluation $F\times_G F\to\bP^d\times\bP^d$ is proper
birational, since two distinct points determine one line.
By pushforward and the binomial formula,
\begin{align*}
 \int_{F\times_G F}H_A^{p+h}H_B^{d-p}(H_B-H_A)^D
    &=[H_A^d H_B^d]\,H_A^{p+h}H_B^{d-p}(H_B-H_A)^D\\
    &=(-1)^{D-p}\binom Dp,\qquad 0\leq p\leq D .
\end{align*}
This includes $D=0$. Since $\psi_A=H_B-H_A=-\psi_B$,
the sign after including the cotangent powers and the
operator is $(-1)^{m+1+j+D-p}=(-1)^{p+1}$. For any $v$,
\[
 \sum_{p=0}^{D}(-1)^p\binom Dp [v-p]_h
      =\frac{(d+2)!}{(h+2)!}[v]^{h+1}_h .
\]
To see this, take the coefficient of the $h$th power of
the auxiliary variable after applying the backward difference
$D$ times to the rising product of length $d+2$. We obtain
\[
 J_{\rm loop}=-\frac12\sum_{h=0}^d M^h\frac{(d+2)!}{(h+2)!}
                  \sum_{m=0}^{d-h} [e/2-m-h]^{h+1}_h .
\]
The inner bracket is the elementary symmetric function of
order two in $L=h+2$ consecutive numbers. Their mean is
$D/2-m$ and the sum of their squared deviations from the
mean is $L(L^2-1)/12$. Hence the bracket is
\[
         \frac{L(L-1)}2(D/2-m)^2-\frac{L(L^2-1)}{24}.
\]
Summing the squares over $0\leq m\leq D$ gives
$(D+1)D(D+2)/12$. It follows that
\[
 J_{\rm loop}=-\frac{(d+2)!}{48}\sum_{h=0}^d\frac{M^h}{h!}
        (d+1-h)\big((d-h)(d+2-h)-h-3\big).
\]
The last polynomial equals $M T(h)-h T(h-1)$ for
$T(h)=h^2-(2d+1)h+d^2+2d-3$. The sum telescopes to
$M^{d+1}T(d)/d!$, with $T(d)=d-3$. Therefore
\[
           24J_{\rm loop}=s(d+2)M^{d+2}
                              =M^d\big([s]_d-[-s]_d\big).
\]
The second equality follows from the same order two symmetric
function with means $M/2+s$ and $M/2-s$. This accounts for
the second term of \eqref{eq:lineone}. For example,
\[
 \begin{array}{c@{\qquad}rrr}
 \toprule
 X & J_{\rm sep} & J_{\rm loop} & J\\
 \midrule
 \bP^1 & -1/12 & 1 & 11/12\\
 \bP^2 & -9/64 & 27/4 & 423/64\\
 \bP^3 & 24 & 0 & 24\\
 \bottomrule
 \end{array}
\]

\section{A direct calculation of the genus one constant}\label{sec:direct}

We prove Corollary~\ref{cor:scalar} directly by relating
the age shifts on $IX$ to Chern numbers of $IIX$.

\begin{prop}\label{prop:wood}
For a smooth proper orbifold $X$ as in Theorem~\ref{thm:main},
\begin{equation}\label{eq:wood}
 \str_H(\mu^2)=\frac1{12}
       \int_{IIX}\big(d\,c_{\rm top}(T_{IIX})
          +2\pi_2^*c\,c_{\rm top-1}(T_{IIX})\big).
\end{equation}
\end{prop}

This is Conjecture~3.2$'$ in \cite[Appendix A]{JT}. For a
variety it is the formula of Libgober and Wood \cite{LW}.
See also \cite[Proposition 2.6]{Get}. Under the Gorenstein
and crepant birational hypotheses of \cite[Assumption 4.5]{TChern},
\eqref{eq:wood} is proved in \cite[Proposition 4.6]{TChern}
using Batyrev's formula \cite[Corollary 3.10]{Bat} for stringy
Hodge numbers. Here the ages need not be integers and the coarse
moduli map need not be birational.

Following \cite[Appendix A]{JT} we apply Riemann--Roch
to the components of $IX$. For a commuting pair $(g,h)$
the age of $g$ and the action of $h$ on the normal bundle
give mixed terms. We first show that they cancel on averaging
over generating pairs of $\langle g,h\rangle$.

\subsection{Averages over generating pairs}\label{sec:averages}

We write characters of finite abelian groups additively, with
values in $\mathbb Q/\bZ$ represented in $[0,1)$. Put
\[
 B(u)=
 \begin{cases}u-1/2,&u\ne0,\\0,&u=0,\end{cases}
 \qquad
 C(v)=
 \begin{cases}\dfrac{\sqrt{-1}}2\cot(\pi v),&v\ne0,\\0,&v=0.\end{cases}
\]
We will use
\[
 A(u,v)=B(u)+\one_{\{u=0\}}C(v),\qquad
 D(u,v)=
 \begin{cases}
   1/\sin^2(\pi v),&u=0,\ v\ne0,\\
   0,&\text{otherwise}.
 \end{cases}
\]

\begin{lem}\label{lem:averages}
Let $G$ be a finite abelian group generated by at most two
elements. For a function of $(g,h)\in G^2$ write a bar for
its average over the ordered pairs generating $G$. Let
$\chi,\chi'$ be nontrivial characters of $G$, possibly equal.
Put $u=\chi(g)$, $v=\chi(h)$ and use primes for $\chi'$.
Then
\begin{equation}\label{eq:averages}
 \overline{(u-1/2)^2}=\frac1{12},\qquad
 \overline{A(u,v)A(u',v')}=0,\qquad
 \overline{D(u,v)}=\frac13 .
\end{equation}
\end{lem}

\begin{proof}
For any multiple $m$ of the exponent of $G$, changes of
generators by $\op{GL}_2(\bZ/m)$ act transitively on the
generating pairs. To see this, regard a pair as a surjection
$(\bZ/m)^2\to G$. By the Chinese remainder theorem we can
work with $m=p^e$. Write $G$ as the sum of at most two
nonzero cyclic $p$-groups. The rows of the surjection are
independent modulo $p$, by surjectivity onto $G/pG$.
Lift the entries to $\bZ/p^e$, adding a complementary row
if there is only one row. The resulting matrix is invertible,
so the surjection is the standard projection composed with
a change of basis. The case $G=0$ is immediate.

Let $n$ be the order of $\chi$. It follows from this same
transitivity for the cyclic image of $\chi$ that $(u,v)$
is uniform on
\[
      \{(r/n,s/n):0\leq r,s<n,\ \gcd(r,s,n)=1\}.
\]
Set $B_2(x)=x^2-x+1/6$ and denote the M\"obius function by
$\mu_{\rm ar}$. Since $\sum_{r=0}^{l-1}B_2(r/l)=1/(6l)$,
inclusion-exclusion gives
\[
 \sum_{\gcd(r,s,n)=1}B_2(r/n)
  =\sum_{l\mid n}\mu_{\rm ar}(n/l)\,l
                  \sum_{r=0}^{l-1}B_2(r/l)=0 .
\]
Here $r,s$ range over residues modulo $n$, and $n>1$.
This proves the first equality.

We prove the second equality by summing over \emph{all}
pairs in each subgroup $K\subset G$. These sums determine
the sums over generating pairs by induction on the order of
the subgroup. If either restricted character is trivial, the
product is zero, since $A(0,0)=0$. Otherwise let $n_1,n_2$
be the orders of the restrictions, and let
\[
 \Lambda\subset\bZ/n_1\times\bZ/n_2
\]
be their joint image, using the numerators of the two
fractions as coordinates. Both projections are surjective.
Every point of $\Lambda$ has the same number of preimages
in $K$. Dividing the sum over $K^2$ by the square of this
number gives
\begin{equation}\label{eq:sumC}
 |\Lambda|\sum_{(r,s)\in\Lambda}B(r/n_1)B(s/n_2)
       +\sum_{(r,s)\in\Lambda}C(r/n_1)C(s/n_2).
\end{equation}
Indeed the two mixed products sum to zero by oddness in
$h$. In the product of the two $C$'s the image of $g$ has
to be $(0,0)$.

The finite Fourier transform of $B$ is
\[
 \sum_{j=0}^{n-1}B(j/n)\exp(-2\pi\sqrt{-1}\,jr/n)=C(r/n).
\]
For $r=0$ this follows by oddness. Otherwise put
$\zeta=\exp(-2\pi\sqrt{-1}\,r/n)$ and use
$\sum_{j=0}^{n-1}j\zeta^j=-n/(1-\zeta)$.
By character orthogonality the second sum of \eqref{eq:sumC}
is therefore $|\Lambda|$ times the sum of
$B(r/n_1)B(s/n_2)$ over $\Lambda^\perp$. The orthogonal
complement is taken for the pairing
$(r,s),(a,b)\mapsto ra/n_1+sb/n_2$ with values in
$\mathbb Q/\bZ$.

It remains to compare the two sums of products of $B$.
Quotient the first cyclic group by the elements paired
with zero in $\Lambda$, and do the same for the second.
Surjectivity of both projections identifies these two
quotients by the relation $\Lambda$. Thus for a common
divisor $l$ of $n_1,n_2$ and a unit $k$ modulo $l$ we have
\[
 \Lambda=\{(r,s):s\equiv kr\bmod l\},\qquad
 \Lambda^\perp=\{(-ktn_1/l,tn_2/l):t\bmod l\}.
\]
For $l\mid n$, summing the arithmetic progression gives
$\sum_{r\equiv t\bmod l} B(r/n)=B(t/l)$, where $r$ is
taken modulo $n$. This also holds for $t=0$ by the choice
$B(0)=0$. The sum over $\Lambda$ is consequently
$\sum_{t\bmod l}B(t/l)B(kt/l)$. The sum over
$\Lambda^\perp$ is its negative. Both vanish for $l=1$.
This proves the desired cancellation in \eqref{eq:sumC}.

Finally $(u,v)\ne(0,0)$ on generating pairs. For such a pair
$A(u,v)^2=(u-1/2)^2-D(u,v)/4$. Taking $\chi'=\chi$ in
the second equality proves the last one.
\end{proof}

\subsection{Riemann--Roch on inertia}\label{sec:inertiaRR}

\begin{proof}[Proof of Proposition~\ref{prop:wood}]
Consider
\begin{equation}\label{eq:chiy}
 E(t)=\sum_\lambda e^{(\al-d/2)t}
       \sum_{p=0}^{d_\lambda}(-1)^p e^{pt}
                      \chi(X_\lambda,\Omega^p_{X_\lambda}).
\end{equation}
Here $\chi$ denotes holomorphic Euler characteristic.
Forms pull back under $q_\lambda$ and $Rq_{\lambda*}\cO=\cO$,
so we can equivalently use $Y_\lambda$. Thus $E(t)=\str_H\exp(t\mu)$
and $E''(0)=\str_H(\mu^2)$.

Apply the Riemann--Roch theorem of To\"en \cite{Toen}, in
the form \cite[Theorem A.0.6]{TsRR}, to $X_\lambda\to
\op{Spec}\bC$. The factorization required there is the identity
immersion of $X_\lambda$ followed by its smooth proper structure
map. The sectors have projective coarse spaces and the resolution
property by Appendix~\ref{app:classes}.
Summing the integrals over $I(X_\lambda)$ gives an integral
over $IIX$.

\step{The contribution of a component}
Choose a common multiple $m$ of the stabilizer orders,
bounded since $IX\to X$ is finite. On a connected component
$W\subset IIX$ the universal commuting pair $(g,h)$ gives
sections of the classical automorphism group
\[
                         G_W=t_0(IX\times_X W).
\]
The structure map $G_W\to W$ is finite and unramified by
ordinary base change from $IX\to X$. Its relative diagonal
is closed by separatedness and open by unramifiedness.
Pulling it back along $(g^a h^b,1)$ shows that each relation
$g^a h^b=1$ holds everywhere on $W$ or nowhere. Thus the
kernel of $(\bZ/m)^2\to\langle g,h\rangle$ is constant.

The resulting finite abelian quotient $G$ acts on
$\pi_2^*T_X|_W$. Write $x_j$, $1\leq j\leq d$, for the Chern
roots of its character summands, with eigenvalues
$\exp(2\pi\sqrt{-1}\,u_j),\exp(2\pi\sqrt{-1}\,v_j)$ for $g,h$,
respectively. The expressions in the roots are symmetric
within each summand. The summands with $u_j=0$ give
$T_{X_\lambda}|_W$. Those with $u_j=v_j=0$ give $F=T_W$.
Let $I$ index the latter, $M$ its complement and $f=\dim W$.

The contribution to $E(t)$ is
\begin{equation}\label{eq:RRsector}
 \int_W\left(\prod_{i\in I}x_i\right)\prod_{j=1}^d R_j(t),
 \quad
 R_j(t)=
 \begin{cases}
 e^{(u_j-1/2)t},&u_j\ne0,\\[3pt]
 \displaystyle e^{-t/2}
    \frac{1-e^t\zeta_j e^{-x_j}}{1-\zeta_j e^{-x_j}},&u_j=0,
 \end{cases}
\end{equation}
where $\zeta_j=\exp(-2\pi\sqrt{-1}\,v_j)$.
In fact the age supplies $\exp(t\sum_j u_j)$.
The alternating sum of exterior powers of the cotangent
bundle gives the numerator for $u_j=0$, with the inverse
eigenvalue. The denominator for $v_j\ne0$ is the moving
factor in Riemann--Roch. For $i\in I$ it is part of the
Todd factor $x_i/(1-e^{-x_i})$. Thus the apparent poles
at $x_i=0$ are cancelled by the factors outside the product
of the $R_j$'s. In particular $R_j(0)=1$, so that
\begin{equation}\label{eq:woodzero}
                 E(0)=\int_{IIX}c_{\rm top}(T_{IIX}).
\end{equation}

\step{Two derivatives}
We have $R_j''(0)=(u_j-1/2)^2$ for all $j$. For $u_j=0$
the first derivative is
\[
          -\frac12-\frac{\zeta_j e^{-x_j}}
                             {1-\zeta_j e^{-x_j}} .
\]
Consequently, writing $A_j=A(u_j,v_j)$ and $D_j=D(u_j,v_j)$,
we get
\[
 R_j'(0)=
 \begin{cases}
  -1/x_j-x_j/12+O(x_j^3),&j\in I,\\
  A_j-D_jx_j/4+O(x_j^2),&j\in M .
 \end{cases}
\]
For example when $u_j=0$ and $v_j\ne0$ the coefficient
of $x_j$ is $\zeta_j/(1-\zeta_j)^2=-D_j/4$.

Only terms of codimension $f$ in the differentiated
integrand of \eqref{eq:RRsector} are needed. They are
\begin{equation}\label{eq:woodbefore}
\begin{split}
 &\bigg(\frac{f}{12}+\sum_{j\in M}(u_j-1/2)^2
          +2\!\!\sum_{\substack{i<j\\i,j\in M}}\!\!A_iA_j\bigg)c_f(F)\\
 &\quad{}+\left(\frac16c_1(F)+\frac12\sum_{j\in M}D_jx_j\right)
                      c_{f-1}(F).
\end{split}
\end{equation}
To check the first two terms involving only $F$, the
second derivatives give $f c_f(F)/4$. The products of
first derivatives with distinct indices in $I$ give
\[
 \frac16\sum_{\substack{i,j\in I\\i\ne j}}
     \frac{x_j}{x_i}\,c_f(F)
   =\frac16\big(c_1(F)c_{f-1}(F)-f c_f(F)\big).
\]
For $i\in I$, $j\in M$ only the product of $-1/x_i$ and
$-D_jx_j/4$ contributes. It occurs twice. This explains
the remaining coefficient in the second line. These
calculations include $f=0$ with $c_{-1}=0$.

\step{Changing generators}
A matrix in $\op{GL}_2(\bZ/m)$ acts on $IIX$ over $X$ by
the two words in $g,h$ specified by its rows. We average
on all of $IIX$ since this action can permute components.
On pulling the integrand back to $W$ the character summands
are unchanged and their characters are evaluated on the new
pair. By Lemma~\ref{lem:averages} this gives the uniform
average over ordered generating pairs of $G$. Every index
in $M$ has a nontrivial character.

Apply \eqref{eq:averages} to \eqref{eq:woodbefore}. The
coefficient of $c_f(F)$ becomes $(f+|M|)/12=d/12$.
The other coefficient becomes
\[
         \frac16\bigg(c_1(F)+\sum_{j\in M}x_j\bigg)
                          =\frac16\pi_2^*c .
\]
Summing the integrals over $W$ proves \eqref{eq:wood}.
\end{proof}

Substitute \eqref{eq:woodzero} and \eqref{eq:wood} into
$\mathfrak c_X=E(0)/16-E''(0)/4$. The coefficients of
$c_{\rm top}$ and $\pi_2^*c\,c_{\rm top-1}$ are $s/24$
and $-1/24$, respectively. By Remark~\ref{rem:chern} this
proves \eqref{eq:scalar} independently of Theorem~\ref{thm:res}.

\begin{cor}\label{cor:low}
The equations $L_{-1}Z_X=L_0 Z_X=0$ follow from the usual
axioms of orbifold Gromov--Witten theory, the degree zero
calculation of \cite{Tgen} and Proposition~\ref{prop:wood}.
\end{cor}
\begin{proof}
For stable coefficients use the string equation and the
combination of the divisor and dilaton equations computed in
Section~\ref{ex:low}. For unstable coefficients use
the genus zero pairing of Section~\ref{sec:unstable} and
the genus one calculation above.
\end{proof}

\Needspace{10\baselineskip}
\begin{ex}\label{ex:Sthree}
For a finite group $G$ acting linearly on a vector space
of dimension $d+1$, consider $X=[\bP^d/G]$. To calculate the
left hand side of \eqref{eq:wood}, choose one $g$ in each
conjugacy class. An eigenspace of dimension $r$ and fractional
weight $v$ gives a fixed $\bP^{r-1}$. The centralizer of $g$
acts trivially on its cohomology, since it preserves the
hyperplane class. The first Hodge indices $0,\ldots,r-1$
are shifted by the age $\sum_j\{v_j-v\}$, where the $v_j$
are the weights with multiplicity and braces denote fractional
part. For the right hand side sum over all commuting pairs
and divide by $|G|$. A simultaneous eigenspace of dimension
$r$ contributes $r$ to the Euler integral and
$(d+1)\binom r2$ to the mixed integral before this division.
Indeed on its projectivization the two total Chern classes
of the ambient and fixed tangents are $(1+H)^{d+1}$ and
$(1+H)^r$, where $H$ is the hyperplane class.

For $S_3$ permuting the coordinates of $\bP^2$, the identity
sector gives eigenvalues $-1,0,1$ of $\mu$. A transposition
fixes a line and a point of ages $1/2$ and $1$, giving
$-1/2,1/2$ and $0$. A three-cycle fixes three points of
age one. Thus $\str_H(\mu^2)=2+1/2$.

The trivial pair fixes $\bP^2$. There are
$3\cdot3=9$ pairs generating a subgroup of order two, each
fixing a line and a point. The remaining $3^2-1=8$ pairs
generate the subgroup of order three, each fixing three
points. We find
\[
 \int_{IIX}c_{\rm top}=\frac{(1+9+8)\cdot 3}{6}=9,\qquad
 \int_{IIX}\pi_2^*c\,c_{\rm top-1}=\frac{9+9\cdot3}{6}=6.
\]
Thus the right hand side of \eqref{eq:wood} is
$(2\cdot9+2\cdot6)/12=5/2$, as desired. We also get
$\mathfrak c_X=-1/16$.
\end{ex}

\begin{ex}[Weighted projective lines]\label{ex:weighted}
Let $X=\bP(a,b)$, $m=\gcd(a,b)$, $a=mA$, $b=mB$.
The generic stabilizer is $\mu_m$. The $m$ components of $IX$
isomorphic to $X$ contribute $m/2$ to $\str_H(\mu^2)$.
At the first coordinate point the remaining ages are
$j/A$, $1\leq j<A$, each $m$ times, since $\gcd(A,B)=1$.
At the other point replace $A$ by $B$. Using
$\sum_{j=1}^{A-1}(j/A-1/2)^2=(A-1)(A-2)/(12A)$ gives
\[
             \str_H(\mu^2)=\frac m{12}
                      \left(A+B+\frac2A+\frac2B\right).
\]
Write $x,y$ for the coordinates of weights $a,b$. The Euler
sequence gives $c=(a+b)c_1(\cO_X(1))$. The divisor $x=0$ is
$B\mu_b$ and has class $a c_1(\cO_X(1))$. Hence
$\int_X c=1/a+1/b$. The $m^2$ full components of $IIX$
contribute $m^2(1/a+1/b)$ to each integral in \eqref{eq:wood}.
The remaining components are $a^2-m^2$ copies of $B\mu_a$
and $b^2-m^2$ copies of $B\mu_b$. They contribute only to
the Euler integral, bringing it to $a+b$. This verifies
\eqref{eq:wood} for arbitrary $m$.

In particular $\bP(1,D)$ is the root curve $\mathcal C$
of Section~\ref{ex:root}. We recover
\[
 U=\frac{D+1}{24},\qquad V=-\frac{1+1/D}{24},\qquad
 U+V=\frac14\sum_{b=1}^{D-1}\frac bD
                      \left(1-\frac bD\right)=\frac{D-D^{-1}}{24}.
\]
\end{ex}

\Needspace{9\baselineskip}
\begin{ex}[Symmetric products of a curve]\label{ex:sym}
Let $C$ be a smooth projective curve of genus $h$, and let
$X_n=[C^n/S_n]$ with state space $H(X_n)$. We check
\eqref{eq:wood} for all $n$ at once, keeping track of the
signs from $H^1(C)$. Put $\chi=2-2h$ and
\[
 E_n(t)=\str_{H(X_n)}\exp(t\mu),\qquad
 \mathcal E(q,t)=\sum_{n\geq0} E_n(t)q^n,\qquad E_0(t)=1 .
\]
A cycle of length $r$ fixes a copy of $C$ and has age
$\sum_{j=1}^{r-1}j/r=(r-1)/2$. Its share of the dimension
shift is $-r/2$, so the grading on this copy is $p-1/2$.
The signed trace on it is $A(t)=\chi\cosh(t/2)$.

Rotations of a cycle act trivially on the fixed locus.
To take invariants under the centralizer it remains to
symmetrize the factors for cycles of equal length. A cycle
of length $l$ permuting these factors contributes $A(lt)$.
Indeed, only a repeated basis vector contributes to the trace.
For an odd vector the permutation sign $(-1)^{l-1}$ times
the supertrace sign $(-1)^l$ is $-1$. The cycle index formula
therefore gives
\[
 \mathcal E(q,t)=\exp\left(\sum_{r,l\geq1}
                           \frac{A(lt)}{l}q^{rl}\right).
\]
Here $m$ cycles of length $l$ in the permutation of the
$r$-cycles have denominator $l^m m!$. Since $A'(0)=0$
and $A''(0)=\chi/4$, interchanging $r$ and $l$ in the
sum gives
\[
 \partial_t^2\mathcal E(q,0)=\tfrac14 q\partial_q\mathcal E(q,0),
 \qquad E_n''(0)=\tfrac n4 E_n(0).
\]

For a commuting pair with simultaneous orbits of sizes
$s_1,\ldots,s_f$, the fixed locus is $C^f$. The Euler
integral on it is $\chi^f$. The pullback of $c$ is
$\sum_i s_i\op{pr}_i^*c_1(T_C)$. Multiplying by
$c_{f-1}(T_{C^f})$ and integrating gives $n\chi^f$.
The sum of $\chi^f$ over commuting pairs divided by $n!$
is $E_n(0)$, by the same centralizer trace at $t=0$.
Thus the right side of \eqref{eq:wood} is
$(n+2n)E_n(0)/12=E_n''(0)$.

For instance, for $n=3$ and $h=2$, the three counts in
Example~\ref{ex:Sthree} give
$E_3(0)=((-2)^3+9(-2)^2+8(-2))/6=2$.
The mixed integral is $6$ and the second moment is $3/2$.
\end{ex}

\appendix
\section{Duality and choices of presentation}\label{app:dual}

We calculate the right adjoint for the zero section by
change of rings, since the section may have infinite Tor
dimension. For the finite maps imposing nodes we identify the
unit on the derived self-intersection. This description is
also used in Appendix~\ref{app:comparison}. We order the
conormal factors as in the Koszul complex.

\subsection{The linear calculation}\label{app:linear}

Let $A$ denote the structure sheaf of the base, $P=D^\vee$
and $B=\Sym_A P$. View $A$ as a $B$-module by the augmentation.
The identification used in Section~\ref{sec:epsilon} is
\begin{equation}\label{eq:lin}
                      \RHom_B(A,B)\simeq(\dgdet P)^\vee .
\end{equation}
It is an identification over $A$, natural under equivalences
of $P$ and compatible with derived base change.

\step{Change of rings}
Choose a presentation $P=[W\xrightarrow{d}U]$ in degrees
$-1,0$. Put $B_0=\Sym_A U$, $T_U=\dgdet U$ and
$T_W=\dgdet W$, so that $\dgdet P=T_U\tn T_W^\vee$.
The algebra $B$ over $B_0$ has underlying module
$B_0\tn\wedge^\bullet W$, with $W$ in degree $-1$ and
differential induced by $d$. The polynomial Koszul
resolution and the exterior pairing give, respectively,
\[
 \RHom_{B_0}(A,B_0\tn T_U)\simeq A,\qquad
 B\tn T_W^\vee\simeq\RHom_{B_0}(B,B_0).
\]
In the first isomorphism the top projection represents $1$.
For the second, multiply and project to the top power $T_W$
over $B_0$. Projection is a chain map since the differential
lowers exterior degree, and complementary powers pair perfectly.
Interchange $T_U$ and $T_W^\vee$ with the graded sign and
apply coinduction. We obtain
\[
 \RHom_B(A,B\tn T_U\tn T_W^\vee)
    \simeq\RHom_{B_0}(A,B_0\tn T_U)\simeq A .
\]
Removing the invertible coefficient gives \eqref{eq:lin}.
Both calculations over $B_0$ use finite free complexes
locally, so the identification commutes with arbitrary
base change even when $A$ is not perfect over $B$.

\step{The augmentation adjoint}
The preimage of $1$ gives the map $A\to B\tn\dgdet P$.
We compute it for $U=0$, keeping the dual line on the right.

Work first over a field $K$. Put
\[
 H=\bigwedge\nolimits_K(\eta_1,\ldots,\eta_b),\quad
 |\eta_i|=-1,\quad \tau=\eta_1\cdots\eta_b,\quad T=K\tau .
\]
Write $\tau^\vee$ for the dual basis of $T^\vee$ and
$\tau^*$ for the functional on $H$ extracting the coefficient
of $\tau$. Give $\op{Hom}_K(H,K)$ the left action
\[
        (h\cdot\varphi)(x)=(-1)^{|h||\varphi|}\varphi(hx).
\]
The exterior pairing identifies $H\tn T^\vee$ with this
module by sending $1\tn\tau^\vee$ to $\tau^*$ and extending
$H$-linearly. Under coinduction the identity of $K$ corresponds
to the augmentation. Now $\tau\cdot\tau^*$ vanishes on
$H^{<0}$ and takes the value $(-1)^{b^2}=(-1)^b$ at $1$.
Thus the adjoint is
\[
          K\longrightarrow H\tn T^\vee,\qquad
          1\longmapsto(-1)^b\tau\tn\tau^\vee .
\]
With the dual written first this is $\tau^\vee\tn\tau$.
The formula is independent of the basis and extends by
scalars. For two blocks of lengths $b_1,b_2$, moving the
first dual past the second top generator gives $(-1)^{b_1b_2}$.
Reversing the dual factors to form $(T_1\tn T_2)^\vee$
gives the same sign. The two adjoints therefore give the
formula in rank $b_1+b_2$.

For general $d$ the map $W\to U$ lifts the degree $-1$
generators of $B$ to the polynomial Koszul resolution.
Multiplication there and top projection give the pairing
with the left action above.

\step{Independence of the presentation}
For descent we work over the stack of perfect complexes of
amplitude $[-1,0]$. A presentation of $P$ is a map $U\to P$
with $U$ and its fiber $W$ vector bundles. These presentations
form a smooth cover. Indeed for fixed $U$ the maps form the
linear stack of $U^\vee\tn P$, locally the quotient of a vector
bundle by translation by another. The condition on the fiber
is open, given by surjectivity on $H^0$ at each point. Local
two-term presentations give surjectivity of the cover.

For fixed ranks the presentation stack is the smooth classical
stack of matrices $W\to U$ modulo change of bases, with $P$
the cofiber. Thus its iterated overlaps are smooth over $\bC$.
The two sides of \eqref{eq:lin} are already graded lines there
by the calculation and base change above. On a smooth classical
atlas their isomorphisms form a discrete space and equality is
detected on geometric points. This suffices for coherent descent
of the isomorphisms of lines.

Over a field a two-term complex splits into its cohomology
and identity pairs. On the cohomology the two identifications
are invariant under change of basis. For a rank one identity
pair write $B=B_0[\eta]$ with $\dd\eta=x$, where $x$ is
the polynomial generator. This is already the resolution of
$A$ over $B_0$. Let $u,w$ generate $T_U,T_W$ in the matching
bases. Under the coefficient comparison above
$1\tn u\tn w^\vee$ gives $-\eta^*\tn u$, since $u$ and
$w^\vee$ are odd. Evaluating on $\eta$ moves $u$ past
$\eta$ and gives a second minus sign. Thus $\eta$ maps to
$u$, exactly the polynomial top projection.

Tensoring in the graded order gives the canonical
trivialization for any number of identity pairs. This proves
independence of the presentation and, by the same calculation
for a direct sum, multiplicativity. We can now pull back the
identification to the derived base and form the counits.

\step{An additional quotient}
For the factorization in Lemma~\ref{lem:fiber}, let $U'$ be
a bundle and $F=\fib(D\to U')$. Write
\[
 B'=\Sym(F^\vee)=B\tn_{\Sym((U')^\vee)} A,\qquad
 H_0'=B'\tn_B A=\cA(U').
\]
Here the maps to $A$ are the augmentations. The map $B\to B'$
adjoins the finite Koszul algebra of the extra equations, so
$B'$ is perfect over $B$. In particular base change of the
adjunction for the zero section of $\bV(D)$ along this map
uses
\[
 \RHom_{B'}(H_0',B')\simeq \RHom_B(A,B)\tn_B B'.
\]
This is adjunction and the projection formula for $B'$.
To transport the adjoint for $H_0'\to A$, write
$H_0'=A\tn_{\Sym((U')^\vee)} A$ with the copy of $A$
used in $B'$ first. Put $b=\rk U'$ and $T=\dgdet((U')^\vee)$.
In a frame the symmetric algebra has variables $x_1,\ldots,x_b$.
Resolve the first and second copies of $A$ respectively by
\[
               \dd\eta_j=x_j,\qquad\dd\varepsilon_j=x_j .
\]
Keep the external generator $\tau^\vee\in T^\vee$ fixed.
In the tensor product of these resolutions consider the cycle
\[
          \prod_{j=1}^b(\varepsilon_j-\eta_j)\tn\tau^\vee ,
\]
with factors in increasing order. Applying the two
augmentations gives
\[
 \begin{array}{c|l}
 \varepsilon=0 & (-1)^b\eta_1\cdots\eta_b\tn\tau^\vee\\
 \eta=0        & \phantom{(-1)^b}\varepsilon_1\cdots\varepsilon_b
                                                    \tn\tau^\vee .
 \end{array}
\]
The first row is the value at $1$ of
$H_0'\to A\to H_0'\tn T^\vee$ by the preceding calculation.
The second row gives its image on the resolution for $D$.
Indeed the map $\Sym((U')^\vee)\to B$ induces a map of
Koszul resolutions sending the $\varepsilon_j$ to the
shifted equations in $P[1]$. Thus on $\cA(D)$ we multiply
by their ordered exterior product with positive sign.
This proves the sign in Lemma~\ref{lem:fiber} without
any independence assumption on the equations.

For compatibility with \eqref{eq:lin}, in a presentation the
new complex appends $(U')^\vee$ to $W$. The two exterior
pairings in succession are the exterior pairing of this
direct sum. This also gives descent of the comparison. The
additional datum of a map $D\to U'$ is another smooth linear
stack over the presentation space, and the same argument on
overlaps applies to the two isomorphisms of graded lines.

\subsection{Finite unramified maps}\label{app:finite}

Let $i\colon Y\to P$ be finite, representable and quasi-smooth,
with unramified truncation. These hypotheses are preserved by
derived base change. The relative cotangent complex has the
form $\bL_{Y/P}=V^\vee[1]$ for a bundle $V$ of locally constant
rank $b$. Indeed it has amplitude $[-1,0]$ and degree zero
cohomology on geometric fibers vanishes by unramifiedness.
We work one rank at a time. In this situation we need
\begin{equation}\label{eq:finite}
                  i^!\cO_P\simeq\det V[-b].
\end{equation}
We include a description of the unit and the compatibilities
of \eqref{eq:finite}. For the determinant in duality for regular
derived immersions see also \cite[Appendix B, Lemma B.0.2]{HL}.

\step{The diagonal summand}
Locally write $R=\cO_P$ and $A=i_*\cO_Y$. To see that $A$
is perfect over $R$, pass first to the strictly henselian
local ring on the truncation. The finite algebra splits into
local factors whose special fibers are the residue field by
unramifiedness. Each factor is generated as a module by $1$
by Nakayama's lemma. These open and closed branches descend
to an \'etale neighborhood, where each branch is a closed
immersion on truncations. The corresponding quasi-smooth
derived immersions are locally given by finite Koszul complexes
\cite[\S2]{KR}.

The classical diagonal is open and closed by unramifiedness
and separatedness. Its idempotent lifts uniquely and picks out
a summand $B$ of $A\tn_R A$, the whole algebra for an immersion.
Use the first $A$ as base and multiplication as augmentation.

\step{The top term}
Use the derived filtration by powers of the augmentation ideal
on $B$. It satisfies
\begin{equation}\label{eq:filt}
 \begin{gathered}
       F^0B=B,\qquad
       \gr^m B=\Sym_A^m(\bL_{A/R})
                    =\wedge^m V^\vee[m],\\
       F^{b+1}B=0,\qquad F^bB=\det(V^\vee)[b]=:T_i .
 \end{gathered}
\end{equation}
For functoriality consider decreasing multiplicative filtrations
on augmented $A$-algebras $C$ with $F^0C=C$ and
$\gr^0C=A$, where $\gr^j C=\Cone(F^{j+1}C\to F^jC)$.
On a free algebra $\Sym_A P$ use the sums of powers of
weight at least $j$ in step $j$. This is freely generated
by $P$ in filtration one. A filtered map to $C$ amounts to a
map $P\to F^1C=\fib(C\to A)$, exactly the datum of an
augmented map $\Sym_A P\to C$.

Resolve a general augmented algebra simplicially by free
ones and take geometric realization, the homotopy colimit of
the resulting filtered diagram. The mapping property in each
simplicial degree gives a canonical filtered lift of every
augmented map to a filtered $C$ as above. In particular the
filtration is functorial and independent of the resolution.
Realization is computed on modules in each step, since tensor
powers commute with these colimits. The construction commutes
with derived base change and applies to sheaves.

The first graded object is the module of derived indecomposables,
$A\tn_B\bL_{B/A}$. Indeed on free algebras it is the module
of generators, and in general it corepresents derivations
with values in modules acted on through the augmentation,
by the free resolution. In our case it equals $\bL_{A/R}$
by base change and the diagonal augmentation. Higher graded
objects are its symmetric powers by the free calculation,
since symmetric powers also commute with geometric realization.

For the vanishing above $b$, in a local derived zero presentation
write $A$ with Koszul generators $\eta_i$ and equations $s_i$.
In $A\tn_R A$ subtract the first set of generators from the
second. The resulting differences are closed and give a free
augmented algebra over the first $A$ on $b$ generators in
degree $-1$. Its filtration terminates at exterior degree
$b$. This also proves the assertion for $B$ after separating
branches. In particular we obtain the canonical morphism
\begin{equation}\label{eq:top}
               T_i=F^bB\longrightarrow B
                                 \longrightarrow A\tn_R A
\end{equation}
of $A\tn_R A$-modules, where the action on $T_i$ is by
multiplication. Indeed the last
step is already $\gr^bB$, whose $B$-module structure factors
canonically through $\gr^0B=A$ by the filtered multiplication.
On the complementary open and closed summands we take the
zero map.

\step{The duality isomorphism and the unit}
The right adjoint of restriction of scalars along $R\to A$
is $\RHom_R(A,-)$. Put $A^\vee=\RHom_R(A,R)$.
We will keep the coefficient complex to the left of the dualizing
line. Thus for a perfect $G$ on the base we write
$i^!G=i^*G\tn_A A^\vee$. This specifies the graded interchanges
in the formulas below.

To identify $A^\vee$ with $T_i^\vee$, write $B'=A_1\tn_R A_2$
for the tensor product of two copies of $A$. For any
$A_1$-module $L$ we have
\begin{equation}\label{eq:adjunit}
 \RHom_{A_1}(A^\vee,L)
      \simeq\RHom_{B'}(A,B'\tn_{A_1}L),
\end{equation}
where $B'$ acts on the source $A$ on the right by multiplication.
Indeed $A_2$ is perfect over $R$, so the target module on the
right is $\RHom_{A_1}(A_1\tn_R A_2^\vee,L)$.
Tensor--Hom adjunction gives \eqref{eq:adjunit} since
$A\tn_{B'}(A_1\tn_R A_2^\vee)=A^\vee$.
For $L=A^\vee$ the identity on the left corresponds by
coevaluation to the unit $\cO_Y\to i^!i_*\cO_Y$ on the right.

Take $L=T_i^\vee$ and use on the right the morphism
\begin{equation}\label{eq:unittop}
       A\xrightarrow{\;\sim\;}T_i\tn_{A_1}T_i^\vee
                    \longrightarrow B'\tn_{A_1}T_i^\vee
\end{equation}
given by $1\mapsto\tau\tn\tau^\vee$ for a local generator
$\tau$ of $T_i$, followed by \eqref{eq:top}.

In a local Koszul presentation $\dd\eta_j=s_j$ write
$t=\eta_1\cdots\eta_b\in A$. This monomial need not be
closed. Choose the corresponding determinant generator
$\tau$ of $T_i$. Its image under \eqref{eq:top} is
\[
       \prod_{j=1}^b(1\tn\eta_j-\eta_j\tn1)\ \in B' .
\]
Each difference is closed since the two copies of $s_j$
agree. Thus \eqref{eq:unittop} and its adjoint are chain
maps. Let $t^*$ extract the coefficient of $t$. Only the
term $1\tn t$ pairs with $t^*$ in the second copy of $A$.
It has sign $+1$, and moving $t^*$ past $t\tn\tau^\vee$
gives no sign since the latter has degree zero. Hence the
adjoint in \eqref{eq:adjunit} sends $t^*$ to $\tau^\vee$.

To see that $t^*$ freely generates the graded $A$-module
$A^\vee$, take complementary subsets $S,J$ of
$\{1,\ldots,b\}$. Write the monomials in increasing order.
By the left action of Appendix~\ref{app:linear},
\[
 (\eta_S\cdot t^*)(\eta_J)
     =(-1)^{b\,\#S}\op{sgn}(S,J),
\]
where $\op{sgn}(S,J)$ is the sign of the concatenated
permutation. All other basis monomials pair to zero with
$\eta_S\cdot t^*$. Hence the adjoint is an isomorphism,
proving \eqref{eq:finite} and identifying the unit with
\eqref{eq:unittop}.

For a generator $g$ of a coefficient line in degree $-N$,
the projection formula and evaluation at $1$ give the counit
\[
  t\tn g\tn\tau^\vee
       \longmapsto (-1)^{bN}g\tn(t\cdot t^*)
       \longmapsto (-1)^{bN+b^2}g .
\]
The signs come from moving $g$ past $t$ and from the
left action, respectively. They cancel for $N=b$.

The filtration and dualization over $R$ commute with
derived base change, the latter since $A$ is perfect over $R$.

\step{Composition}
Let $j\colon P\to W$ be a second such map. Denote the three
diagonal algebras over $Y$ by $G=i^*B_j$, $H=B_{ji}$ and
$J=B_i$. There are maps of augmented algebras
\[
                G\longrightarrow H,\qquad H\tn_G A\simeq J .
\]
The second formula follows by associativity on the summands
meeting the diagonal. It holds in filtered objects, with
$A$ in filtration degree zero. Indeed the comparison is
already an equivalence on $F^0$. On associated gradeds
it is base change of free symmetric algebras on the
conormal triangle
\[
 i^*\bL_{P/W}\longrightarrow\bL_{Y/W}\longrightarrow\bL_{Y/P}.
\]
This is an equivalence since a pushout of these free algebras
is free on the cofiber. The associated graded of a filtered
tensor product is the tensor product of the associated
gradeds, as is seen by using the bar construction. Induction
using $F^{m+1}\to F^m\to\gr^m$ now proves the filtered
assertion.

Put $c'=\rk V_j$. Give $i^*T_j$ its induced filtration,
concentrated in grade $c'$. Thus its steps through $c'$
are $i^*T_j$ and the later ones vanish. Extend
$i^*T_j\to G$ to $H$ by tensoring over $G$. By the
filtered identification $H\tn_G A=J$ this gives the
second map in
\[
         T_i\tn i^*T_j\longrightarrow J\tn i^*T_j
                            \longrightarrow H ,
\]
where the first is induced by the top inclusion for $i$.
The composite factors through $F^{b+c'}H=T_{ji}$.

We compare this map with the top inclusion for $ji$ in
filtered $H$-modules. Both its source and $T_{ji}$ are
concentrated in grade $n=b+c'$. Their mapping space is
therefore the one in grade $n$ over $\gr^0H=A$. Indeed,
for each term $M$ of the bar resolution of the source we
have $F^nM=M$. Since $F^{n+1}T_{ji}=0$, a filtered
$A$-linear map out of $M$ factors through
$\Cone(F^{n+1}M\to F^nM)=\gr^nM$. Any bar tensor with a
factor in $F^1H$ has filtration at least $n+1$. Thus the
quotients give the bar resolution over $\gr^0H$. Taking
the limit of the mapping spaces proves the assertion.

On grade $b+c'$ the map is the exterior determinant of
the conormal sequence. Interchanging the two blocks gives
$(-1)^{bc'}$, the graded interchange in
$T_i\tn i^*T_j\simeq T_{ji}$. Thus the successive inclusion
is the top inclusion for $ji$. Applying \eqref{eq:adjunit}
twice gives \eqref{eq:finite} for the composite under
$(ji)^!=i^!j^!$.

For a coefficient line in degree $-N$ on $W$ the degree
after applying $j^!$ is $-N+c'$. The interchange and the
two evaluations give the same sign as a single counit,
since
\[
 bc'+b(N-c'+1)+c'(N+1)\equiv(b+c')(N+1)\pmod 2 .
\]
In particular we may apply the two Cartier counits
successively in Lemma~\ref{lem:loc}. For a finite \'etale
map $b=0$ and \eqref{eq:top} is the diagonal idempotent.
The trace is the ordinary sum over the fiber.

\subsection{The absolute trace}\label{app:absolute}

Choose a presentation $i\colon Y\to P$ as in
Section~\ref{sec:traces}. By \cite[Theorem 2.22]{Nir}
the dualizing complex of $P$ is $K_P$. On each connected
component we normalize $\Tr_P$ to be integration of top
Hodge classes with the stack degrees of
Appendix~\ref{app:hodge}. The conormal triangle and
\eqref{eq:finite} identify $K_Y=i^!K_P$. Define $\Tr_Y$ by
the counit followed by $\Tr_P$.

For another presentation $j\colon Y\to Q$, factor
$(i,j)\colon Y\to P\times Q$ as the graph of $j$ followed
by $i\times\id_Q$. Both maps are finite representable
quasi-smooth and unramified on truncations. Indeed the
graph is a derived base change of the diagonal of $Q$.
It need not be a closed immersion.

By transitivity, the projection formula and the product
rule for smooth traces, it suffices to show that the graph
counit followed by integration along $Q$ is the identity.
The finite counit commutes with base change, and integration
uses $R\Gamma(Q,K_Q)\to\bC$. Hence this composite is pulled
back along $j$ from the one for the diagonal of $Q$. After
cancelling the coefficient we have an endomorphism of
$\cO_Q$. Since $Q$ is smooth we can test it at geometric points.

At $q\colon\Spec\bC\to Q$ the conormal map identifies
$V^\vee$ with $q^*\Omega_Q$. The counit therefore gives
$\gamma_q$ of Appendix~\ref{app:conormal}. This is the
cycle class of $q_*[\Spec\bC]$ by Lemma~\ref{lem:ch} and
the leading term in Appendix~\ref{app:rr}. For this single
presentation the calculation uses the finite counit and
smooth integration, independently of the comparison here.
The multiplicity $|\op{Aut}(q)|$ on the residual gerbe
cancels its degree $1/|\op{Aut}(q)|$. Thus the endomorphism
is one. Interchanging $i,j$ proves independence.

For a finite representable quasi-smooth $p\colon Y'\to Y$
unramified on truncations, composition now gives $\Tr_{Y'}$
by the counit for $p$ followed by $\Tr_Y$. This applies to
the ordering cover. For a gerbe we use the following lemma.

\begin{lem}\label{lem:gerbetrace}
Let $Y$ be as in Section~\ref{sec:traces}, with a map to a
rigidified sector $Y_\delta$. Put
$p\colon Y'=Y\times_{Y_\delta}X_\delta\to Y$.
Then $K_{Y'}=p^*K_Y$ and
\[
            \Tr_{Y'}(p^*\theta)=\frac{1}{o_\delta}\Tr_Y(\theta),
                 \qquad \theta\in H^0(Y,K_Y).
\]
\end{lem}
\begin{proof}
The gerbe has band $\mu_{o_\delta}$, hence zero relative
cotangent complex. Taking a graph as above, choose $P$ with
an extension of $Y\to Y_\delta$. Then
$P'=P\times_{Y_\delta}X_\delta$ is smooth proper and
$Y'\to P'$ is the base change of $Y\to P$. The finite
counit pulls back by Appendix~\ref{app:finite}. Integration
on $P'$ multiplies the trace of a pulled back top Hodge
class by $1/o_\delta$ by Section~\ref{sec:sectors}.
By Lemma~\ref{lem:eps}, $p^*\epsilon_D=\epsilon_{p^*D}$,
so the formula applies also to the values on pulled back forms.
\end{proof}

\section{Comparison with virtual integration}\label{app:comparison}

For classes from a smooth ambient stack we express the
determinant trace in terms of a Hodge Chern character.
Riemann--Roch then gives the virtual class.

\begin{prop}\label{prop:comparison}
Let $Y$ be a proper quasi-smooth derived Deligne--Mumford stack
over $\bC$ of virtual dimension $n\geq0$. Suppose there is a
finite representable morphism $i\colon Y\to P$, unramified on
truncations, to a smooth proper Deligne--Mumford quotient stack
of pure dimension $n+b$ with projective coarse space and
the resolution property. Then for
$\theta\in H^n(P,\Omega^n_P)$ we have
\begin{equation}\label{eq:comp}
          \Tr_Y\epsilon_{\bT_Y}(i^*\theta)
                         =\int_{[Y]^\vir}i^*\theta .
\end{equation}
Here $i^*$ uses $i^*\Omega_P\to\bL_Y$ on the left and the
ordinary pullback to the truncation on the right. We may
take products of Hodge classes of total type $(n,n)$.
If the components of $P$ have different dimensions, apply
the formula on each component and add.
\end{prop}

\subsection{Hodge cohomology and integration}\label{app:hodge}

For a smooth proper Deligne--Mumford stack $P$ with projective
coarse space use the rational cycle map of \cite[\S2.2]{AGV}
extended to $\bC$. It commutes with proper pushforward and
takes cycle classes after pushforward to the coarse space.
A component with generic stabilizer of order $h$ thus gives
$1/h$ times the fundamental class of its coarse space.

For the identification
\[
 H^j(P,\bC)=\bigoplus_{p+q=j} H^q(P,\Omega_P^p)
\]
take an affine \'etale atlas. Finiteness of the diagonal
makes its iterated fiber products smooth affine schemes.
The algebraic de Rham theorem \cite{Gro} applies compatibly
with the simplicial maps. The first quadrant descent spectral
sequences then give the comparison on $P$. On the topological
side \cite[\S2.2]{AGV} this gives the cohomology of the coarse
space since higher group cohomology of finite groups over
$\bC$ vanishes.

For purity assume $P$ connected of dimension $m$. By
Appendix~\ref{app:bundles}, $P$ is a quotient stack.
Thus \cite[Theorem 2.1]{KV} gives a finite flat surjection
$g\colon W\to P$ of degree $d_g$ with $W$ smooth and
quasi-projective. Since $P$ is proper, $W$ is projective.
By Serre duality \cite[Theorem 2.22]{Nir} the space
$H^m(P,\Omega_P^m)$ is one dimensional. An ample class from
the coarse space has nonzero $m$th power on $W$ since $W$
is finite over that space. Thus pullback is injective in
top type. Serre duality for $\Omega_P^p$ gives injectivity
in every bidegree.
Thus the Hodge to de Rham spectral sequence degenerates at
$E_1$, since a first nonzero differential would be detected
on $W$.

For the de Rham filtration put $f_j^a=\dim F^aH^j(P,\bC)$
and $b_j=\dim H^j(P,\bC)$. Since pullback is injective,
$F^a$ and $\overline{F^{j+1-a}}$ intersect trivially as on
$W$, giving
$f_j^a+f_j^{j+1-a}\leq b_j$. On the other hand Serre duality
and degeneration give
\[
 f_{2m-j}^{m+1-a}=b_j-f_j^a,\qquad b_{2m-j}=b_j .
\]
Applying the inequality in degree $2m-j$ gives the reverse
inequality in degree $j$. Thus the two filtrations are
opposed. The resulting Hodge decomposition is compatible
with pullback and products by construction.

\Needspace{10\baselineskip}
\step{The comparison on representatives}
The order of the two degrees in the total complex matters
for classes of mixed type. With the notation of
Section~\ref{sec:conventions}, the \v Cech--de Rham complex
has differential $\delta+(-1)^q\dd_{\rm dR}$ and product
$(-1)^{p q'}u\smile v$. We send an ordinary Hodge
representative to the associated graded of this complex by
\[
 H^q(P,\Omega_P^p)\longrightarrow\gr_F^p H^{p+q}_{\rm dR}(P),
 \qquad
 u\longmapsto (2\pi\sqrt{-1})^{-p}(-1)^{pq+p}u .
\]
We then use de Rham comparison and the splitting just proved.
This map takes $u\cdot v$ to the product of the images, since
\[
 (p+p')(q+q')+p+p'+q p'
       \equiv pq+p+p'q'+p'+p q'\pmod 2 .
\]
For example, in types $(1,0)$ and $(0,1)$ on an elliptic curve
the two product signs are opposite. The sign on the first
factor accounts for this difference. For $p=q$ the comparison
sign is always $+1$. Thus $\dd\log g_{\mu\nu}$ gives the usual
first Chern class and the normalization on top classes is
unchanged.

Since $g_*[W]=d_g[P]$, integration on $P$ is integration after
pullback to $W$ divided by $d_g$. The same projection
formula compares the Hodge and Chow Chern characters. Pull a
bundle back to $W$, use the comparison there and push the
identity capped with $[W]$ to $P$. Both sides acquire the
same factor $d_g$, also for ineffective stabilizers.

\subsection{The conormal class}\label{app:conormal}

By transitivity $\bL_{Y/P}$ is perfect of amplitude $[-1,0]$.
Unramifiedness gives $\bL_{Y/P}=V^\vee[1]$ as in
Appendix~\ref{app:finite}. Since $P$ has pure dimension $n+b$,
$\rk V=\rk i^*\Omega_P-\rk\bL_Y=b$. Write
\[
                   d\colon V^\vee\longrightarrow i^*\Omega_P
\]
for the conormal morphism. Define the class $\gamma_i$ by
\[
 \cO_P\longrightarrow i_*\cO_Y\xrightarrow{\;\wedge^b d\;}
 i_*(i^*\Omega_P^b\tn\det V)
                       \longrightarrow\Omega_P^b[b].
\]
The middle arrow is the top exterior map with its determinant
factor and the last arrow is the counit, since
$i^!\Omega_P^b[b]=i^*\Omega_P^b\tn\det V$.
As $\bT_Y=\fib(i^*T_P\to V)$, Lemma~\ref{lem:fiber} and the
projection formula give
\begin{equation}\label{eq:ambientpair}
        \Tr_Y\epsilon_{\bT_Y}(i^*\theta)
                                  =\int_P\theta\,\gamma_i .
\end{equation}
Only smooth Hodge integration is used on the right.

\begin{lem}\label{lem:ch}
In $H^b(P,\Omega_P^b)$ one has
\begin{equation}\label{eq:ch}
                        \gamma_i=\ch_b(i_*\cO_Y).
\end{equation}
\end{lem}
\begin{proof}
Put $A=i_*\cO_Y$ and let $B$ be the diagonal summand
of $i^*A$ in \eqref{eq:filt}. The trace of the $b$th
Atiyah power starts at the top filtration step of $B$ and
ends at the augmentation. We first calculate the effect of
one Atiyah operation.

\step{The Atiyah morphism as a derivation}
Let $a_A\colon A\to A\tn\Omega_P[1]$ be the Atiyah
morphism, with the sign for which a line gives its first
Chern class. As a morphism of modules it is the underlying
map of a derived $\cO_P$-linear derivation of $A$. The
corresponding $A$-linear map is
\[
       \bL_{Y/P}=V^\vee[1]\xrightarrow{\ d[1]\ }i^*\Omega_P[1].
\]
In the cone convention of Section~\ref{sec:conventions} this
is the negative of the last arrow in the rotated triangle
$i^*\Omega_P\to\bL_Y\to\bL_{Y/P}$.

To see the assertion globally, write the first principal
parts algebra of the smooth base as a square-zero extension
by $\Omega_P$, split by the second projection. The two maps
from $\cO_P$ differ by the universal derivation. Tensor with
$A$ over the second map and give the resulting algebra its
base structure by the first. This gives a square-zero
extension of $A$ over $\cO_P$ by $A\tn\Omega_P$ whose
underlying module extension is the one defining $a_A$.
Over the ground field the splitting is $a\mapsto1\tn a$.
Its defect over $\cO_P$ is the universal base derivation,
up to the choice of order in the difference of the two
projections. In the transitivity sequence for derivations
this defect maps to the class of the extension. Thus, with
the sign specified below, the classifying map is $d[1]$.
Forgetting the algebra structure precomposes it with the
universal relative derivation. This follows directly from the description of
a square-zero extension by the homotopy pullback of its
classifying derivation and the zero derivation. On a smooth
Deligne--Mumford stack one uses the first neighborhood along
the diagonal branch, or the principal parts on \'etale
charts with their natural descent. In particular the
construction identifies the global map, including its
transition homotopies.

We spell out the sign. If the difference of the second and
first projections on functions is identified with $+\dd$,
we take $a_A$ to be minus the connecting morphism of principal
parts. Indeed for a line with frames $e_\nu=g e_\mu$ the
splittings using the two frames differ by $\dd\log g$ on
the overlap. The connecting morphism in our cone convention
is the negative of this difference in $H^1(\Omega^1_P)$.
Thus the indicated sign gives $c_1$. Locally for a Koszul
generator $\eta$ with $\dd_{\rm int}\eta=s$, lift $\eta$ by
the second projection. The differential of the lift minus
the lift over the first projection of its differential is
$\dd s$. With the same sign the component on the relative
generator is therefore $\dd s$, as in $d[1]$.

\step{Effect on the filtration}
On $i^*A$ apply $\delta=1\tn a_A$, using the second copy of
$A$ for $a_A$. It is a derivation over the first copy and
preserves the decomposition into open and closed summands.
Put $M=B\tn i^*\Omega_P[1]$. To show that $\delta$ lowers
filtration by at most one, use its graph
$B\to B\oplus M$ in the split square-zero algebra.
Augment through $B$ and use the filtration
\[
            F^mB\oplus F^{m-1}M,\qquad
 F^jM=F^jB\tn i^*\Omega_P[1]\ (j\geq0),\quad F^{-1}M=M .
\]
Since $M^2=0$ this filtration is multiplicative, with zeroth
graded piece $A$. The graph preserves augmentations, so
Appendix~\ref{app:finite} gives a filtered lift. Indeed in
a free augmented resolution at most one of $m$ factors
contributes to $M$, leaving at least $m-1$ factors in the
augmentation ideal. Projecting to $M$ gives
$\delta(F^mB)\subset F^{m-1}M$ in the filtered sense.
On $\gr^1B$ its component in $M/F^1M$ is the restriction
of the derivation to the augmentation, hence $d[1]$.
The derivation rule now determines the component lowering
filtration by one on all of $\Sym_A(\bL_{A/\cO_P})$.

\step{Taking the trace}
We use the Hodge Chern character formula
\[
            \ch_b(A)=\frac{1}{b!}\Tr(a_A^b),
\]
with the cotangent factors projected onto the exterior product,
see \cite[proof of Theorem 2.12, p.~43]{PTVV}. The trace inserts the identity in
$A^\vee\tn A$, applies the Atiyah power to the second
factor and evaluates. By \eqref{eq:adjunit} the first
step is the unit $\cO_Y\to i^!i_*\cO_Y$ after
$\cO_P\to i_*\cO_Y$. Formula \eqref{eq:unittop} puts it in
$F^bB$ with coefficient $T_i^\vee=\det V[-b]$. The last
step is the augmentation to $B/F^1B$ followed by the
duality counit.

Since $F^{b+1}B=0$, we start in the top grade $b$.
To reach $\gr^0B$ in $b$ steps, each operation must lower
the filtration by one. The $b$
generators removed from the top exterior power have
filtration degree one and cohomological degree $-1$.
Permuting them gives the same sign as permuting the
cotangent factors in $\Omega_P^b$. Thus the $b!$ orders
give $b!\wedge^b d$ with the determinant factor.

One can check the normalization on the product of $b$
point divisors on $(\bP^1)^b$. In rank one the Cartier
counit gives the hyperplane class. Taking exterior products
and graded determinants in the same order gives $\prod_j H_j$,
the first nonzero term of $\prod_j(1-\exp(-H_j))$ from
the product Koszul resolution.

The result after division by $b!$ and application of the
counit is precisely $\gamma_i$. When $b=0$ the same argument
uses the diagonal idempotent and the finite \'etale trace.
This proves \eqref{eq:ch}.
\end{proof}

\Needspace{13\baselineskip}
\begin{ex}\label{ex:zero}
Take $P=\bP^1$ and $i\colon Y\to P$ the derived zero of the
zero section of $\cO(1)$. In $K$-theory
\[
     [i_*\cO_Y]=[\cO]-[\cO(-1)],\qquad
                  \ch_1(i_*\cO_Y)=c_1(\cO(1)).
\]
The integral in \eqref{eq:ambientpair} for $\theta=1$ is one.
Locally the differential of the zero equation is zero. To
see the global contribution, let the bundle frames change
by $g$. The degree $-1$ Koszul generator changes by
$\eta_\nu=g^{-1}\eta_\mu$. The absolute differential then
changes by
\[
  \dd\eta_\nu=g^{-1}\dd\eta_\mu
                  -g^{-1}\eta_\mu\,\dd\log g .
\]
Local lifts of the relative generator to the absolute
cotangent complex therefore differ by this last term.
In the transitivity boundary it supplies the coefficient
of the top generator. After the shift and top counit it is
$\dd\log g$, giving $c_1(\cO(1))$. Restricting first to
geometric fibers would lose this term.
\end{ex}

\subsection{Riemann--Roch}\label{app:rr}
\begin{proof}[Proof of Proposition~\ref{prop:comparison}]
Use the Riemann--Roch transformation $\tau$ for derived
stacks of \cite[\S3.5]{Khan}. We work in rational Chow
groups of the truncations. The base field is regular,
$Y$ is quasi-smooth, and $i$ is proper and representable.
The smooth module formula on $P$, covariance for $i$,
and \cite[(3.27)]{Khan} give
\begin{align*}
 \ch(i_*\cO_Y)\Td(T_P)\cap[P]
     &=\tau_P(i_*\cO_Y)\\
     &=i_*\tau_Y(\cO_Y)\\
     &=i_*\big(\Td(\bT_Y)\cap[Y]^\vir\big).
\end{align*}
By \cite[\S3.3]{Khan} for quasi-smooth Deligne--Mumford stacks
over a field this is the Behrend--Fantechi virtual class
of the induced obstruction theory. For schemes see also
\cite[Theorem 1.3]{LS}. Covariance uses representability
of $i$. The structure map to a point need not have this
property.

The right hand side starts in codimension $b$ on $P$.
Since both Todd classes have constant term one, comparison
of successive codimensions gives $\ch_j(i_*\cO_Y)=0$ for
$j<b$ and
\[
                   \ch_b(i_*\cO_Y)\cap[P]=i_*[Y]^\vir .
\]
Take cycle classes on $P$. By Appendix~\ref{app:hodge} the
Chern character becomes the Hodge Chern character of
Lemma~\ref{lem:ch}. Indeed the resolution property and
smoothness give a finite vector bundle resolution, so
additivity and the splitting principle reduce comparison
to the first Chern class of a line. Now pair with $\theta$
and use proper pushforward and the projection formula
\cite[\S2.2]{AGV}. Equations \eqref{eq:ambientpair} and
\eqref{eq:ch} give \eqref{eq:comp} even for nonalgebraic
$\theta$.
\end{proof}

\section{Ambient stacks for stable maps}\label{app:ambient}

For \eqref{eq:ambientpair} we need an ambient morphism on the
\emph{derived} stack. We adapt the frame constructions of
\cite[Theorem 1.0.2]{AGOT} and \cite[Theorem 1.1]{FL} by
lifting sections with the help of a coarse polarization.

\Needspace{10\baselineskip}
\subsection{An embedding from vector bundles}\label{app:embedding}

\begin{lem}\label{lem:embed}
Let $Y$ be a proper quasi-smooth derived Deligne--Mumford stack
over $\bC$. Write $p\colon Y_0=t_0Y\to M$ for its coarse
space map and assume $M$ projective. Suppose given on $Y$
\begin{enumerate}
\item a line bundle $\mathcal H$ restricting to $p^*\mathcal H_M$
for an ample line $\mathcal H_M$ on $M$,
\item a finite list of vector bundles whose direct sum on
$Y_0$ is faithful on all geometric stabilizers.
\end{enumerate}
Then there is a derived closed immersion of $Y$ into a smooth
proper Deligne--Mumford quotient stack with projective coarse
space and the resolution property. The bundles in the list
extend to that stack, as do any further bundles added to the list.
\end{lem}
\begin{proof}
On each open and closed locus of fixed ranks write
$Y=[\mathcal F/G]$, where $\mathcal F$ is the product frame
torsor and $G$ the product of general linear groups. The
truncation $\mathcal F_0$ is affine of finite type over $M$.
Indeed \'etale locally on $M$ take an affine chart
modulo a finite group \cite[Lemma 2.2.3]{AV}. Faithfulness
gives a free action on the affine frame torsor. Its quotient
is affine, and affineness descends.

\step{Lifting sections}
For a fixed vector bundle $\mathcal U$ on $Y$, the map
\begin{equation}\label{eq:lift}
 H^0(Y,\mathcal U\tn\mathcal H^a)\longrightarrow
 H^0(Y_0,\mathcal U|_{Y_0}\tn p^*\mathcal H_M^a)
\end{equation}
is surjective for $a$ large. By quasi-compactness and
quasi-smoothness $\mathcal U$ has finitely many nonzero
cohomology sheaves, coherent on $Y_0$. Since $p_*$ is
exact and preserves coherence by \cite[Lemma 2.3.4]{AV},
Serre vanishing on $M$ gives the surjectivity by the
hypercohomology sequence for truncation.

Lift the sections embedding $M$ by a high power of
$\mathcal H_M$. By the fiber criterion they have no
common zero on $Y$, giving $Y\to\bP^s$. Replacing
$\mathcal H$ by this power makes it the pullback of
$\cO_{\bP^s}(1)$.

\step{An equivariant immersion}
Write $\mathcal F_0=\Spec_M\mathcal B$. The $G$-span of
a coherent subsheaf of algebra generators is coherent.
Indeed $G$ acts trivially on $M$ and on a finite affine
cover the coaction puts each generator in a finite
dimensional subrepresentation. Twist to obtain global
generation. The $G$-span $W^\vee$ of finitely many
generating sections gives an equivariant surjection
\[
                 \Sym_{\cO_M}(W^\vee\tn\cO_M(-a_0))
                                         \longrightarrow\mathcal B .
\]
Keep $W$ fixed and multiply by all monomials of degree
$a-a_0\geq0$ on $\bP^s$. These have no common zero, so
the products still generate locally. Each monomial gives
a section on $Y_0$ of the bundle associated to $W$ by
the frame torsor, twisted by $\mathcal H^a$. The bundle
exists on $Y$, so \eqref{eq:lift} applies with a bound
independent of the monomials. For $a$ large, writing
$W'$ for the sum of one copy of $W$ per monomial, the
lifts give a $G$-equivariant map
\[
        \mathcal F\longrightarrow
        \operatorname{Tot}_{\bP^s}(W'\tn\cO_{\bP^s}(a)).
\]
This representable map is a derived closed immersion since on
truncations we have the generators and the embedding $M\to\bP^s$.

\step{A proper ambient quotient}
Take the smooth projective bundle of lines
\[
            P_0=\bP_{\bP^s}(\cO\oplus W'\tn\cO(a))
\]
with $\cO_{P_0}(1)$ tensored by a sufficiently ample pullback
from $\bP^s$ with trivial action. Over a geometric point of
$M$ there is one isomorphism class and $G$ acts transitively
on its frames. Thus the reduced fiber is one orbit with finite
stabilizers, closed in the affine fiber by the immersion
above. A limit there under a nontrivial one-parameter
subgroup would be fixed by it, contradicting finiteness.
Hence in coordinates $[1:v]$ each such subgroup has a negative
weight in $v$, giving stability by Hilbert--Mumford.

We may assume $Y$ nonempty. Since $G$ is reductive and
the stable locus is nonempty, Kirwan's partial
desingularization \cite{Kir} applies. It is an isomorphism
over the original stable locus. For the final linearization the semistable
open is smooth and consists of stable points with finite
stabilizers. Its quotient stack $P$ is smooth Deligne--Mumford
with projective coarse space. By the slice theorem \cite{Luna}
the coarse map is \'etale locally a finite group quotient,
hence proper. For the resolution property, twist by the ample
linearized line until globally generated, take the finite
dimensional $G$-span of generators and untwist.

The immersion $Y\to P$ is proper since $Y$ is proper and $P$
separated, hence closed. The associated bundles of the principal
$G$-bundle on $P$ restrict to the given ones.
\end{proof}

\subsection{The required bundles on a stable-map stack}\label{app:bundles}

Let $Y$ be a nonempty stable-map stack with fixed data
and coarse space $M$.

\step{Coarse curves and maps}
Embed $|X|$ in $\bP^m$ by a sufficiently ample line.
Write $C\xrightarrow{p_C}\bar C\xrightarrow{\bar\pi}Y$
for the universal twisted curve and its relative coarse
curve. The latter, its sections $p_i$ and its dualizing
line come from the classical prestable stack. Exactness of
invariants gives $Rp_{C*}\cO_C=\cO_{\bar C}$ after derived
base change. Thus $C\to X\to\bP^m$ factors through
$\bar f\colon\bar C\to\bP^m$. Indeed it does so on
truncations, and on affine charts of $\bP^m$ and their
overlaps the maps are determined by derived functions,
which agree on the two curves. By stability the line
\[
             \mathcal L=\omega_{\bar C/Y}\Big(\sum_i p_i\Big)
                             \tn\bar f^*\cO_{\bP^m}(3),
\]
with the sum over all markings, is relatively ample.

\step{Bundles faithful on stabilizers}
For $d>0$, \cite[Theorem 2.2]{KV} and Gabber's theorem
\cite[Theorem 1.1]{Gab} apply over $\bC$ since $|X|$ is
projective. Thus $X$ is a quotient stack. The frame torsor
of a faithful bundle is quasi-projective by the affineness
argument in Lemma~\ref{lem:embed}. Matrix coefficients
separate elements of each stabilizer, so products of bounded
degree span all functions by interpolation. A uniform bound
is given by the maximal stabilizer order. Thus a finite sum
$\mathcal V$ of tensor powers of the bundle and its dual
is generating \cite[\S2.1]{AGOT}, i.e.\ contains every
irreducible representation at each stabilizer. In dimension
zero use the regular representations.

For sufficiently large $b$ use
\begin{equation}\label{eq:framesambient}
 R\pi_*(f^*\mathcal V^\vee\tn p_C^*\mathcal L^b),
                    \qquad R\bar\pi_*\mathcal L^b .
\end{equation}
These perfect pushforwards commute with base change and are
bundles by fiberwise vanishing \cite[Lemma 2.2.1]{AGOT}.
Let $\mathcal F_0$ be the product frame torsor over $Y_0$.
We explain the closed immersion of \cite[Definition~2.4.2]{AGOT}.
Work over a scheme $S$ mapping to $\mathcal F_0$ and write
$l_1,l_2$ for the ranks in \eqref{eq:framesambient}.
The second frame embeds $\bar C$ by $\mathcal L^b$.
Denote this embedding by $j$ and put
\[
 \bP=\bP^{l_2-1}_S,\qquad T=X\times\bP,\qquad
 h=(f,jp_C)\colon C\longrightarrow T .
\]
Since $f$ is representable, so is $h$. It is proper since
$C$ is proper and $T$ separated over $S$. In a geometric
fiber of $h$, the coarse point is determined by $j$ and
there are only finitely many choices of an isomorphism
in $X$. Thus $h$ is quasi-finite, hence finite.

Write $p_T\colon T\to\bar T=|X|\times\bP$ for the coarse
map. The induced map $\bar h\colon\bar C\to\bar T$ is a
closed immersion since its second projection is $j$ and
$|X|$ is separated. For $\mathcal V'=\op{pr}_X^*\mathcal V$
the projection formula gives
\[
 \mathcal E:=p_{T*}\mathcal H\!om(\mathcal V',h_*\cO_C)
      =\bar h_*p_{C*}f^*\mathcal V^\vee .
\]
Since $j^*\cO_{\bP}(1)=\mathcal L^b$, we have
$\mathcal E(1)=\bar h_*(p_{C*}f^*\mathcal V^\vee\tn\mathcal L^b)$.
For $b$ large the first frame generates the sheaf in
parentheses by the proof of \cite[Lemma~2.2.1]{AGOT}.
As $\bar h$ is a closed immersion this gives
$\cO_{\bar T}^{\oplus l_1}\twoheadrightarrow\mathcal E(1)$.
Untwist, pull back by $p_T$ and use the generating property
of $\mathcal V'$ \cite[Lemma~2.1.4]{AGOT}. This gives the
surjections
\[
       (\mathcal V'(-1))^{\oplus l_1}
          \twoheadrightarrow p_T^*\mathcal E\tn\mathcal V'
          \twoheadrightarrow h_*\cO_C .
\]
The second arrow is evaluation. Passing to the symmetric
algebra gives a surjection
$\Sym_T((\mathcal V'(-1))^{\oplus l_1})\twoheadrightarrow h_*\cO_C$,
hence the required closed immersion of $C=\Spec_T h_*\cO_C$.

By \cite[\S2.3 and Lemma~2.4.3]{AGOT} the Hilbert data of
the curve and markings give a locally closed immersion of
$[\mathcal F_0/\bG_m]$, for simultaneous scalars, into a
product of algebraic spaces. Thus $\mathcal F_0$ is itself
an algebraic space and only the identity fixes both frames.

\step{A line extending a coarse polarization}
By \cite[Theorem 1.4.1]{AV}, $M$ is projective and finite
over the coarse space of stable maps to $|X|$, hence also
over that for $\bP^m$ since factoring through $|X|$ is
closed \cite[Corollary 6.2]{BS}.

Use the exponents of \cite[Theorem 6.1]{BS} for the GIT
polarization, with twist $3$ in $\mathcal L$. To produce a
smooth source in positive degree choose the embedding of
$|X|$ sufficiently ample. Two general sections of a line
bundle of the resulting degree on a smooth genus $g$ curve
give a base point free pencil, hence a stable map to a line
in $\bP^m$. In degree zero take a constant map on a smooth
stable pointed curve.

On $Y_0$ the projective frames of the complete linear system
of $\mathcal L^a$ form a $\op{PGL}(W)$-torsor, with $W$
the vector space for the embedding. The graph and markings
give an equivariant map to the stable Hilbert locus. Take
a power of the linearization killing the center of $\op{SL}(W)$
and all stabilizer characters on the fibers. One power suffices
since the stabilizer scheme is quasi-finite of finite type.
We may also take the exponent divisible by the degrees of
invariants defining a finite standard open cover. Their powers
give frames with invariant transition functions. Thus the
$\op{PGL}(W)$-linearized line descends to the coarse quotient.
It is ample there and remains ample on $M$ by finiteness.

On $Y$ use projective frames of $R\bar\pi_*\mathcal L^a$.
The coarse curve embeds in its bundle of line quotients.
In linear frames the Hilbert quotient in bidegree $(m_1,m_2)$ is
\[
 \Sym^{m_1}(\bar\pi_*\mathcal L^a)\tn
            H^0(\bP^m,\cO(m_2))
   \longrightarrow
 R\bar\pi_*(\mathcal L^{a m_1}\tn\bar f^*\cO(m_2)).
\]
For large Hilbert exponents the higher cohomology vanishes
and the map is surjective on fibers by the Hilbert embedding,
hence a quotient of bundles on $Y$. Restriction to the coarse
sections gives the point quotients. The maps to the Grassmannian
and projective spaces are independent of a common scalar
in the frame. Pulling back the chosen power of the linearized
product of Pl\"ucker and point lines gives $\mathcal H$.

\subsection{Extending the insertions}\label{app:classes}

Add the coarse cotangent lines to \eqref{eq:framesambient}
and use Lemma~\ref{lem:embed} to extend the $\psi$ classes.
Take the graph of the evaluations, including that at $x$.
Inertia is smooth by the fixed locus description and finite
over $X$. Its coarse space is finite over $|X|$ and unchanged
by rigidification. Thus the sectors are smooth proper quotient
stacks with projective coarse space and the resolution property.
Products inherit these properties by using product groups and
linearized ample lines. The graph is finite representable and
unramified on truncations by Appendix~\ref{app:absolute}.
Projection lifts all evaluation classes, even nonalgebraic ones.

Proposition~\ref{prop:comparison} applies to $S,S_-,R$ in
nonnegative virtual dimension. Otherwise the virtual cycle
and the zero-section map vanish by dimension and
Lemma~\ref{lem:eps}, respectively. For a smooth projective
fivefold with $g=2$, $\beta=0$, one old unit and $k=-1$ we
have $N=0$ and $\vdim S_-=-1$ although $S_-$ is nonempty.

On a bridge compose the pullback $Z\to R$ of the rigidified
diagonal with the presentation of $R$. On a tail $Z=S_-$.
For the trace on $Z'$ use Lemma~\ref{lem:gerbetrace}.

\clearpage
\section{List of notation}\label{app:notation}

\begingroup
\small
\setlength{\tabcolsep}{3pt}
\setlength{\LTleft}{0pt}
\setlength{\LTright}{0pt}
\renewcommand{\arraystretch}{1.17}
\newcommand{\notationgroup}[1]{\addlinespace[.52em]%
  \multicolumn{3}{@{}l}{\textit{#1}}\\*[.22em]}
\begin{longtable}{@{}>{\raggedright\arraybackslash}p{.232\linewidth}%
                     >{\raggedright\arraybackslash}p{\dimexpr\linewidth-.232\linewidth-.143\linewidth-4\tabcolsep\relax}%
                     >{\raggedleft\arraybackslash}p{.143\linewidth}@{}}
\toprule
Symbol & Meaning & Reference\\
\midrule
\endfirsthead
\toprule
Symbol & Meaning & Reference\\
\midrule
\endhead
\midrule
\multicolumn{3}{r@{}}{\emph{Continued on the next page}}\\
\endfoot
\bottomrule
\endlastfoot
\notationgroup{The target and the state space}
$X,\ |X|,\ d$ & Target, coarse space and complex dimension. & \S\ref{sec:intro}\\
$IX,\ \ovI X$ & Inertia and rigidified inertia. &
\S\ref{sec:sectors}\\
$X_\lambda,\ Y_\lambda$ & Paired components of $IX$ and $\ovI X$. & \S\ref{sec:sectors}\\
$\pi_\lambda,\ q_\lambda$ & Projection $X_\lambda\to X$ and
rigidification $X_\lambda\to Y_\lambda$. & \S\ref{sec:sectors}\\
$\iota,\ \lambda^\vee$ & Inversion and the inverse sector index. & \S\ref{sec:sectors}\\
$\oi,\ d_\lambda$ & Order of the automorphism and sector dimension. & \S\ref{sec:sectors}\\
$V_h,\ \al$ & Eigenbundle of character $h$ and sector age. & \eqref{eq:age}\\
$c,\ c_\lambda$ & $c_1(T_X)$ and its restriction via
$q_\lambda^*c_\lambda=\pi_\lambda^*c$. & \S\ref{sec:sectors}\\
$e,\ s$ & $e=d-1$ and $s=1-e/2=(3-d)/2$. & \S\ref{sec:sectors}\\
$H,\ \eta,\ \Delta$ & State space, orbifold pairing and its inverse. & \eqref{eq:pairing}\\
$\phi_a,\ \phi^a,\ \one$ & Homogeneous basis, left dual basis and unit $\phi_0$. & Rem.~\ref{rem:modes}\\
$p_a,q_a,\lambda(a)$ & Hodge indices and sector of $\phi_a$, of parity $p_a+q_a\bmod 2$. & \S\ref{sec:sectors}\\
$\mu,\ b_a,\ \rho$ & Grading, eigenvalue of $\mu+1/2$ on
$\phi_a$, and cup product by $c$. & \S\ref{sec:sectors}\\
$IIX,\ \pi_2$ & Double inertia and its projection to $X$. & Rem.~\ref{rem:chern}\\
\notationgroup{Descendants and operators}
$\M_{g,n}(X,\beta)$ & Twisted stable maps with $n$ marked gerbes. & \S\ref{sec:eq}\\
$\ev_i,\ \mathbb L_i,\ \psi_i$ & Evaluation, coarse cotangent line and its Chern class. & \S\ref{sec:eq}\\
$\tau_m(\gamma)$ & $\psi^m\ev^*\gamma$ for $m\geq0$.
Negative indices produced by a shift give zero. & \S\ref{sec:labelled}\\
$t_m^a,\ \partial_{m,a}$ & Descendant variable and its left
derivative. & \eqref{eq:pot}\\
$t(z),\ \widetilde t(z)$ & Input and dilaton shift $t(z)-z\one$. & \eqref{eq:pot}\\
$Q^\beta,\ \hbar$ & Novikov monomial and genus parameter. &
\eqref{eq:pot}\\
$F_X,\ Z_X$ & Connected and total potentials, $Z_X=\exp F_X$. & \eqref{eq:pot}\\
$k,\ r,\ [x]^k_h$ & Mode $k\geq-1$, $r=k+1$ and coefficient of
$y^h$ in $\prod_{\nu=0}^k(x+\nu+y)$. & \S\ref{sec:ops}\\
$L_k,\ \mathfrak c_X$ & Virasoro operator and scalar in $L_0$.
& \eqref{eq:L}\\
$\mathcal D_\sigma$ & Loop space operator with grading term $\sigma\mu z$. & \S\ref{app:operator}\\
$U_k,\ \Omega$ & Mode on the loop space and symplectic pairing.
& \S\ref{app:operator}\\
\notationgroup{One coefficient of the equations}
$S_-,\ S,\ x$ & Map stacks before and after adding the marking $x$. & \S\ref{sec:labelled}\\
$N$ & Virtual dimension of $S$. & \S\ref{sec:labelled}\\
$A_i,\ A,\ A[i\leftarrow B]$ & Insertion, ordered product and replacement in slot $i$. & \eqref{eq:old}\\
$c_i,\ c_x$ & Classes $\ev_i^*c_{\lambda_i}$ and $\ev_x^*c$. & \eqref{eq:target}\\
$\mathcal J,\ I_i,\ I_{\rm nodes}$ & Moving integral, old marking and ordered node sum. & \eqref{eq:target}\\
$R,\ A_0,B_0$ & Normalized map space or product, and branch labels. & \eqref{eq:node}\\
$f_A,\ f_B$ & Evaluations at $A_0,B_0$, with inversion on the
second when both map to $Y_\lambda$. & \S\ref{sec:diag}\\
$\Delta_w,\ \bar\Delta_{w,\lambda}$ & Weighted inverse pairing and rigidified diagonal. & \eqref{eq:rigid}\\
$\mathcal N_{m,j,h}(w)$ & Nodal integral weighted by Hodge index and age. & \eqref{eq:nodalparam}\\
$P_w$ & Derivation $w\partial_w$. &
\eqref{eq:nodeoperator}\\
$\Phi_r(a,t;C)$ & Polynomial at $x$ on the bubble, without its frame. & \eqref{eq:poly}\\
$\mathcal B_i,\ \mathcal B_{A_0B_0}$ & Tail and bridge integrands before extraction. &
\eqref{eq:rawone}--\eqref{eq:rawtwo}\\
$\CT_{a,t}$ & Constant term with expansion in $a^{-1}$ and $t$. &
After \eqref{eq:poly}\\
\notationgroup{Complexes and the residue}
$t_0Y,\ \bL_Y,\ \bT_Y$ & Truncation, cotangent and tangent complexes. & \S\ref{sec:conventions}\\
$\dgdet P,\ K_Y$ & Graded determinant $\det P[\rk P]$ and $\dgdet\bL_Y$. & \S\ref{sec:traces}\\
$\fib,\ \Cone$ & Homotopy fiber and cofiber of a morphism.
& \S\ref{sec:conventions}\\
$\bV(D)$ & Total space $\Spec_Y\Sym D^\vee$ for $D$ of
amplitude $[0,1]$. & \S\ref{sec:epsilon}\\
$\cA^p(D)$ & $\Sym^p(D^\vee[1])$ for $p\geq0$, zero otherwise. & \S\ref{sec:conventions}\\
$K(D,u),\ \epsilon_{D,u}$ & Koszul algebra and map to the graded determinant. & \eqref{eq:Koszul},
\eqref{eq:eps}\\
$\epsilon_D,\ \Tr_Y$ & Map at the zero section and absolute trace. & \S\ref{sec:traces}\\
$D_\xi$ & Fiber of $\xi\,\dd f_A-\dd f_B$ on $Z$, with $D_1=\bT_Z$. &
\eqref{eq:weighted}\\
$\ell,\ N_j,\ B_j,\ M_j$ & Number of distinguished nodes,
normal line, smoothing quotient and $B_j\tn N_j^\vee$. &
\eqref{eq:normal}\\
$D^\ell,\ D_Z$ & Logarithmic modification and smoothing fiber. & \S\ref{sec:loc}\\
$\nu_j,\ \kappa_j,\ e_j$ & Scalar term, connecting form and Euler factor. & \eqref{eq:Eulerclass}\\
$\partial,\ r_1$ & Backward boundary and restriction for one divisor. & \eqref{eq:logtri}\\
$q,\ p,\ \tau$ & Node family, ordering cover and its involution. & \S\ref{sec:unordered}\\
$\varpi\colon U_{\rm ord}\to Y$ & \'Etale neighborhood restricting
to the full ordering cover. & \S\S\ref{sec:unordered}, \ref{sec:impose}\\
$M_Z,\ e_Z$ & Norm line and descended Euler product. & \S\ref{sec:unordered}\\
\notationgroup{The moving point}
$\mathfrak P,\ \mathfrak P'$ & Pointed prestable stack and
stratum with distinguished nodes. & \eqref{eq:stratum}\\
$\Lambda,\ \Lambda^{(2)}$ & Families of one node and two distinct ordered nodes. & \S\ref{sec:impose}\\
$\pi\colon C\to S,\ f$ & Universal twisted curve and map $C\to X$. & \S\ref{sec:derived}\\
$F_J,\ F',\ F$ & Deformations with fields vanishing on $J$, at all marks
for $F'$ and at the old marks for $F$. &
\eqref{eq:deformations}\\
$T,\ S_{\rm form}$ & Tangent line at $x$ and its completion
along the zero section. & \S\ref{sec:twist}\\
$z,\ t,\ w$ & Local coordinate, tangent coordinate at $x$ and $w=\exp(t)$. & \eqref{eq:line}\\
$\cL_t,\ e_z,\ e_*$ & Twisting line and its inside and outside
frames. & \eqref{eq:line}\\
$L_t,\ D_t,\ E_t,\ u_t$ & Twisted line at $x$, pushforwards and map $L_t\to D_t$. & \eqref{eq:cone}\\
$\alpha_t,\ \mathcal R_t,\ \sigma_z$ & Lift of $A$, determinant
ratio $\det D_t/\det D_0$ and its local frame. &
\eqref{eq:oldlift}, \eqref{eq:det}\\
$D_+,D_-,Q(z)$ & Auxiliary divisors and the monic equation of $D_+$. & \eqref{eq:twoquot}\\
$v(z),a,l,v_i$ & Source field coefficients in $v(z)=a+lz+\sum_{i\geq2}v_i z^i$.
& \S\ref{sec:jets}\\
$H,\ J,\ J^0$ (on the disc) & Pullback of the target Atiyah bundle,
its pullback along $\dd f$ and the inverse image of $T_{C/S}(-x)$
in $J$. & \S\ref{sec:jets}\\
$C$ & Negative vertical coefficient for the target determinant. & \eqref{eq:jetmap}\\
$\cP_r,\ I_z,\ \mathcal W_r$ & Principal parts including degree
zero, auxiliary residue and invariant polynomial. &
\eqref{eq:residue}, \eqref{eq:invariant}\\
$\Theta$ & Class $\alpha_t\mathcal W_r$ in the two traces. & \eqref{eq:Theta}\\
\notationgroup{On the nodal strata}
$B,\ B_o,\ \delta$ & Three-pointed component, its cyclic model
and its sector at $1$. & \eqref{eq:cover}\\
$\Lambda_W^{\rm cl}$ & Classical family of node labels over $W$. & \S\ref{sec:impose}\\
$\Gamma,\ [\Gamma]$ & Ordered bridge data and orbit under reversal. & \S\ref{sec:impose}\\
$\widetilde Z'_{[\Gamma]},\,Z'_{[\Gamma]}$ & Ordered pieces over the orbit and their quotient. & \S\ref{sec:impose}\\
$Z,\ Z'$ & $S_-$ or the rigidified matching, and its gerbe
for a tail or one ordered bridge piece $Z'_\Gamma$. &
\eqref{eq:gerbe}\\
$\nu,\ \widetilde C,\ P'$ & Normalization at the chosen nodes, curve and ends. & \S\ref{sec:compare}\\
$\mathcal D_{\rm opp},\mathcal D_{\rm ind},\chi_j$ & Opposite fields, independent fields and sum of branch
actions at the node.
& \S\ref{sec:smoothings}\\
$N_{\rm sm},D_{Z',t}$ & Sum of smoothing lines and smoothing fiber. &
\S\ref{sec:smoothings}, \eqref{eq:comparison}\\
$\mathcal T_{\rm map},\ \mathcal T_{\rm cur}$ & Deformations of the map with source fixed and of the
pointed partial normalization. & \S\ref{sec:compare}\\
$\bar E_t,\ E_t^\ell$ & Cones of the motion of $x$ on the
smoothing fiber and the modification. & \eqref{eq:logcone}\\
$\delta_j$ & Forward boundary in the $j$th normal direction.
The Euler form uses $-\delta_j$. & \eqref{eq:logcone}\\
\notationgroup{The genus one calculation}
$U,\ V$ & $\bkt{\tau_1(\one)}_{1,0}$ and $\bkt{\tau_0(c)}_{1,0}$. & Cor.~\ref{cor:scalar}\\
$J_{\rm sep},\ J_{\rm loop}$ & Separating and nonseparating
parts of $\tfrac12 I_{\rm nodes}$. & \S\ref{ex:hodge}\\
$C_{k,\mathbf m}$ & Common factor for descendants of the unit. & \S\ref{ex:hodge}\\
$\mathcal E_k,\ R_k(\mathbf m)$ & $-Z_X^{-1}L_k Z_X$ and its genus one, degree zero coefficient. & \S\ref{ex:hodge}\\
$E(t)$ & Supertrace of $\exp(t\mu)$ on $H$. & \eqref{eq:chiy}\\
$G,\ (g,h)$ & Abelian subgroup and ordered generating pair. & \S\ref{sec:averages}\\
$G_W$ & Automorphism group over $W\subset IIX$. & \S\ref{sec:inertiaRR}\\
$u_j,v_j,\ x_j$ & Fractional characters of the pair and
a Chern root of its common eigenbundle. & \eqref{eq:RRsector}\\
$A(u,v),D(u,v)$ & Two functions of the fractional
characters in the averages. & \eqref{eq:averages}\\
\notationgroup{Duality and the comparison of integrals}
$T_U,\ T_W$ & Graded determinants of $U$ and $W$ in $[W\to U]$. & \S\ref{app:linear}\\
$\tau,\ T,\ \tau^\vee$ & Ordered top exterior product, its line
and the dual generator held fixed in the two resolutions. &
\S\ref{app:linear}\\
$t,\ \tau$ (in A.2) & Top Koszul monomial in $A$ and
determinant generator of $T_i$. & \S\ref{app:finite}\\
$G,\ H,\ J$ (in A.2) & Diagonal algebras $i^*B_j$, $B_{ji}$ and $B_i$ used for counits. & \S\ref{app:finite}\\
$i^!,\ T_i$ & Right adjoint of finite pushforward and
the top filtration step for the diagonal summand. &
\eqref{eq:finite}, \eqref{eq:filt}\\
$V^\vee,\ d$ & Conormal bundle and its map to $i^*\Omega_P$. &
\S\ref{app:conormal}\\
$\gamma_i,\ a_A$ & Conormal class and Atiyah morphism of
$A=i_*\cO_Y$. & \eqref{eq:ch}\\
$\tau_Y,\ \Td$ & Riemann--Roch transformation and
Todd class. & \S\ref{app:rr}\\
$\mathcal H,\ \mathcal F$ & Lift of a coarse polarization and product of frame torsors. & \S\ref{app:embedding}\\
\end{longtable}
\endgroup

\clearpage
\section{Terminology and conventions in the literature}\label{app:terms}

% Separate the topical headings from the individual entries.
\begingroup
\makeatletter
\renewcommand{\subsection}{\@startsection{subsection}{2}%
  \z@{.75\linespacing\@plus.3\linespacing}{.18\linespacing}%
  {\normalfont\bfseries}}
\makeatother
\renewcommand{\term}[1]{\par\smallskip\noindent\textbf{#1.}\enspace}

\subsection{Orbifolds and their state spaces}

\term{Orbifold and stabilizer}
In a chart $[U/G]$ with $U$ smooth and $G$ finite
\cite{AV,AGV}, the stabilizer of a lift to $U$ is the
automorphism group of the object. We allow effective
actions as in \cite{HJK} and trivial actions as for a
gerbe. Tameness gives exactness of invariants, automatic
in characteristic zero.

\term{Inertia, sectors and rigidification}
In this chart the part of inertia indexed by the conjugacy
class of $g$ is $[U^g/C_G(g)]$, with $C_G(g)$ the centralizer.
A sector is a connected component of inertia.
Rigidification replaces $C_G(g)$ by $C_G(g)/\langle g\rangle$.
In the cyclotomic description \cite[\S3]{AGV}, $g$ is the
image of our chosen generator under an embedding of $\mu_o$.
Inversion exchanges the branch labels at a balanced node.

\term{Gerbe and its degree}
A banded $\mu_o$-gerbe is locally a product with $B\mu_o$,
with relative automorphism group identified with $\mu_o$.
Its degree $1/o$ multiplies the degree $1/(D/o)$ of the
base gerbe in Section~\ref{ex:root}.

\term{Age, Hodge index and parity}
Write the tangent eigenvalues as $\exp(2\pi\sqrt{-1}\,u_j)$
with $0\leq u_j<1$. The age is $\sum_j u_j$. Inversion complements
each nonzero argument to $1$, giving \eqref{eq:agepair}.
The Chen--Ruan shift \cite{CR} takes $(p,q)$ to $(p+\al,q+\al)$,
see \cite[\S7]{AGV} and \cite[\S2.3]{TsRR}.
The first index in the operator of \cite{Get} thus becomes
$p+\al$ as in \cite[\S3.2]{JT}. Its two summands arise in
\eqref{eq:weighted} and \eqref{eq:agefactor}, respectively.
Signs use $p+q\bmod 2$. In particular a twisted unit of age
$1/2$ is even.

\term{Orbifold product with an untwisted divisor}
By Lemma~\ref{lem:constant} the degree zero three-point
space with one nonstacky marking is inertia. Thus $\rho$
acts by cup product with $c_\lambda$. This class uses
all the eigenbundles in \eqref{eq:age}. The fixed one
alone gives $c_1(T_{Y_\lambda})$, cf.\ Section~\ref{ex:root}.

\subsection{Stable maps, descendants and nodes}

\term{Twisted curve and representable stable map}
A twisted curve is ordinary away from markings and nodes.
A balanced node has inverse branch characters as in
\eqref{eq:uv}. Representability means injectivity on
geometric stabilizers. Stability is tested on the coarse
map \cite{AV,Ols}, \cite[\S4]{AGV}. A prestable curve may
have infinitely many automorphisms, for instance on a
two-pointed rational component.

\term{Trivializing marked gerbes}
Sections of the marking gerbes lift evaluation to inertia.
Forgetting them has degree $\prod_i o_{\lambda_i}^{-1}$,
explaining the compensating weight in \cite[\S2.5.1]{TsRR},
cf.\ \cite[(1.1)]{TsC}. As in \cite{AGV} we use the virtual
class on the stack without these choices.

\term{Descendant and ancestor}
The coarse cotangent class $\psi_i$ of \cite[\S8.3]{AGV} is
$\bar\psi_i$ in \cite[\S2.5.1]{TsRR}. On the marking gerbe the
stacky cotangent line is an $o$th root of the pulled back
coarse line. A bar can also denote an ancestor class from the
moduli of curves. Forgetting the map and stabilizing can
contract components of positive degree. Even forgetting one
marking can change $\psi_i$ by a boundary divisor, as in
Section~\ref{ex:flag}.

\term{Nodal invariant and normalization}
For varieties \cite[Definitions 1.7 and 1.8]{ABPZ} use a graph
marking and a Gysin pullback from the stack of curves.
Normalizing the node in \eqref{eq:node} gives two markings
with their own cotangent classes. Other nodes are allowed.
Relative theory \cite{OP,GWY} prescribes contact orders
along a target divisor.

\term{The two multiplicities at a node}
Contracting a bridge gives one node, matched by the
rigidified diagonal of \cite[\S5.3]{AGV}. The two attaching
nodes each have coarse parameter $q^o$, so the inverse
normal factors and gerbe degree give $o^2/o$ in
\eqref{eq:rawtwo}. The factor $1/2$ comes from ordering
these nodes over the whole orbit under reversal. See
Sections~\ref{sec:impose} and \ref{ex:point}.

\subsection{Virasoro operators and index conventions}\label{app:operator}

\term{The sign of the grading}
We use the quantization of \cite{Giv} and compare
\eqref{eq:L} with \cite[\S\S3.1--3.3]{JT} (arXiv version 3).
For $\sigma=\pm1$ put
\[
 \mathcal D_\sigma=z\frac{\dd}{\dd z}z+\sigma\mu z+\rho,\qquad
 U_k=z^{-1/2}\mathcal D_{+1}^{\,k+1}z^{-1/2}.
\]
Write $\mu\phi_a=\mu_a\phi_a$. Starting with $z^{l-1/2}\phi_a$,
suppose $j$ steps have raised the exponent and $h$ steps
have applied $\rho$. Since $[\mu,\rho]=\rho$, the next step
raising the exponent has coefficient $l+j+\tfrac12+\sigma(\mu_a+h)$.
For $\sigma=1$ this is $l+b_a+j+h$. Thus either step increases
the argument by one. Summing over the positions of the $h$
factors $\rho$ gives $[l+b_a]^k_h$ in Remark~\ref{rem:modes}.

In \cite[Definition 3.2.2]{JT} the operator inside the power
is $\mathcal D_{-1}$. Passing to the dual basis reverses
the eigenvalue $\mu_a$. Changing $\sigma$ also changes the
sign of $h$ in the coefficient above. For example, in
$z^{-1/2}\mathcal D_\sigma^2z^{-1/2}(z^l\phi_a)$ the two
positions of $\rho$ give the coefficient
\[
           2(l+\tfrac12+\sigma\mu_a)+\sigma
                \qquad\text{of } z^l\rho\phi_a .
\]
On $\bP^2$ take $l=0$ and $\phi_a=\one$. Then $\mu_a=-1$
and $\rho\one=3H$ for the hyperplane class $H$. The coefficients
are $0$ for $\mathcal D_{+1}$ and $2$ for $\mathcal D_{-1}$.

\term{Negative modes}
In the second derivative term before \cite[Conjecture 3.1]{JT}
rename $(m,i,k)$ as $(k,h,l)$. For $h-k\leq l\leq-1$ put
$l=-m-1$. The derivative indices and sign become
\[
  -l-1=m,\qquad l+k-h=j=k-h-1-m,\qquad
                   (-1)^l=(-1)^{m+1}.
\]
The coefficient in that display is written with
$l+\tfrac12+\mu_a$. For the negative mode $(-z)^l\phi^a$
the eigenvalue is $-\mu_a$, so the argument of the bracket is
\[
      l+\tfrac12-\mu_a=-m-b_a
\]
as in \eqref{eq:L}.
Keeping $+\mu_a$ would give $-m-1+b_a$. For $k=2$,
$m=h=0$ and $b_a=1/3$ the signed coefficients before
pairing are $10/27$ and $8/27$, respectively. The difference
persists after summing over both orders, as the examples in
Sections~\ref{ex:low} and \ref{ex:root} show.

\term{Normal ordering}
For $\Omega(f,g)=\Res_{z=0}\eta(f(-z),g(z))\,\dd z$,
$U_k$ is infinitesimally symplectic by the reversal identity
in Remark~\ref{rem:modes} and $b_a+b_b=1-h$ whenever
$(\rho^h)_{ab}\ne0$. Take $\Omega(f,U_kf)/2$ as Hamiltonian.
Write $f=f_++f_-$ in the two bases of that remark.
The coefficients of $f_+$ are the coordinates $q$, including
the constant mode, and those of $f_-$ are the momenta $p$.
Extend the pairing by
$\eta(\alpha x,\beta y)=(-1)^{|x||\beta|}\alpha\beta\eta(x,y)$.
Put the coordinates to the left, substitute
$q(z)=t(z)-z\one$ and quantize $qq,qp,pp$ as
$qq/\hbar,q\partial,\hbar\partial\partial$, respectively.
Here are the three residue calculations.
\begin{enumerate}
\item In $\Omega(f_-,U_kf_+)$ the sign of moving the second
coefficient past the first basis vector cancels that of
putting the coordinate first. This gives the first line
of \eqref{eq:L}.
\item For two negative modes use label $a$ in the second
slot and $b$ in the first. The residue requires
$m+j+h=k-1$. Ordering the coefficients as $a,b$ cancels
the sign from the extended pairing, leaving
$\eta(\phi^b,\rho^h\phi^a)=(\rho^h)^{ab}$. The second
mode contributes $(-1)^{m+1}[-m-b_a]^k_h$.
\item For two positive modes one needs $m=j=0$, $h=k+1$.
The result is the classical term with variables in the
order $t_0^b t_0^a$.
\end{enumerate}

We follow Getzler \cite[\S1.3]{Get} for the order of
variables in the potential \eqref{eq:pot}. His operator
formulas use $+\mu_a$ for negative modes \cite[(1.2)]{Get}
and the primary product $t_0^a t_0^b$ \cite[(1.2)--(1.3)]{Get}.
For varieties both conventions in \eqref{eq:L} agree with
\cite[(1.5)]{GWY}.

\Needspace{7\baselineskip}
\term{The half of the Virasoro algebra used here}
Put $L_k^\circ=L_k-\delta_{k0}\mathfrak c_X$.
For $m+n\geq-1$ the relation $[\mathcal D_{+1},z^{-1}]=-1$ gives
$[U_m,U_n]=(n-m)U_{m+n}$. For $m=n=-1$ the bracket vanishes.
With our Hamiltonian the nonscalar part of
$[L_m^\circ,L_n^\circ]$ is $(m-n)L_{m+n}^\circ$.
Indeed in the ordering rule of \cite{Giv} use
$\partial_a q^b-(-1)^{|a||b|}q^b\partial_a=\delta_a^b$.
Terms without contraction cancel. The single contractions
give the two compositions in opposite order, reversing
the sign of the commutator of the transformations.
The dilaton shift preserves these relations.

A scalar is possible only by contracting both derivatives
of one operator against the two primary coordinates of
the other. For the derivatives from $L_m^\circ$ we must
have $m\geq1$, and the two tensors use $\rho^{m-1}$
and $\rho^{n+1}$. The sum of their first Hodge degrees
forces $m+n=0$. Thus only $(m,n)=(1,-1)$ and its reverse
remain. For $(1,-1)$ the two contractions give the same
pairing sum as the nonseparating term in the proof of
Corollary~\ref{cor:scalar}, including the factor $1/2$.
The order of odd variables in \eqref{eq:L} gives the
supertrace. The result is $2\mathfrak c_X$, proving
$[L_m,L_n]=(m-n)L_{m+n}$ in the indicated range.

In Definition~3.2.2 and the display preceding Conjecture~3.1
of \cite{JT} the supertrace contains $\mu\mu^*$. For the
pairing adjoint this is $-\mu^2$. The contraction above gives
$\mathfrak c_X=\tfrac14\str_H(1/4-\mu^2)$, the left hand side
of \cite[Conjecture~3.2]{JT}. For the sign of the divisor
invariant on the geometric side see Remark~\ref{rem:chern}.

It follows that the string equation and $L_2Z_X=0$ suffice
for all the constraints. Indeed $[L_2,L_{-1}]=3L_1$ and
$[L_1,L_{-1}]=2L_0$ give the two missing low modes. For
$j\geq2$ use $[L_1,L_j]=(1-j)L_{j+1}$ inductively.

\term{Double inertia and the genus one scalar}
An automorphism $h$ of $(x,g)\in IX$ commutes with $g$.
Thus $I(IX)$ in \cite[Theorem 1.1]{Tgen} and
Section~\ref{sec:direct} parametrizes commuting pairs.
The classical fiber product $t_0(IX\times_X IX)$ for
orbifold products allows arbitrary pairs. Following
\cite[\S2]{Tgen} we pass to the generated subgroup, which
is fixed in the average of Proposition~\ref{prop:wood}.

\subsection{Derived constructions used in the proof}

\term{Derived zero locus and derived fiber product}
For functions $s_1,\ldots,s_b$ on $\Spec R$ the algebra of
the derived zero locus is the Koszul complex
\[
       R[\eta_1,\ldots,\eta_b],\qquad
         |\eta_i|=-1,\qquad\dd\eta_i=s_i .
\]
Its $H^0$ is $R/(s_1,\ldots,s_b)$. For a regular sequence
there is no other cohomology. For a single zero function
the exterior generator survives. Derived fiber products
use the derived tensor product, retaining such excess in
the matching at a node. See \cite[\S2]{KR} for these models
and for virtual Cartier divisors, called derived Cartier
divisors here.

\term{Cotangent complex and quasi-smoothness}
The cotangent complex represents derivations. For a derived
zero locus in a smooth space it restricts on the truncation
to the equations mapping by their differentials to ambient
one-forms, in degrees $-1,0$. The dual at a point gives
tangents in degree zero and obstructions in degree one.
A perfect complex is locally a bounded complex of vector
bundles. Its Tor amplitude bounds the cohomological degrees
after tensoring with any discrete module and can be tested
on geometric fibers here. Quasi-smoothness for a
Deligne--Mumford stack means the cotangent complex is perfect
of amplitude in $[-1,0]$. Its rank is the virtual dimension.
The map to the cotangent complex of the truncation gives the
perfect obstruction theory of \cite{BF}. See \cite[\S2.2]{STV}
for stable maps and \cite[\S3.3]{Khan} for virtual classes.

\Needspace{9\baselineskip}
\term{Homotopy fiber and nullhomotopy}
A map to $\fib(P\to Q)=\Cone(P\to Q)[-1]$ consists of
a map to $P$ and a specified homotopy of the composite
to $Q$ to zero. In complexes this last datum is a degree
$-1$ homomorphism whose differential is the composite.
For instance, in \eqref{eq:ideal} the two marking ideals
give specified zero values at the endpoints, hence a
homotopy between the values. In \eqref{eq:bubble-split}
we use the inverse to evaluation on the rational component.
The example with $q^2$ in Section~\ref{sec:localchecks}
explains why checking geometric points alone would be
insufficient.

\Needspace{6\baselineskip}
\term{Derived mapping stack}
For a fixed source curve the derived mapping stack
\cite[Theorem 5.1.1]{HLP} has tangent $R\pi_*f^*T_X$,
including the obstructions in $H^1$. Varying the source
adds the quotient in the pointed Kodaira--Spencer
comparison of Lemma~\ref{lem:tangent}. At a node,
\eqref{eq:normmap} realizes the relative tangent as the
matching fiber used in \cite[\S5.3]{AGV}.

\term{Koszul algebra of a perfect complex}
For a bundle, \eqref{eq:Koszul} is the usual Koszul algebra
of a section. For $D=[D^0\to D^1]$ the generators from $D^1$
have degree $-2$ and arbitrary symmetric powers. Consequently
the exterior weight $\rk D$ selected by equivariance in
Lemma~\ref{lem:eps} need not be a highest weight.

\term{The Atiyah bundle and the Atiyah class}
The Atiyah bundle of a line bundle consists of invariant
fields on its frame torsor. The vertical fields give the
scalar subbundle. A splitting is a connection, and the
differences of local splittings give the first Chern class.
In Section~\ref{sec:jets} we use this extension on a disc.
For a perfect complex $A$, first principal parts give
the Atiyah class $A\to A\tn\Omega_P[1]$. The trace of its
$b$th power, projected to $\Omega_P^b[b]$ and divided by
$b!$, gives $\ch_b(A)$ by \cite[proof of Theorem 2.12]{PTVV}.
See Lemma~\ref{lem:ch} for $A=i_*\cO_Y$.

\subsection{Trace, localization and the deformation parameter}

\term{Counit and trace}
For a finite map $i$, the right adjoint $i^!$ of $i_*$
is relative Hom. Its counit $i_*i^!G\to G$ evaluates at $1$,
giving the relative trace for a dualizing complex $G$.
The shifted determinant of \cite[Appendix B]{HL} and the
Serre trace of \cite[Theorem 2.22]{Nir} yield the virtual
integral of a form in Appendix~\ref{app:comparison}.
The holomorphic Euler characteristic of the virtual
structure sheaf is a different invariant.

\term{Norm of a line bundle}
For a finite flat map $q$ the norm of a line bundle $L$ is
$\det(q_*L)\tn\det(q_*\cO)^\vee$. Over a splitting of a
finite \'etale cover it is the tensor product of the lines
on the sheets. This gives the line of the denominator in
Section~\ref{sec:unordered}. A unit acts on the norm by the
determinant of multiplication, as in Section~\ref{sec:det}.

\term{Logarithmic modification and Euler factor}
Along a smooth divisor $q=0$ the logarithmic tangent
bundle replaces $\partial_q$ by $q\partial_q$. Section~\ref{sec:loc}
makes the corresponding modification $D^\ell$ of a complex.
At a node $q$ is a prestable parameter. On the curve,
$-\chi_j$ in Section~\ref{sec:normalchar} is the negative
of the sum of the branch actions. Setting $a=1$ in this
form gives the Euler factor \eqref{eq:Eulerclass}.

\term{Localization at a marking}
Equivariant virtual localization \cite{GP} uses a group
action and the Euler class of the virtual normal bundle.
Here the support of \eqref{eq:Koszul} is where a source
automorphism cancels the motion of $x$ infinitesimally.
The variable $a$ records this automorphism. The logarithmic
triangle supplies the denominator in \eqref{eq:divide}.

\term{Twisting and the weighted diagonal}
Twisted orbifold Gromov--Witten theory \cite[\S2.5]{TsRR}
inserts a characteristic class of a pushforward. We tensor
by $\cL_t$ on the curve before pushforward. The matching
locus stays fixed. Scaling one conormal summand in
\eqref{eq:weighted} gives $w^p$, and the determinant on
the cyclic cover gives $w^{\al}$. Here $w^u=\exp(ut)$
through order $k+1$, also for fractional $u$.
\endgroup


\clearpage
\begin{thebibliography}{99}
\small\raggedright
\setlength{\itemsep}{2pt plus 1pt}
\bibitem{AGOT} D. Abramovich, T. Graber, M. Olsson and H.-H. Tseng,
\href{https://doi.org/10.1090/s1056-3911-07-00443-2}%
{\emph{On the global quotient structure of the space of twisted stable
maps to a quotient stack}},
J. Algebraic Geom. \textbf{16} (2007), 731--751,
\arxiv{math/0502253v2}.

\bibitem{AGV} D. Abramovich, T. Graber and A. Vistoli,
\href{https://doi.org/10.1353/ajm.0.0017}%
{\emph{Gromov--Witten theory of Deligne--Mumford stacks}},
Amer. J. Math. \textbf{130} (2008), 1337--1398,
\arxiv{math/0603151v2}.

\bibitem{AV} D. Abramovich and A. Vistoli,
\href{https://doi.org/10.1090/s0894-0347-01-00380-0}%
{\emph{Compactifying the space of stable maps}},
J. Amer. Math. Soc. \textbf{15} (2002), 27--75,
\arxiv{math/9908167v2}.

\bibitem{ABPZ} H. Arg\"uz, P. Bousseau, R. Pandharipande and D. Zvonkine,
\href{https://doi.org/10.1112/topo.12284}%
{\emph{Gromov--Witten theory of complete intersections via nodal
invariants}},
J. Topol. \textbf{16} (2023), 264--343,
\arxiv{2109.13323v3}.

\bibitem{BS} E. Baldwin and D. Swinarski,
\href{https://doi.org/10.1093/imrp/rpn004}%
{\emph{A geometric invariant theory construction of moduli spaces of
stable maps}},
Int. Math. Res. Pap. IMRP (2008), Art. ID rpn004, 104 pp.,
\arxiv{0706.1381v3}.

\bibitem{Bat} V. V. Batyrev,
\href{https://doi.org/10.4310/mrl.2000.v7.n2.a2}%
{\emph{Stringy Hodge numbers and Virasoro algebra}},
Math. Res. Lett. \textbf{7} (2000), 155--164,
\arxiv{alg-geom/9711019}.

\bibitem{BF} K. Behrend and B. Fantechi,
\href{https://doi.org/10.1007/s002220050136}%
{\emph{The intrinsic normal cone}}, Invent. Math. \textbf{128}
(1997), 45--88, \arxiv{alg-geom/9601010}.

\bibitem{CR} W. Chen and Y. Ruan,
\href{https://doi.org/10.1007/s00220-004-1089-4}%
{\emph{A new cohomology theory of orbifold}}, Comm. Math. Phys.
\textbf{248} (2004), 1--31, \arxiv{math/0004129}.

\bibitem{CGT} T. Coates, A. Givental and H.-H. Tseng,
\href{https://doi.org/10.1017/fmp.2024.2}%
{\emph{Virasoro constraints for toric bundles}}, Forum Math. Pi
\textbf{12} (2024), e4, \arxiv{1508.06282}.

\bibitem{Gab} A. J. de Jong,
\href{https://www.math.columbia.edu/~dejong/papers/2-gabber.pdf}%
{\emph{A result of Gabber}}, preprint.

\bibitem{DG} V. Drinfeld and D. Gaitsgory,
\href{https://doi.org/10.1007/s00039-012-0204-5}%
{\emph{On some finiteness questions for algebraic stacks}},
Geom. Funct. Anal. \textbf{23} (2013), 149--294,
\arxiv{1108.5351v3}.

\bibitem{DZ} B. Dubrovin and Y. Zhang,
\href{https://doi.org/10.1007/s000290050053}%
{\emph{Frobenius manifolds and Virasoro constraints}}, Selecta
Math. (N.S.) \textbf{5} (1999), 423--466, \arxiv{math/9808048v2}.

\bibitem{EHX} T. Eguchi, K. Hori and C.-S. Xiong,
\href{https://doi.org/10.1016/s0370-2693(97)00401-2}%
{\emph{Quantum cohomology and Virasoro algebra}},
Phys. Lett. B \textbf{402} (1997), 71--80, \arxiv{hep-th/9703086v2}.

\bibitem{EJX} T. Eguchi, M. Jinzenji and C.-S. Xiong,
\href{https://doi.org/10.1016/s0550-3213(97)00730-x}%
{\emph{Quantum cohomology and free-field representation}},
Nuclear Phys. B \textbf{510} (1998), 608--622, \arxiv{hep-th/9709152v1}.

\bibitem{FL} M. Faulk and C.-C. M. Liu,
\emph{Embedding Deligne--Mumford stacks into GIT quotient stacks
of linear representations}, \arxiv{2111.01068v1}.

\bibitem{Get} E. Getzler,
\href{https://doi.org/10.1090/conm/241/03634}%
{\emph{The Virasoro conjecture for Gromov--Witten invariants}},
in \emph{Algebraic Geometry, Hirzebruch 70} (Warsaw, 1998),
Contemp. Math. \textbf{241} (1999), 147--176,
\arxiv{math/9812026v4}.

\bibitem{Giv} A. Givental,
\href{https://doi.org/10.17323/1609-4514-2001-1-4-551-568}%
{\emph{Gromov--Witten invariants and quantization of quadratic
Hamiltonians}}, Mosc. Math. J. \textbf{1} (2001), 551--568,
\arxiv{math/0108100}.

\bibitem{GP} T. Graber and R. Pandharipande,
\href{https://doi.org/10.1007/s002220050293}%
{\emph{Localization of virtual classes}}, Invent. Math.
\textbf{135} (1999), 487--518, \arxiv{alg-geom/9708001}.

\bibitem{Gro} A. Grothendieck,
\href{https://doi.org/10.1007/bf02684807}%
{\emph{On the de Rham cohomology of algebraic varieties}},
Inst. Hautes \'Etudes Sci. Publ. Math. \textbf{29} (1966), 95--103.

\bibitem{GWY} S. Guo, L. Wu and L. You,
\emph{Virasoro operators for relative Gromov--Witten theory},
\arxiv{2611.30566v1}.

\bibitem{HL} D. Halpern-Leistner,
\emph{Derived $\Theta$-stratifications and the $D$-equivalence
conjecture}, \arxiv{2010.01127v2}.

\bibitem{HLP} D. Halpern-Leistner and A. Preygel,
\emph{Mapping stacks and categorical notions of properness},
\arxiv{1402.3204v2}.

\bibitem{HJK} J. Hu, P. Jin, H.-Z. Ke, J. Lu, H.-H. Tseng and L. Wu,
\emph{Virasoro constraints for orbifold curves}, \arxiv{2609.01300v1}.

\bibitem{JK} T. J. Jarvis and T. Kimura,
\href{https://doi.org/10.1090/conm/310/05401}%
{\emph{Orbifold quantum cohomology of the classifying space of a
finite group}}, in \emph{Orbifolds in mathematics and physics}
(Madison, WI, 2001), Contemp. Math. \textbf{310} (2002), 123--134,
\arxiv{math/0112037v2}.

\bibitem{JT} Y. Jiang and H.-H. Tseng,
\href{https://doi.org/10.1093/imrn/rnp157}%
{\emph{On Virasoro constraints for orbifold Gromov--Witten theory}},
Int. Math. Res. Not. IMRN (2010), no.~4, 756--781.
Preprint version \arxiv{0704.2009v3}.

\bibitem{Khan} A. A. Khan,
\emph{Intersection theory on derived stacks}, \arxiv{1909.01332v2}.

\bibitem{KR} A. A. Khan and D. Rydh,
\emph{Virtual Cartier divisors and blow-ups}, \arxiv{1802.05702v2}.

\bibitem{Kir} F. Kirwan,
\href{https://doi.org/10.2307/1971369}%
{\emph{Partial desingularisations of quotients of nonsingular
varieties and their Betti numbers}}, Ann. of Math. (2)
\textbf{122} (1985), 41--85.

\bibitem{Kon} M. Kontsevich,
\href{https://doi.org/10.1007/bf02099526}%
{\emph{Intersection theory on the moduli space of curves and
the matrix Airy function}}, Comm. Math. Phys. \textbf{147}
(1992), 1--23.

\bibitem{KV} A. Kresch and A. Vistoli,
\href{https://doi.org/10.1112/s0024609303002728}%
{\emph{On coverings of Deligne--Mumford stacks and surjectivity
of the Brauer map}},
Bull. London Math. Soc. \textbf{36} (2004), 188--192,
\arxiv{math/0301249v1}.

\bibitem{LW} A. S. Libgober and J. W. Wood,
\href{https://doi.org/10.4310/jdg/1214445041}%
{\emph{Uniqueness of the complex structure on K\"ahler manifolds of
certain homotopy types}}, J. Differential Geom. \textbf{32} (1990),
139--154.

\bibitem{LT} X. Liu and G. Tian,
\href{https://doi.org/10.4310/jdg/1214424970}%
{\emph{Virasoro constraints for quantum cohomology}},
J. Differential Geom. \textbf{50} (1998), 537--590,
\arxiv{math/9806028v2}.

\bibitem{LS} P. Lowrey and T. Sch\"urg,
\emph{Grothendieck--Riemann--Roch for derived schemes},
\arxiv{1208.6325v1}.

\bibitem{Luna} D. Luna,
\href{https://doi.org/10.24033/msmf.110}%
{\emph{Slices \'etales}}, Bull. Soc. Math. France M\'em.
\textbf{33} (1973), 81--105.

\bibitem{Nir} F. Nironi,
\emph{Grothendieck duality for Deligne--Mumford stacks},
\arxiv{0811.1955v2}.

\bibitem{OP} A. Okounkov and R. Pandharipande,
\href{https://doi.org/10.1007/s00222-005-0455-y}%
{\emph{Virasoro constraints for target curves}}, Invent. Math.
\textbf{163} (2006), 47--108, \arxiv{math/0308097}.

\bibitem{Ols} M. C. Olsson,
\href{https://doi.org/10.1112/s0010437x06002442}%
{\emph{(Log) twisted curves}}, Compos. Math. \textbf{143}
(2007), 476--494.

\bibitem{CI} OpenAI,
\href{https://github.com/openai/math/blob/main/preprints/Virasoro-Constraints-for-Projective-Complete-Intersections-September-24-2026/article.pdf}%
{\emph{Virasoro constraints for projective complete intersections}},
OpenAI Math Release preprint, September 24, 2026.

\bibitem{PTVV} T. Pantev, B. To\"en, M. Vaqui\'e and G. Vezzosi,
\href{https://doi.org/10.1007/s10240-013-0054-1}%
{\emph{Shifted symplectic structures}}, Publ. Math. Inst. Hautes
\'Etudes Sci. \textbf{117} (2013), 271--328, \arxiv{1111.3209v4}.

\bibitem{Rydh} D. Rydh,
\href{https://doi.org/10.1007/s00209-010-0691-8}%
{\emph{The canonical embedding of an unramified morphism in an
\'etale morphism}},
Math. Z. \textbf{268} (2011), 707--723,
\arxiv{0910.0056v2}.

\bibitem{STV} T. Sch\"urg, B. To\"en and G. Vezzosi,
\href{https://doi.org/10.1515/crelle-2013-0037}%
{\emph{Derived algebraic geometry, determinants of perfect complexes,
and applications to obstruction theories for maps and complexes}},
J. Reine Angew. Math. \textbf{702} (2015), 1--40,
\arxiv{1102.1150v4}.

\bibitem{Tel} C. Teleman,
\href{https://doi.org/10.1007/s00222-011-0352-5}%
{\emph{The structure of 2D semi-simple field theories}},
Invent. Math. \textbf{188} (2012), 525--588, \arxiv{0712.0160}.

\bibitem{Toen} B. To\"en,
\href{https://doi.org/10.1023/a:1007791200714}%
{\emph{Th\'eor\`emes de Riemann--Roch pour les champs de
Deligne--Mumford}}, K-Theory \textbf{18} (1999), 33--76.

\bibitem{TsRR} H.-H. Tseng,
\href{https://doi.org/10.2140/gt.2010.14.1}%
{\emph{Orbifold quantum Riemann--Roch, Lefschetz and Serre}},
Geom. Topol. \textbf{14} (2010), 1--81, \arxiv{math/0506111v4}.

\bibitem{TChern} H.-H. Tseng,
\href{https://doi.org/10.1353/ajm.2011.0001}%
{\emph{Chern classes of Deligne--Mumford stacks and their coarse
moduli spaces}},
Amer. J. Math. \textbf{133} (2011), 29--38,
\arxiv{0709.0034v2}.

\bibitem{Tgen} H.-H. Tseng,
\href{https://doi.org/10.1093/imrn/rnq158}%
{\emph{On degree-$0$ elliptic orbifold Gromov--Witten invariants}},
Int. Math. Res. Not. IMRN (2011), no.~11, 2444--2468,
\arxiv{0912.3580v3}.

\bibitem{TsC} H.-H. Tseng,
\href{https://doi.org/10.1215/21562261-2024-0032}%
{\emph{On the tautological rings of stacks of twisted curves}},
Kyoto J. Math. \textbf{65} (2025), 907--917,
\arxiv{2205.05529v2}.

\bibitem{TsP} H.-H. Tseng,
\emph{A note on Virasoro constraints for products},
\arxiv{2603.22486v2}.

\bibitem{Wit} E. Witten,
\href{https://doi.org/10.4310/SDG.1990.v1.n1.a5}%
{\emph{Two-dimensional gravity and intersection theory on moduli space}},
Surveys in Differential Geometry \textbf{1} (1991), 243--310.
\end{thebibliography}
\end{document}